\documentclass[12pt,letterpaper]{article}
\usepackage[margin=2.3cm]{geometry}
\usepackage{amsmath,amssymb,amsthm,graphicx}
\usepackage{natbib,url,bm,booktabs,caption,mathtools,mathrsfs}
\usepackage[T1]{fontenc}
\renewcommand{\rmdefault}{ptm}

\usepackage{tikz}
\usepackage{enumitem,array,tabularx,xcolor,etoolbox}
\usepackage[stable]{footmisc}
\usepackage{microtype}
\usepackage[colorlinks=true,citecolor=teal,linkcolor=teal,urlcolor=teal,
  backref=page,bookmarksnumbered=true,bookmarksopen=true,
  bookmarksopenlevel=1,pdfauthor={Shunsuke Imai}]{hyperref}
\usepackage{bookmark}
\hypersetup{bookmarksdepth=2}
\bookmarksetup{depth=2,numbered}
\ifdefined\pdfglyphtounicode
\begingroup
\def\maplarge#1#2{\pdfglyphtounicode{#1big}{#2}\pdfglyphtounicode{#1Big}{#2}%
  \pdfglyphtounicode{#1bigg}{#2}\pdfglyphtounicode{#1Bigg}{#2}}
\maplarge{parenleft}{0028}\maplarge{parenright}{0029}
\maplarge{bracketleft}{005B}\maplarge{bracketright}{005D}
\maplarge{braceleft}{007B}\maplarge{braceright}{007D}
\maplarge{angbracketleft}{27E8}\maplarge{angbracketright}{27E9}
\maplarge{radical}{221A}\maplarge{slash}{002F}
\def\mapop#1#2{\pdfglyphtounicode{#1display}{#2}\pdfglyphtounicode{#1text}{#2}}
\mapop{summation}{2211}\mapop{product}{220F}\mapop{integral}{222B}
\def\mapwide#1#2{\pdfglyphtounicode{#1wide}{#2}%
  \pdfglyphtounicode{#1wider}{#2}\pdfglyphtounicode{#1widest}{#2}}
\mapwide{hat}{02C6}\mapwide{tilde}{02DC}
\pdfglyphtounicode{mapsto}{21A6}
\pdfglyphtounicode{vextendsingle}{007C}\pdfglyphtounicode{vextenddouble}{2016}
\pdfglyphtounicode{bracehtipdownleft}{23DF}\pdfglyphtounicode{bracehtipdownright}{23DF}
\pdfglyphtounicode{bracehtipupleft}{23DE}\pdfglyphtounicode{bracehtipupright}{23DE}
\pdfglyphtounicode{parenlefttp}{239B}\pdfglyphtounicode{parenleftbt}{239D}
\pdfglyphtounicode{parenrighttp}{239E}\pdfglyphtounicode{parenrightbt}{23A0}
\endgroup
\fi
\newcommand{\papertitle}{Satterthwaite-Type Approximation for Suprema of Studentized Empirical Processes}
\hypersetup{pdftitle={\papertitle}}
\theoremstyle{definition}
\setlist[enumerate,1]{label=(\roman*),leftmargin=2.2em}
\newtheorem{theorem}{Theorem}
\newtheorem{lemma}{Lemma}
\newtheorem{corollary}{Corollary}
\newtheorem{proposition}{Proposition}
\newtheorem{condition}{Condition}

\newtheorem{remark}{Remark}
\newtheorem{rmk}[remark]{Remark}
\newcommand{\R}{\mathbb R}
\newcommand{\PP}{\mathbb P}
\newcommand{\E}{\mathbb E}
\newcommand{\cF}{\mathcal F}

\newcommand{\cD}{\mathcal D}

\newcommand{\eps}{\varepsilon}
\newcommand{\one}{\mathbf 1}
\newcommand{\bOne}{\mathbf 1}
\newcommand{\T}{\mathsf T}

\newcommand{\tail}{\overline\Phi}
\newcommand{\dk}{d_{\mathrm K}}

\newcommand{\toP}{\xrightarrow{P}}
\newcommand{\wh}{\widehat}

\newcommand{\step}[1]{\par\medskip\noindent\textbf{#1}\quad}
\newcommand{\tablefont}{\fontsize{10}{11.5}\selectfont\renewcommand{\arraystretch}{1.08}}
\newcommand{\ptable}[1]{\par\vspace{4pt}\begingroup\footnotesize\raggedright #1\par\endgroup}
\DeclareMathOperator{\tr}{tr}
\DeclareMathOperator{\diag}{diag}
\DeclareMathOperator{\Var}{Var}
\DeclareMathOperator{\Cov}{Cov}

\newcommand{\cd}{\,\mathrm d}
\newcommand{\nKDE}{5,000}
\renewcommand{\qedsymbol}{\openbox}
\newcommand{\terminalmark}[2]{%
  \AtBeginEnvironment{#1}{\renewcommand{\qedsymbol}{\ensuremath{#2}}\pushQED{\qed}}%
  \AtEndEnvironment{#1}{\popQED}}
\terminalmark{theorem}{\blacksquare}
\terminalmark{lemma}{\blacksquare}
\terminalmark{proposition}{\blacksquare}
\terminalmark{corollary}{\blacksquare}
\terminalmark{condition}{\blacksquare}
\terminalmark{example}{\blacksquare}
\terminalmark{remark}{\lrcorner}
\terminalmark{rmk}{\lrcorner}
\newcommand{\prooflink}[1]{%
  \renewcommand{\qedsymbol}{\hyperref[#1]{\ensuremath{\blacksquare}}}}

\allowdisplaybreaks[2]
\definecolor{saInk}{RGB}{21,47,69}
\definecolor{saBlue}{RGB}{35,79,132}
\definecolor{saRed}{RGB}{181,72,34}
\definecolor{saGreen}{RGB}{0,114,99}
\definecolor{saGray}{RGB}{81,102,117}
\definecolor{saGrid}{RGB}{212,223,227}
\definecolor{saShade}{RGB}{239,245,248}
\definecolor{saGain}{RGB}{219,234,244}
\definecolor{saGap}{RGB}{251,233,203}
\tikzset{
 saText/.style={inner sep=0pt,outer sep=0pt,text=saInk,anchor=base,
                font=\normalfont\fontsize{#1bp}{12bp}\selectfont},
 saNominal/.style={saGray,line width=.7bp,dash pattern=on 3.4bp off 2.55bp},
 saLine/.style={line width=1.17bp,line join=round},
 saRing/.style={draw=saBlue,line width=.9bp,fill=white},
}
\newcommand{\saSquare}[1]{\fill[saRed] (#1) ++(-2.05,-2.05) rectangle ++(4.1,4.1);}
\newcommand{\saTriangle}[1]{\fill[saGreen] (#1) ++(-2.55,-1.9) -- ++(5.1,0) -- ++(-2.55,4.6) -- cycle;}
\newcommand{\saError}[3]{%
  \pgfmathsetmacro{\saRadius}{4.968665*1.96*#3}%
  \draw[#1,line width=.65bp] (#2) ++(0,-\saRadius) -- ++(0,2*\saRadius)
    (#2) ++(-1.70,-\saRadius) -- ++(3.40,0) (#2) ++(-1.70,\saRadius) -- ++(3.40,0);}
\newcommand{\saForward}[1]{(#11)--(#12)--(#13)--(#14)--(#15)--(#16)}
\newcommand{\saReverse}[1]{(#16)--(#15)--(#14)--(#13)--(#12)--(#11)}
\newcommand{\saPanel}[5]{%
 \begin{scope}[shift={(#1,#2)}]
  \node[saText=10.4] at (96.81,-104.37) {\bfseries #3};
  \foreach \percent in {80,85,90,95,100}{
    \pgfmathsetmacro{\saY}{(80-\percent)*4.968665}
    \ifnum\percent=95\else
      \draw[saGrid,line width=.36bp] (0,\saY)--(193.6175,\saY);
    \fi
    \ifdim#1bp<100bp
      \node[saText=9,anchor=base east] at (-3.5,{\saY+3.07}) {\percent};
    \fi
  }
  \ifdim#1bp<100bp
    \node[saText=9.5,rotate=90] at (-23.19,-49.69) {Coverage (\%)};
  \fi
  \ifdim#2bp>200bp
    \node[saText=9.5] at (96.81,23.68) {Sample size \textit{n}};
  \fi
  \foreach \sample/\std/\stud/\joint/\es/\et/\ej [count=\idx] in {#4}{
    \pgfmathsetmacro{\saX}{9.87716+44.2636*ln(\sample/100)}
    \draw[saInk,line width=.5bp] (\saX,0)--++(0,2.75);
    \ifdim#2bp>200bp
      \node[saText=8.5] at (\saX,11.89) {\ifcase\idx\relax\or100\or250\or500\or1,000\or2,000\or5,000\fi};
    \fi
    \pgfmathsetmacro{\saShift}{ifthenelse(\idx==1,0,#5)}
    \coordinate (S\idx) at ({\saX-\saShift},{(80-\std)*4.968665});
    \coordinate (T\idx) at (\saX,{(80-\stud)*4.968665});
    \coordinate (J\idx) at ({\saX+\saShift},{(80-\joint)*4.968665});
  }
  \ifdim#5bp>0bp
    \fill[saGain] \saForward{J}--\saReverse{T}--cycle;
    \fill[saGap] \saForward{S}--\saReverse{J}--cycle;
  \else
    \fill[saShade] \saForward{S}--\saReverse{T}--cycle;
  \fi
  \draw[saNominal] (0,-74.53)--(193.6175,-74.53);
  \draw[saGray,line width=.55bp] (0,0)--(193.6175,0);
  \foreach \sample/\std/\stud/\joint/\es/\et/\ej [count=\idx] in {#4}{
    \saError{saBlue}{S\idx}{\es}
    \saError{saRed}{T\idx}{\et}
    \ifdim#5bp>0bp \saError{saGreen}{J\idx}{\ej}\fi
  }
  \draw[saLine,saBlue] \saForward{S};
  \draw[saLine,saRed] \saForward{T};
  \ifdim#5bp>0bp \draw[saLine,saGreen] \saForward{J};\fi
  \foreach \idx in {1,...,6}{
    \draw[saRing] (S\idx) circle[radius=2bp];
    \saSquare{T\idx}
    \ifdim#5bp>0bp \saTriangle{J\idx}\fi
  }
 \end{scope}}

\newcommand{\saPanels}[1]{%
\saPanel{42.526}{126.362}{(a)\enspace Normal, smoothed density}{%
  100/95.92/84.36/91.30/0.279797029/0.513742023/0.398614825,%
  250/96.02/88.38/93.50/0.276490885/0.453250711/0.348675085,%
  500/95.60/90.92/94.12/0.290077281/0.406378824/0.332727007,%
  1000/95.16/91.40/94.00/0.303534688/0.396534296/0.335890703,%
  2000/95.76/93.66/95.22/0.284992498/0.344651472/0.301742489,%
  5000/95.40/94.10/94.94/0.296286276/0.333256976/0.309997580}{#1}
\saPanel{259.38}{126.362}{(b)\enspace Mixture, smoothed density}{%
  100/96.06/83.74/91.86/0.275155269/0.521897457/0.386753146,%
  250/95.56/88.10/93.72/0.291331864/0.457951901/0.343126605,%
  500/95.04/89.82/93.80/0.307080673/0.427679906/0.341079561,%
  1000/95.28/91.98/94.38/0.299937181/0.384142465/0.325736613,%
  2000/95.02/92.62/94.32/0.307666787/0.369776239/0.327366696,%
  5000/95.40/93.68/94.74/0.296286276/0.344144166/0.315731559}{#1}
\saPanel{42.526}{253.061}{(c)\enspace Normal, true density}{%
  100/95.42/86.02/92.86/0.295672461/0.490469196/0.364184852,%
  250/95.46/89.14/94.40/0.294440179/0.440057735/0.325190944,%
  500/95.34/91.56/94.66/0.298118525/0.393171969/0.317989156,%
  1000/94.88/92.18/94.52/0.311731544/0.379734591/0.321892285,%
  2000/95.34/93.98/95.36/0.298118525/0.336414261/0.297509298,%
  5000/95.20/94.28/95.14/0.302341334/0.328447706/0.304129214}{#1}
\saPanel{259.38}{253.061}{(d)\enspace Mixture, true density}{%
  100/95.54/83.00/91.92/0.291956722/0.531278130/0.385450950,%
  250/95.24/87.68/93.56/0.301142188/0.464851307/0.347173423,%
  500/94.56/89.26/93.50/0.320783198/0.437914185/0.348675085,%
  1000/94.78/91.32/94.16/0.314595159/0.398199991/0.331663806,%
  2000/94.38/92.34/94.24/0.325736613/0.376155790/0.329524198,%
  5000/95.08/93.22/94.66/0.305904291/0.355572224/0.317989156}{#1}}

\begin{document}

\pdfbookmark[0]{Paper}{part.paper}
\baselineskip=18pt
\title{Satterthwaite-Type Approximation\\ for Suprema of Studentized Empirical Processes}
\author{Shunsuke Imai\thanks{This research was supported by JSPS KAKENHI Grant Number 24KJ1472.
The draft was developed in collaboration with ChatGPT-Astra.}}
\date{\today}
\maketitle
\begin{abstract}
This paper studies the effect of Studentization on the coverage probability of uniform confidence bands in small samples.
We first present a numerical example in which the Gaussian multiplier bootstrap yields coverage close to the nominal level when the population standard errors are used and estimating the standard errors substantially reduces coverage.
To account for the variability of the estimated standard errors, we extend the Satterthwaite approximation to the supremum of a Studentized empirical process.
We derive finite-sample bounds on the errors of Gaussian approximations to the supremum with and without Studentization.
We construct a Gaussian process that captures the effect of Studentization on the distribution of the supremum.
We also give a necessary and sufficient condition for the usual Gaussian approximation to remain valid after Studentization.
Interestingly, the proposed joint Satterthwaite approximation reproduces the same Gaussian correction that arises from a direct analysis of Studentization.
We establish the asymptotic validity of the resulting critical value computed with Gaussian multipliers and estimated degrees of freedom.
We further characterize when the proposed adjustment improves coverage over the usual Gaussian multiplier procedure and an adjustment to the marginal distributions alone.
Monte Carlo experiments for high-dimensional means and kernel density estimation show that the improvement can be substantial.

\vspace{2mm}
\end{abstract}
\newpage

\section{Introduction}\label{m:intro}

A uniform confidence band is designed to cover an unknown
function at all points in a given set with a prescribed
probability. 
Given an estimator
$\widehat b(x)$ and an estimate of its
standard error  $\widehat e(x)$, a typical uniform confidence band takes
the form
\[
  \big[\widehat b(x)-c\,\widehat e(x),\
       \widehat b(x)+c\,\widehat e(x)\big],
  \qquad x\in\mathcal X,
\]
where $c$ is a critical value.
One of the standard ways to compute $c$ is to approximate the distribution
of the supremum of the absolute Studentized estimation
error by the Gaussian multiplier bootstrap
\citep{cck2014band,cck2014ep}.

However, in small samples, estimating the standard errors can cause the coverage probability of the confidence band to fall well below the nominal level.
Section~\ref{m:illustration} illustrates this effect in kernel density estimation.
With a sample size of 100, the bands constructed with
population standard errors achieve coverage close to
the nominal level of $95\%$ for both the expectation
of the estimator and the true density.
When we estimate the standard errors, coverage falls
to around $85\%$ for both targets.

In this paper, we propose a small-sample adjustment to the critical value $c$
that accounts for the variability of the estimated standard
errors. 
We leave both $\widehat b(x)$ and $\widehat e(x)$
unchanged and use the same Gaussian multipliers as in the
usual procedure.

Our starting point is the familiar confidence interval
for a normal mean. When we estimate the standard deviation,
we replace the normal critical value by a Student critical
value with $n-1$ degrees of freedom. More generally,
the Satterthwaite approximation \citep{satt1941,satterthwaite}
determines the degrees of freedom by matching the first
two moments of a variance estimator to those of a scaled
chi-square variable. We review this approximation in
Section~\ref{m:review}.

This argument gives a Student approximation at each $x$.
To obtain a common critical value $c$, we also need to account for the dependence among the variance estimates across $x$.
For example, in kernel density estimation, variance
estimates at nearby points can be highly correlated
because they use many of the same observations.
In Section~\ref{m:method}, we extend the Satterthwaite
approximation (SA) to the supremum of a Studentized empirical
process.
We retain the scaled chi-square approximation to the
variance estimator at each $x$ and link these approximations
using the asymptotic dependence structure of sample
variances.

To compute critical values, we modify the Gaussian
multiplier bootstrap.
We consider two ways to estimate a common number of
degrees of freedom across evaluation points.
The first follows Satterthwaite in matching the variance
of a variance estimator, which depends on the fourth
standardized moment.
The second approximately matches a weighted average
of marginal upper tail probabilities, using the
moderate deviation expansion of \citet{sangge}
to account for skewness as well as the fourth
standardized moment.

In Section~\ref{m:results}, we study the effect of Studentization on the distribution of the supremum of an empirical process.
The usual Gaussian approximation uses a centered Gaussian process with the same covariance function as the standardized empirical process.
The distribution of its supremum serves as the reference distribution for both the standardized and Studentized suprema.
Thus, the usual Gaussian approximation treats the effect of Studentization as negligible.
In Section~\ref{m:limits}, we derive a Gaussian approximation that accounts for this effect.
Specifically, we show that adding a second Gaussian process to the one used in the usual Gaussian approximation asymptotically reproduces the effect of Studentization on the distribution of the supremum.
This second Gaussian process arises from fluctuations in the sample variances.
We also derive finite-sample bounds on the errors of the Gaussian approximations with and without the correction for Studentization.
In Section~\ref{m:usualsec}, we give a necessary and sufficient condition for omitting the second Gaussian process.
This allows us to characterize the settings in which the usual Gaussian approximation fails even though the Gaussian approximation accounting for Studentization remains valid.

In Section~\ref{m:sa}, we show how the joint SA accounts for the effect of Studentization and establish its asymptotic validity.
In Section~\ref{m:representations}, we derive a Gaussian approximation to the joint SA.
In Section~\ref{m:limits}, we obtained a second Gaussian process arising from fluctuations in the sample variances by analyzing the Studentized empirical process directly.
Interestingly, analyzing the chi-square quantiles used to construct the denominators of the joint SA yields the very same Gaussian process with the same coefficient (Remark~\ref{rm:origin}).
Thus, under suitable conditions on the degrees of freedom, the distributions of the Studentized supremum and the joint SA can be approximated by the distribution of a common Gaussian supremum.
Consequently, the joint SA remains valid even in settings in which the usual Gaussian approximation fails.
We also derive a Gaussian approximation to the \emph{marginal SA}, which adjusts only the marginal distributions at individual evaluation points.
The Gaussian approximations to the two SAs differ only in the correlation structure of the second Gaussian process.
As a result, the marginal SA may fail to approximate the distribution of the supremum even when it reproduces every marginal distribution exactly.
In Section~\ref{m:caltheory}, we establish the asymptotic validity of the critical value computed using the procedures proposed in Sections~\ref{m:cal} and~\ref{m:fitting}.
Furthermore, we show that the coverage gains from the joint SA over both the usual Gaussian multiplier procedure and the marginal SA persist if and only if the effect of Studentization on the distribution of the supremum persists.

In Section~\ref{m:means}, we compare simultaneous confidence intervals for high-dimensional means in a factor model.
With normal factors, the joint SA can improve on the marginal SA even when both have the correct marginal distributions.
With skewed factors, the choice of the degrees of freedom can have a substantial effect on coverage.

In Section~\ref{m:kde}, we return to the kernel density estimation example of Section~\ref{m:illustration}.
Adjusting the critical value recovers much of the coverage lost to Studentization.

\paragraph{Related literature}
Our study builds on the literature on Gaussian and
multiplier bootstrap approximations for maxima of
high-dimensional sums \citep{cck2013,cckrect} and
suprema of empirical processes
\citep{cck2014band,cck2014ep,cckboot}.
Of particular relevance to our study is the
construction of uniform confidence bands using
the Gaussian multiplier bootstrap \citep{cck2014band}.
An important step in establishing the validity of
these bands is to show that the effect of estimating
standard errors on the distribution of the supremum
is asymptotically negligible.
As illustrated in Section~\ref{m:illustration},
however, this effect can be substantial in small
samples.
We modify the Gaussian multiplier bootstrap to
account for this effect in the computation of
critical values.
In our theoretical analysis, we follow
\citet[hereafter CCK14]{cck2014ep} in allowing the
complexity of the class of functions indexing the
empirical process to increase with the sample size.
We also build on recent advances in high-dimensional
Gaussian approximation \citep{cckk2022,cckksharp}.
In particular, the Gaussian approximation bounds
of \citet{cckksharp}, which allow for arbitrary
correlations across coordinates, play a key role
in establishing the asymptotic validity of our
proposed approximation.

The degrees-of-freedom adjustment of
\citet{satt1941,satterthwaite} has also been used
in functional neuroimaging.
In their analysis of fMRI data,
\citet[Section~3.1]{worsley} propose a Student $t$
approximation at each voxel and discuss the use of
Student $t$ fields to assess the significance of peaks.
For functional data, \citet{ts} construct simultaneous
confidence bands using the classical Student process
\citep{worsley94}.
In this process, the degrees of freedom equal the
number of independent copies of a Gaussian process
used to construct the denominators and must therefore
be an integer.
To accommodate the noninteger degrees of freedom
that can arise from the Satterthwaite approximation,
we use the asymptotic dependence structure of these
denominators to link the pointwise Satterthwaite
approximations.

Even at a fixed confidence level, the critical value
for a uniform confidence band can lie far in the tail
of each marginal distribution.
\citet{fhy} show that skewness can affect the overall
size of a large collection of simultaneous tests even
when the tests are two-sided.
For a sample mean, the usual Satterthwaite formula
for the degrees of freedom depends on the fourth
standardized moment but does not account for skewness.
This motivates our second approach to estimating the
degrees of freedom, which uses the moderate deviation
expansion for self-normalized sums of \citet{sangge}
to account for skewness.

\section{Motivation}\label{m:motive}

In Section~\ref{m:illustration}, we use a standard example from
kernel density estimation to illustrate how variance estimation
can reduce the coverage probability of a uniform confidence band
in small samples.
In Section~\ref{m:review}, we review the Satterthwaite approximation
(SA), a widely used small-sample correction for Studentized statistics.

\subsection{A numerical illustration} \label{m:illustration}

In this subsection, we examine the effect of studentization on uniform coverage. 
Specifically, we compare the uniform coverage probabilities of confidence bands based on the standardized kernel density estimators and studentized ones.

To avoid an arbitrary choice of data-generating processes, we use the two densities considered by \citet[Appendix~J]{cck2014band}. 
Let $X_1,\ldots,X_n$ be independent draws from either of the densities
\[
 b(x)=\phi(x/1.5)/1.5
 \quad\text{or}\quad
 b(x)=\{\phi(x-1.5)+\phi(x+1.5)\}/2,
\]
where $\phi$ is the standard normal density.
We also adopt their choice of interval and kernel.
For $x\in\mathcal X=[-3,3]$ and bandwidth $h>0$, the kernel density estimator is given by
\begin{equation}\label{m:kdest}
 \widehat b_h(x)=\frac1n\sum_{i=1}^n Y_i(x,h),\qquad
 Y_i(x,h)=\frac1h K\left(\frac{X_i-x}{h}\right),
 \qquad K(v)=\frac34(1-v^2)_+.
\end{equation}
The population standard error $e_h(x)$ and its estimate
$\widehat e_h(x)$ satisfy
\[
 e_h^2(x)=\frac{\Var\{Y_1(x,h)\}}{n},\qquad
 \widehat e_h^2(x)=\frac1{n^2}\sum_{i=1}^n
                          \{Y_i(x,h)-\widehat b_h(x)\}^2 .
\]
We consider two targets, the smoothed density
$\E[\widehat b_h(x)]$ and the density $b(x)$ itself.
Let $\mathcal X_g$ be a grid of $3{,}001$ equally spaced
points on $\mathcal X$ with spacing $0.002$.
For inference on $\E[\widehat b_h(x)]$, we consider the
following standardized and Studentized test statistics,
respectively,
\[
 M_S=\max_{x\in\mathcal X_g}
 \left|\frac{\widehat b_h(x)-\E[\widehat b_h(x)]}{e_h(x)}\right|,
 \qquad
 M_T=\max_{x\in\mathcal X_g}
 \left|\frac{\widehat b_h(x)-\E[\widehat b_h(x)]}
 {\widehat e_h(x)}\right|.
\]
For inference on $b(x)$ itself, we replace
$\E[\widehat b_h(x)]$ by $b(x)$ in both statistics.
We compute the corresponding critical values using the
Gaussian multiplier bootstrap, which is theoretically justified by \cite{cck2014ep}.
Let $\xi_1,\ldots,\xi_n$ be independent standard normal
random variables independent of the observations.
The bootstrap counterparts of $M_S$ and $M_T$ are
\begin{align*}
 M_S^\xi
 &=\max_{x\in\mathcal X_g}\left|
 \frac{\sum_{i=1}^n\xi_i\{Y_i(x,h)-\widehat b_h(x)\}}
      {n e_h(x)}\right|, \quad
 M_T^\xi
 =\max_{x\in\mathcal X_g}\left|
 \frac{\sum_{i=1}^n\xi_i\{Y_i(x,h)-\widehat b_h(x)\}}
      {n\widehat e_h(x)}\right|.
\end{align*}
We generate 999 independent draws of the multiplier vector, using the same draws for
both statistics. 
Let $c_S$ and $c_T$ denote the 950th
smallest values of $M_S^\xi$ and $M_T^\xi$, respectively.
The resulting nominal 95\% uniform confidence bands are,
respectively,
\begin{equation}\label{m:pairbands}
\begin{aligned}
 &\left[\widehat b_h(x)-c_S e_h(x),\,
        \widehat b_h(x)+c_S e_h(x)\right],\\
 &\left[\widehat b_h(x)-c_T\widehat e_h(x),\,
        \widehat b_h(x)+c_T\widehat e_h(x)\right],
\end{aligned}
\qquad x\in\mathcal X_g.
\end{equation}

In terms of the bandwidth, we undersmooth at the rate $n^{-2/7}$.
This specific rate is standard in the literature and used for inference on
intersection bounds \citep{clr}, conditional moment
inequalities \citep{andrews2014} and conditional average
treatment effects \citep{low,fan2022,imaiqy}.
Then the undersmoothing mean integrated squared error optimal bandwidth is given by
\begin{equation}\label{m:undersmooth}
 h=\left\{
 \frac{\int_{\R} K(u)^2\,du \int_{\mathcal X} b(x)\,dx}
      {\left(\int_{\R} u^2 K(u)\,du\right)^2
       \int_{\mathcal X} b''(x)^2\,dx}
 \right\}^{1/5} n^{-2/7}.
\end{equation}

\begin{figure}[!htbp]
\centering
\includegraphics[width=.96\linewidth]{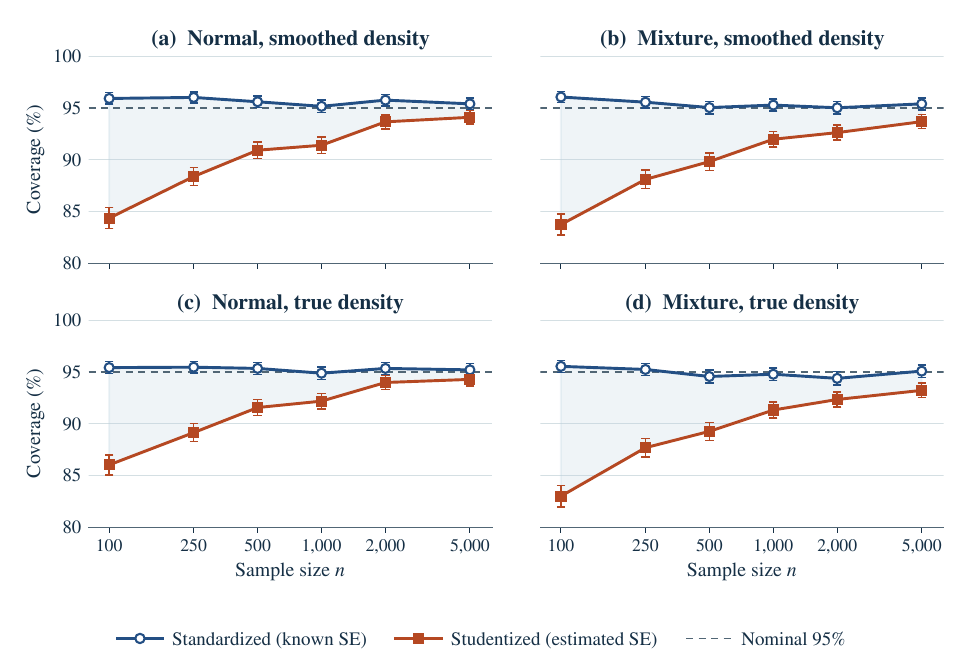}
\caption{Simultaneous coverage probabilities of the nominal
95\% uniform confidence bands in \eqref{m:pairbands}.
The upper and lower panels report coverage of
$\E[\widehat b_h(x)]$ and $b(x)$, respectively.
The two procedures use the same samples and multiplier draws.
Each design uses \nKDE{} Monte Carlo replications.
Error bars indicate $\pm 1.96$ Monte Carlo standard errors.}
\label{m:motivation}
\end{figure}

\begin{table}[!htbp]
\centering
\caption{Simultaneous coverage probabilities (\%) of the
nominal 95\% uniform confidence bands.}
\label{m:anchor}
\tablefont
\begin{tabular*}{\linewidth}{@{\extracolsep{\fill}}rlrrrr@{}}
\toprule
&& \multicolumn{2}{c}{Smoothed density}
 & \multicolumn{2}{c}{True density} \\
\cmidrule(lr){3-4}\cmidrule(lr){5-6}
$n$ & Density & Standardized & Studentized
              & Standardized & Studentized \\
\midrule
100 & Normal  & 95.92 & 84.36 & 95.42 & 86.02 \\
100 & Mixture & 96.06 & 83.74 & 95.54 & 83.00 \\
\addlinespace[3pt]
250 & Normal  & 96.02 & 88.38 & 95.46 & 89.14 \\
250 & Mixture & 95.56 & 88.10 & 95.24 & 87.68 \\
\bottomrule
\end{tabular*}
\end{table}

Figure~\ref{m:motivation} and Table~\ref{m:anchor} show that the coverage probabilities of the standardized bands are close to the nominal level of 95\% even at $n=100$.
In contrast, the Studentized bands exhibit substantial undercoverage in small samples.
For example, for the mixture density at $n=100$, the coverage probability falls from 95.54\% to 83.00\% with Studentization. 
A similar decline, from 96.06\% to 83.74\%, occurs when the target is $\E[\widehat b_h(x)]$, suggesting that smoothing bias alone cannot explain the observed undercoverage.

However, in practice, the population standard errors are generally unknown and must be estimated.
It is therefore natural to ask how we can adjust the critical value to account for the additional variability due to Studentization.
In Section~\ref{m:review}, we review how the Satterthwaite approximation addresses this issue for a single statistic.

\subsection{The Satterthwaite approximation for a single statistic}
\label{m:review}

Consider inference on a scalar parameter $\theta$ based on
an estimator $\widehat\theta$ with standard error $e$.
Let $\widehat e$ be an estimator of $e$ and suppose that
the standardized statistic
\[
 S=\frac{\widehat\theta-\theta}{e}
\]
is approximately standard normal.
The corresponding Studentized statistic can be written as
\[
 T=\frac{\widehat\theta-\theta}{\widehat e}
   =\frac{S}{\sqrt V},
 \qquad V=\frac{\widehat e^2}{e^2}.
\]
When $V$ is close to one, it is common to approximate
the distribution of $T$ by the standard normal distribution.
However, in small samples the variability of $V$ may be
too large to ignore.

The idea of the Satterthwaite approximation \citep{satt1941,satterthwaite} is to approximate the
distribution of $V$ by a scaled chi-square distribution by matching the first two moments.
Suppose that $\E V=1$ and $0<\Var(V)<\infty$.
Since a random variable distributed as $\chi^2_\nu/\nu$
has mean one and variance $2/\nu$, the moment-matching
condition yields the effective degrees of freedom
\begin{equation}\label{m:vdf}
 \nu=\frac{2}{\Var(V)}.
\end{equation}
Approximating $S$ and $V$ by independent random variables
$Z\sim N(0,1)$ and $Q\sim\chi^2_\nu/\nu$, respectively,
we obtain
\[
 T=\frac{S}{\sqrt V}
 \ \overset{d}{\approx}\
 \frac{Z}{\sqrt Q}\sim t_\nu.
\]
Thus, SA accounts for the variability of the estimated
standard error by replacing the standard normal critical
value with the corresponding Student critical value.

In the example of Section~\ref{m:illustration}, we could apply SA separately at each $x\in\mathcal X$ to obtain an approximation to the distribution of the Studentized estimation error at $x$.
However, to construct a uniform confidence band, we have to approximate the distribution of the supremum of the Studentized estimation errors over $\mathcal X$.
This requires us to account for the dependence across evaluation points.
To this end, we extend SA to the supremum of a Studentized empirical process.

\section{Satterthwaite Approximation for Suprema}
\label{m:method}

Section~\ref{m:definitions} introduces the Studentized empirical process.
In Section~\ref{m:student}, we construct a Student process whose supremum serves as an approximation to that of the Studentized empirical process.
Section~\ref{m:cal} describes how to compute critical values for a given number of degrees of freedom, and Section~\ref{m:fitting} explains how to choose the degrees of freedom.

\subsection{Studentized empirical processes}
\label{m:definitions}

Let $Z_1,\ldots,Z_n$ be independent observations with
common law $P$ on a measurable space, and let $P_n$ be
their empirical measure. We assume $n\ge3$.
We work with a class $\cF$ of standardized functions,
so that $Pf=0$ and $Pf^2=1$ for all $f\in\cF$.
For an observable function $g$ with positive finite
variance, we take $f=(g-Pg)/\sqrt{\Var_P(g)}$.
Following CCK14, we allow the underlying measurable
space, $P$ and $\cF$ to depend on $n$.
For each $f\in\cF$, define
\[
 S_f=\sqrt n P_n f,\qquad
 V_f=\frac1{n-1}\sum_{i=1}^n\{f(Z_i)-P_n f\}^2,\qquad
 T_f=\frac{S_f}{\sqrt{V_f}}.
\]
We refer to $S=(S_f)_{f\in\cF}$ and $T=(T_f)_{f\in\cF}$
as the standardized and Studentized empirical processes,
respectively.
Let $G=(G_f)_{f\in\cF}$ be a centered Gaussian process
with the same covariance function as $S$, given by
$R(f,g)=P(fg)$.
We write
\[
 M_S=\sup_{f\in\cF} S_f,\qquad
 M_T=\sup_{f\in\cF} T_f,\qquad
 M=\sup_{f\in\cF} G_f.
\]
Our object of interest is the distribution of $M_T$.
We use $M_S$ to assess the effect of estimating
standard errors and $M$ to obtain conventional Gaussian
critical values.
For two-sided inference, we include both $f$ and $-f$
in $\cF$, so that $M_T=\sup_{f\in\cF}|T_f|$.

\subsection{A Student process}\label{m:student}

For each $f\in\cF$, the SA in Section~\ref{m:review} gives
a Student $t$ approximation to the distribution of
$T_f=S_f/\sqrt{V_f}$.
To obtain a critical value for $M_T$, we seek a joint
approximation to $(T_f)_{f\in\cF}$.

\step{Step 1. The classical Student process}
The pointwise SA suggests approximating $T_f$ by a process
with Student $t$ marginals.
So, a natural starting point to the extension is the classical Student process \citep{worsley94}.
For a positive integer $\nu$, let $G,G_1,\ldots,G_\nu$
be independent copies of the Gaussian process in
Section~\ref{m:definitions}.
The classical Student process is given by
\[
    \left(\frac{G_f}{\sqrt{V_f^{\mathrm{cl}}}}\right)_{f\in\cF},
    \qquad
    V_f^{\mathrm{cl}}=\frac1\nu\sum_{j=1}^\nu G_j(f)^2.
\]
Each $V_f^{\mathrm{cl}}$ has the $\chi^2_\nu/\nu$ distribution,
and the dependence among the denominators is induced by
using the same $G_1,\ldots,G_\nu$ across $f\in\cF$.
In fact, when $(f(Z_1))_{f\in\cF}$ is Gaussian and
$\nu=n-1$, the classical Student process has exactly
the same finite-dimensional distributions as $T$.

\step{Step 2. Approximating the dependence}
A limitation of the classical Student process for our purposes is that its construction requires $\nu$ independent copies of $G$ to form the denominators.
Consequently, $\nu$ must be an integer, whereas the effective degrees of freedom in \eqref{m:vdf} need not be.

To overcome this limitation, we exploit the fact that
$(V_f^{\mathrm{cl}})_{f\in\cF}$ is an average of $\nu$
independent copies of the process $(G_f^2)_{f\in\cF}$.
This suggests using the central limit theorem to approximate
their joint fluctuations by a single Gaussian process.
Specifically, consider the standardized averages
\[
    \sqrt{\frac{\nu}{2}}\,(V_f^{\mathrm{cl}}-1)
    =\frac{1}{\sqrt{2\nu}}
      \sum_{j=1}^\nu\{G_j(f)^2-1\}.
\]
Since $\Cov\{G_j(f)^2,G_j(g)^2\}=2R(f,g)^2$,
the covariance function of this process is $R(f,g)^2$.
Let $W$ be a centered Gaussian process with this covariance
function, independent of $G$.
For fixed $R$, the multivariate central limit theorem
implies that the standardized averages converge to $W$
in finite-dimensional distributions as $\nu\to\infty$.
This suggests approximating $V_f^{\mathrm{cl}}$ by
$1+\sqrt{2/\nu}\,W_f$, which is well defined for any
$\nu>0$.

\step{Step 3. The joint SA}
The Gaussian approximation in Step~2 does not have the
$\chi^2_\nu/\nu$ distribution required by the pointwise SA.
In particular, it can take negative values.
We therefore seek to retain the dependence structure
suggested by Step~2 while imposing the $\chi^2_\nu/\nu$
marginal distributions of the pointwise SA.

To see what we wish to preserve, consider two functions
$f,g\in\cF$. 
Under the Gaussian approximation in Step~2,
the probability that both squared denominators fall
below their respective fifth percentiles is
\[
    \PP\{W_f\le\Phi^{-1}(0.05),\,
          W_g\le\Phi^{-1}(0.05)\},
\]
where $\Phi$ denotes the standard normal cdf.
We wish to preserve this probability when replacing the
Gaussian marginal distributions by the $\chi^2_\nu/\nu$
distributions. More generally, we wish to preserve such
joint probabilities for any finite collection of functions
and any choice of percentile levels.
This amounts to preserving the Gaussian copula of $W$.

To this end, we match percentiles of the standard
normal distribution $W_f$ with those of the scaled chi-square
distribution $\chi^2_\nu/\nu$.
For example, if $W_f$ is at the fifth percentile of the
standard normal distribution, we use the fifth percentile
of $\chi^2_\nu/\nu$ for the squared denominator at $f$.
More formally, let $\Phi$ and $F_{\chi^2_\nu}$ denote the
standard normal and chi-square cdfs, respectively.
For any $\nu>0$, define
\[
    \widetilde V_f
    =\frac{F_{\chi^2_\nu}^{-1}(\Phi(W_f))}{\nu},
    \qquad f\in\cF.
\]
Since $\Phi(W_f)$ is uniform on $(0,1)$, each
$\widetilde V_f$ has the $\chi^2_\nu/\nu$ distribution.\footnote{For this transformation, see  
\citet[Section~21.1, p.~305]{vdv1998} for example.} 
This transformation preserves the Gaussian
copula of $W$, although the correlation between
$\widetilde V_f$ and $\widetilde V_g$ generally differs
from $R(f,g)^2$.

By independence of $G$ and $W$, each
$G_f/\sqrt{\widetilde V_f}$ has the Student $t_\nu$
distribution.
We thus propose to approximate the distribution of $M_T$
by that of
\begin{equation}\label{m:joint}
    J_\nu
    =\sup_{f\in\cF}\frac{G_f}{\sqrt{\widetilde V_f}}
    =\sup_{f\in\cF}
      \frac{G_f}{\sqrt{F_{\chi^2_\nu}^{-1}(\Phi(W_f))/\nu}}.
\end{equation}
We refer to this approximation as the \emph{joint SA}.
The construction requires only two independent Gaussian
processes and accommodates noninteger degrees of freedom.
We discuss the choice of $\nu$ in Section~\ref{m:fitting}.

\begin{remark}
A natural question is whether it suffices to transform each $G_f$ to have a Student $t_\nu$ distribution and then take the supremum.
This approach, which we call the \emph{marginal SA}, yields exactly the same marginal distributions as the joint SA.
However, it fails to account for changes in dependence due to variance estimation.
Indeed, Proposition~\ref{prop:known} in the Supplement gives an example in which the marginal SA leads to asymptotic undercoverage even when the population correlations are known.
\end{remark}

\subsection{Computation of critical values}\label{m:cal}

To obtain a critical value for $M_T$, we would like to
compute the $(1-\alpha)$-quantile of $J_\nu$ in
\eqref{m:joint}. In practice, however, we cannot simulate
$J_\nu$ directly because $R$ is unknown.
The same difficulty arises in the usual Gaussian
approximation to the supremum of an empirical process.
\citet{cck2014band,cck2014ep} proposed and theoretically justified a multiplier bootstrap procedure in that case.
In this section, we adapt the Gaussian multiplier
bootstrap to the joint SA introduced in
Section~\ref{m:student}.
We defer the choice of the degrees of freedom $\nu$
to Section~\ref{m:fitting}.

Let $Y_{ij}=g_j(Z_i)$ and let $\bar Y_j$ be the sample
mean of the $j$-th coordinate. For two-sided inference,
include both $g_j$ and $-g_j$. Let $\xi_1,\ldots,\xi_n$
be i.i.d.\ standard normal multipliers independent of
the data. The Gaussian multiplier bootstrap in
\citet[Algorithm~1]{cck2014band} uses the conditional
$(1-\alpha)$-quantile of $\widehat M$ given the data, where
\[
  \widehat G_j
  =\frac{\sum_{i=1}^n \xi_i(Y_{ij}-\bar Y_j)}
        {\sqrt{\sum_{i=1}^n(Y_{ij}-\bar Y_j)^2}},
  \qquad
  \widehat M=\max_j\widehat G_j .
\]
Conditional on the data, the $\widehat G_j$ are jointly
Gaussian with the sample correlations of the coordinates.

We divide each $\widehat G_j$ by the same factor before
taking the maximum. This gives the sample correlation
between the multipliers and the $j$-th coordinate,
\[
  \rho_j
  =\frac{\widehat G_j}{\sqrt{\sum_{i=1}^n(\xi_i-\bar\xi)^2}},
  \qquad
  \bar\xi=\frac1n\sum_{i=1}^n\xi_i .
\]
For Gaussian multipliers, this common divisor is independent
of the $\rho_j$ conditional on the data. Thus the $\rho_j$
have the same pairwise correlations as the $\widehat G_j$.
By the classical result for sample correlations
\citep[Section~34]{fisher1925},
\[
  T_j^*=\frac{\sqrt{n-2}\,\rho_j}{\sqrt{1-\rho_j^2}}
  \sim t_{n-2}
  \qquad\text{conditional on the data}.
\]
Then, let $F_\nu$ denote the Student $t_\nu$ cdf
and write $q_\nu(x)=F_\nu^{-1}(\Phi(x))$. 
For any fixed
$\nu>0$, we match percentiles as in Step~3 of
Section~\ref{m:student},
\[
  \underbrace{T_j^*}_{t_{n-2}}
  \ \longrightarrow\
  \underbrace{F_{n-2}(T_j^*)}_{\mathrm{Uniform}(0,1)}
  \ \longrightarrow\
  \underbrace{\Phi^{-1}\!\left(F_{n-2}(T_j^*)\right)}_{N(0,1)}
  \ \xrightarrow{\ q_\nu\ }\
  \underbrace{F_\nu^{-1}\!\left(F_{n-2}(T_j^*)\right)}_{t_\nu}.
\]
These transformations preserve the copula of $(\rho_j)_j$,
although the correlations may change.

\begin{remark}[Implementation]\label{m:implementation}
Choose the number of draws $B$ and the rank $1\le k\le B$
in advance so that $k/(B+1)$ is close to $1-\alpha$.
\begin{enumerate}[label=\textbf{Step \arabic*.},leftmargin=4.3em]
 \item For each $j$, compute $\sqrt{\sum_{i=1}^n(Y_{ij}-\bar Y_j)^2}$ and divide each $Y_{ij}-\bar Y_j$ by the corresponding
 square root.
 \item Draw $\xi_{ib}$ independently from $N(0,1)$ for
 $i=1,\ldots,n$ and $b=1,\ldots,B$. In each draw $b$,
 center and scale the multipliers as in Step~1 and use
 the same multipliers for all $j$.
 With $\bar\xi_b=n^{-1}\sum_{i=1}^n\xi_{ib}$, compute
 \begin{equation}\label{m:sphere}
 \begin{aligned}
   r_b&=\max_j
       \frac{\sum_{i=1}^n(\xi_{ib}-\bar\xi_b)(Y_{ij}-\bar Y_j)}
            {\sqrt{\sum_{i=1}^n(\xi_{ib}-\bar\xi_b)^2}\,
             \sqrt{\sum_{i=1}^n(Y_{ij}-\bar Y_j)^2}},\\[4pt]
   C_b&=\Phi^{-1}\left(
        F_{n-2}\left(\frac{\sqrt{n-2}\,r_b}{\sqrt{1-r_b^2}}\right)
                  \right).
 \end{aligned}
 \end{equation}
 \item Let $C_{(k)}$ be the $k$th smallest of the $C_b$.
 Use $q_\nu(C_{(k)})$ as the critical value, with
 $\nu=n-1$ or $\nu=\widehat\nu$ from Section~\ref{m:fitting}.
\end{enumerate}
Theorem~\ref{m:calibrate}  establishes the asymptotic
validity of these critical values for $M_T$.
\end{remark}

\subsection{Choice of the degrees of freedom}\label{m:fitting}

The procedure in Section~\ref{m:cal} uses a common
number of degrees of freedom $\nu$ across coordinates.
We consider two ways to choose $\nu$.
Both are based on selecting the $j$-th coordinate
with probability $w_j$, independently of the data,
where $w_j\ge0$ and $\sum_j w_j=1$.
For two-sided inference, we split each weight equally
between the two signs.
Let $f_j$ denote the standardized version of $g_j$.

\step{Variance matching}
A natural choice is to apply the SA in
Section~\ref{m:review} to the selected coordinate.
Since $\E V_{f_j}=1$ for all $j$, the variance of
the variance ratio of the selected coordinate is
$\sum_j w_j\Var(V_{f_j})$.
Recall that the sample variance of $n$ independent
observations with mean zero and variance one satisfies
\[
  \Var(V_{f_j})
  =\frac1n\left(Pf_j^4-\frac{n-3}{n-1}\right).
\]
Thus, following \eqref{m:vdf}, we set
\begin{equation}\label{m:vmatch}
  \frac1\nu
  =\frac12\sum_j w_j\Var(V_{f_j})
  =\frac1{n-1}
   +\frac1{2n}\sum_j w_j(Pf_j^4-3).
\end{equation}
We estimate $\nu$ by replacing $Pf_j^4$ in
\eqref{m:vmatch} with the sample standardized fourth
moment of the $j$-th coordinate.

\step{Tail probability matching}
Variance matching accounts for the fourth moment of
$f_j$ but ignores the effect of skewness on the
distribution of $T_{f_j}$.
In particular, skewness determines the covariance
between the standardized estimation error and the
variance ratio,
\[
  \Cov(S_{f_j},V_{f_j})=\frac{Pf_j^3}{\sqrt n}.
\]
An alternative is to match the upper tail probability
of the Studentized statistic of the selected coordinate
at the proposed critical value.
Specifically, we choose $\nu$ so that
\[
  \sum_j w_j\,\PP(T_{f_j}\ge z)
  \approx 1-F_\nu(z)
  =1-\Phi(C_{(k)}),
  \qquad z=q_\nu(C_{(k)}).
\]
Since the right-hand side is independent of $\nu$,
we first determine $z$ and then recover $\nu$.
To estimate the left-hand side, we use the moderate
deviation expansion for self-normalized sums of
\citet[Theorem~2.1, (2.5)]{sangge}.
For $z>0$, let $x=z\sqrt{n/(n-1+z^2)}$.
Keeping the leading terms of the expansion gives%
\footnote{Since $V_f=(nP_n f^2-S_f^2)/(n-1)$,
$T_f\ge z$ is equivalent to
$S_f/\sqrt{P_n f^2}\ge x$ when $V_f>0$.}
\[
  \PP(T_{f_j}\ge z)
  \approx
  \{1-\Phi(x)\}
  \exp\left\{
    -\frac{x^3}{3\sqrt n}Pf_j^3
    -\frac{x^4}{12n}Pf_j^4
  \right\}.
\]
Thus, tail probability matching accounts for both
the third and fourth moments of $f_j$.
Under Gaussian sampling, $Pf_j^3=0$ and $Pf_j^4=3$,
so that the exponential factor reduces to
$\exp\{-x^4/(4n)\}$.
Since $T_{f_j}\sim t_{n-1}$ in this case, we obtain
\[
  \frac{\sum_j w_j\PP(T_{f_j}\ge z)}
       {1-F_{n-1}(z)}
  \approx
  \frac{\sum_j w_j
    \exp\left\{-\frac{x^3}{3\sqrt n}Pf_j^3
               -\frac{x^4}{12n}Pf_j^4\right\}}
       {\exp\{-x^4/(4n)\}}.
\]
We estimate the numerator on the right using the
observations and the denominator using the Gaussian
multipliers from Section~\ref{m:cal}.
Supplement~\ref{pd:fitting} describes how we
approximately solve the matching equation and
recover $\widehat\nu$.

\section{Gaussian Approximation}\label{m:results}

In this section, we study the effect of Studentization on the distribution of the supremum of an empirical process.
In Section~\ref{m:limits}, we derive an error bounds for Gaussian approximations to $M_S$ and $M_T$ respectively and use these bounds to characterize the effect of Studentization.
In Section~\ref{m:usualsec}, we give a condition for this effect to be asymptotically negligible, or equivalently, for the usual Gaussian approximation to remain valid after Studentization.

\subsection{The effect of Studentization}\label{m:limits}

The usual Gaussian approximation to $M_T$ uses the distribution of $M$.
Recall that $M$ is the supremum of $G$, which has the same covariance function as the standardized empirical process $S$.
Thus, the usual approximation treats the effect of Studentization as negligible.
To isolate this effect, we use the exact decomposition
\[
 T_f=S_f+S_f(V_f^{-1/2}-1),\qquad V_f>0.
\]
The first term is the standardized empirical process evaluated at $f$, and the second captures the effect of Studentization.

A natural way to approximate the second term is to expand $V_f^{-1/2}$ about one.
To first order, this gives
\[
 T_f\approx S_f-\frac{1}{2}S_f(V_f-1).
\]
The correction still involves the product of $S_f$ and $V_f-1$.
Even if we could approximate these two variables jointly by Gaussian variables, their product would generally be non-Gaussian.

We can avoid this difficulty by working directly with the distribution function of $M_T$.
For fixed $t$ and $V_f>0$, the inequality $T_f\le t$ is equivalent to $S_f\le t\sqrt{V_f}$.
Hence, on the event $\inf_{f\in\cF}V_f>0$,
\[
 M_T\le t
 \quad\Longleftrightarrow\quad
 \sup_{f\in\cF}\{S_f-t(\sqrt{V_f}-1)\}\le t.
\]
Since $2(\sqrt{V_f}-1)=V_f-1-(\sqrt{V_f}-1)^2$, we have the exact identity
\begin{equation}\label{m:decomposition}
 S_f-t(\sqrt{V_f}-1)
 =S_f-\frac{t}{2}(V_f-1)
      +\frac{t}{2}(\sqrt{V_f}-1)^2.
\end{equation}
The coefficient of $V_f-1$ in the linear term has changed from the random quantity $-S_f/2$ to the constant $-t/2$, common to all $f$.
Under the assumptions of Theorem~\ref{m:finite}, the quadratic term is asymptotically negligible for the distributional approximation to $M_T$ (see Supplements~\ref{s:smallproof} and~\ref{s:adjustreplace}).

To approximate the supremum of an empirical process, \citet{cck2014ep} use a centered Gaussian process with the same covariance function.
Following the same idea, we seek to match the covariance function of the linear part of \eqref{m:decomposition},
\[
 L_{t,f}=S_f-\frac{t}{2}(V_f-1),\qquad f\in\cF.
\]
For $f,g\in\cF$ with finite fourth moments, we have
\[
 \Cov(L_{t,f},L_{t,g})
 =R(f,g)-\frac{t}{2}\{\Cov(S_f,V_g)+\Cov(S_g,V_f)\}
   +\frac{t^2}{4}\Cov(V_f,V_g).
\]
Evaluating these covariances gives (Supplement~\ref{s:varianceorigin})
\[
 \begin{aligned}
 \Cov(L_{t,f},L_{t,g})
 &=R(f,g)+\frac{t^2}{2(n-1)}R(f,g)^2\\
 &\quad-\frac{t}{2\sqrt n}\{P(fg^2)+P(f^2g)\}+\frac{t^2}{4n}\{P(f^2g^2)-1-2R(f,g)^2\}.
 \end{aligned}
\]
The last two terms reflect departures of the mixed third and fourth moments from their Gaussian counterparts.
Suppose for the moment that the mixed moments in this expansion agree with those of $G$, so that,
\[
 P(fg^2)=P(f^2g)=0,\qquad P(f^2g^2)=1+2R(f,g)^2
 \qquad\text{for all }f,g\in\cF.
\]
Then
\[
 \Cov(L_{t,f},L_{t,g})
 =R(f,g)+\frac{t^2}{2(n-1)}R(f,g)^2.
\]
Let $W$ be a centered Gaussian process independent of $G$ with covariance function $R(f,g)^2$.
It follows that the Gaussian process
\[
 G_f-\frac{t}{\sqrt{2(n-1)}}W_f,\qquad f\in\cF,
\]
has the same covariance function as $L_t$.
In Section~\ref{m:student}, $W$ arose from the fluctuations of a chi-square process.
Here we have obtained the same $W$ directly from Studentization.
The distributional approximation in Theorem~\ref{m:finite} below does not require exact moment matching.
In particular, the third and fourth terms in the expansion of $\Cov(L_{t,f},L_{t,g})$ may both be nonzero.

Since $W$ is symmetric and independent of $G$, we may reverse its sign without changing the distribution of the Gaussian supremum.
We are thus led to approximate $\PP(M_T\le t)$ by $\PP\{M(t)\le t\}$, where
\[
 M(t)=\sup_{f\in\cF}\left\{G_f+\frac{t}{\sqrt{2(n-1)}}W_f\right\}.
\]
To use the same Gaussian process at every threshold, we approximate the coefficient $t/\sqrt{2(n-1)}$ of $W_f$ in $M(t)$ by $(1+\E M)/\sqrt{2n}$.
Specifically, under the assumptions of Theorem~\ref{m:finite}, for any fixed $C>0$,
\[
 \frac{t}{\sqrt{2(n-1)}}=\frac{1+\E M}{\sqrt{2n}}+O(n^{-1/2})
 \qquad\text{uniformly over } |t-\E M|\le C.
\]
With this replacement, we approximate the distribution of $M_T$ by that of
\begin{equation}\label{m:adjusted}
 M^\dagger=\sup_{f\in\cF}\left\{
       G_f+\frac{1+\E M}{\sqrt{2n}}W_f\right\}.
\end{equation}

\begin{rmk}[Replacing $M(t)$ by $M^\dagger$]\label{rm:weight}
Under the assumptions of Theorem~\ref{m:finite}(i), $M^\dagger=\E M+O_P(1)$ (Supplement~\ref{s:gain}).
By monotonicity, it therefore suffices to compare the distribution functions of $M_T$ and $M^\dagger$ uniformly over $|t-\E M|\le C$ for each fixed $C>0$ and then let $C$ increase.
On this range, Supplement~\ref{s:gain} shows that $M(t)-M^\dagger=o_P((1+\E M)^{-1})$ uniformly in $t$.
Gaussian anti-concentration (Lemma~\ref{s:gpaths}) then gives
\[
 \sup_{|t-\E M|\le C}
 \left|\PP\{M(t)\le t\}-\PP(M^\dagger\le t)\right|=o(1).
 \qedhere
\]
\end{rmk}

We now examine how Studentization affects the accuracy of the usual Gaussian approximation and how the approximation in \eqref{m:adjusted} accounts for this effect.
To this end, we derive finite-sample bounds on the three Kolmogorov distances $d_{\rm K}(M_S,M)$, $d_{\rm K}(M_T,M)$, and $d_{\rm K}(M_T,M^\dagger)$.

To this end, we introduce some notations and a condition. 
Write $\|f\|_{Q,p}$ for the $L^p(Q)$ norm, $e_Q(f,g)=\|f-g\|_{Q,2}$ and $N(\cF,e_Q,\eps)$ for the covering number at radius $\eps$.
We use separable versions of the Gaussian processes.
All limits are taken as $n\to\infty$.

\begin{condition}\label{m:entropy}
The class $\cF$ is pointwise measurable and has a measurable envelope $F_0$ satisfying $\|F_0\|_{P,q}\le b$ for some fixed $q\in[4,\infty]$.
For some $A\ge e$ and $v\ge1$,
\[
 \sup_Q N(\cF,e_Q,\eps\|F_0\|_{Q,2})
 \le (A/\eps)^v,\qquad 0<\eps\le1,
\]
where $Q$ ranges over finitely supported probability measures.
Here $A$, $v$ and $b$ may vary with $n$.
\end{condition}

Condition~\ref{m:entropy} is standard in empirical process theory (cf.~(A1)--(A3) in \citet{cck2014ep}).
Under this condition, we obtain the following bounds on the three Kolmogorov distances.
\begin{theorem}\label{m:finite}\prooflink{s:proofone}
Suppose that Condition~\ref{m:entropy} holds.
Then, for every $n\ge3$,
\[
 \begin{aligned}
 d_{\rm K}(M_S,M)&\lesssim 1\wedge r_{1n}\wedge r_{2n},\\
 d_{\rm K}(M_T,M)&\lesssim 1\wedge r_{1n},\\
 d_{\rm K}(M_T,M^\dagger)&\lesssim 1\wedge r_{1n}\wedge r_{2n},
 \end{aligned}
\]
where $r_{1n}$ and $r_{2n}$ are defined in
\eqref{m:rateone} and \eqref{m:ratetwo} below, respectively.
In particular, if $r_{1n}\wedge r_{2n}\to0$, then
$\PP(\inf_{f\in\cF}V_f>0)\to1$ and
\[
 d_{\rm K}(M_S,M)\to0,\qquad
 d_{\rm K}(M_T,M^\dagger)\to0.
 \qedhere
\]
\end{theorem}

Theorem~\ref{m:finite} gives an upper bound of order $r_{1n}$ on the error of the usual Gaussian approximation for both $M_S$ and $M_T$.
However, the alternative bound of order $r_{2n}$ for $M_S$ does not hold for $M_T$.
By incorporating the second Gaussian process $W$ into the approximation to $M_T$, we obtain the same error bound as for $M_S$.
In particular, the first and third inequalities in Theorem~\ref{m:finite} give, uniformly in $t$,
\[
 \underbrace{\PP(M_T\le t)-\PP(M_S\le t)}_{\text{effect of Studentization}}
 =
 \underbrace{\PP(M^\dagger\le t)-\PP(M\le t)}_{\text{effect of the second Gaussian process}}
 +O(r_{1n}\wedge r_{2n}).
\]
Thus, if $r_{1n}\wedge r_{2n}\to0$, adding $(1+\E M)W/\sqrt{2n}$ to $G$ asymptotically reproduces the effect of estimating the standard errors on the distribution of the supremum.
We next specify the two rates in Theorem~\ref{m:finite}.

\paragraph{Definition of $r_{1n}$ :}
The first rate depends on the size of $\cF$ and the tail of its envelope $F_0$.
Let $K_n=\min\{v\log(Anb),\log(e|\cF|)\}$, where the second term is taken to be $+\infty$ if $\cF$ is infinite.
Let $t_n$ be the smallest $t\ge1$ such that $P[F_0^2\one_{\{F_0>t\}}]\le t^2K_n/n$.
We define
\begin{equation}\label{m:rateone}
 r_{1n}=\frac{(1+\E M)t_nK_n}{\sqrt n}.
\end{equation}
Using the moment condition on $F_0$ in Condition~\ref{m:entropy}, we obtain the following upper bound:
\[
 1\wedge r_{1n}\le 1\wedge
 \frac{b(1+\E M)K_n^{1-1/q}}{n^{1/2-1/q}},
\]
where $1/\infty=0$.
For $K_n\le n$, the inequality follows by taking $t=b(n/K_n)^{1/q}$ in the definition of $t_n$.
For $K_n>n$, both sides equal one (Supplement~\ref{s:smallproof}).

\paragraph{Definition of $r_{2n}$ :}
The second rate depends on local covering numbers and on how closely the mixed moments of $(f(Z_1))_{f\in\cF}$ match those of $G$.
The covariance expansion above involves mixed moments of orders three and four.
To bound the approximation error, we also consider mixed moments of order five.
For $j=3,4,5$, define
\[
 \Delta_j=\sup_{f_1,\ldots,f_j\in\cF}
    \left|P(f_1\cdots f_j)-\E(G_{f_1}\cdots G_{f_j})\right|
\]
whenever these moments exist.
Repeated indices are allowed.
Thus $\Delta_3$ bounds the absolute skewness of each $f(Z_1)$ and $\Delta_4$ bounds its absolute excess kurtosis.

To define the local covering numbers, fix $\delta>0$ independently of $n$ and let $\cF(f,\delta)=\{g\in\cF\colon e_P(f,g)\le\delta\}$ for each $f\in\cF$.
We use a separate envelope for each such neighborhood.
For $s>0$, write $\|X\|_{\psi_s}=\inf\{t>0\colon \E\exp((|X|/t)^s)\le2\}$.
Suppose that each $\cF(f,\delta)$ has a measurable envelope $E_f$ with $\|E_f\|_{\psi_1}\le C$ for a constant $C$ independent of $f$ and $n$, and that
\begin{equation}\label{m:local}
 \sup_{f\in\cF}\sup_Q N\big(\cF(f,\delta),e_Q,
          \eps\|E_f\|_{Q,2}\big)\le D\eps^{-u},
                  \qquad 0<\eps\le1 ,
\end{equation}
where $Q$ is as in Condition~\ref{m:entropy}.
Here $D\ge1$ and $u\ge0$ may depend on $n$.
With $H_n=(1+\E M)(1+\log D+u\log n)$, define
\begin{equation}\label{m:ratetwo}
 r_{2n}=H_n\max\left\{n^{-1/3},
       \left(\frac{\Delta_3}{\sqrt n}\right)^{1/3},
       \left(\frac{\Delta_4}{n}\right)^{1/4},
       \left(\frac{\Delta_5}{n^{3/2}}\right)^{1/5}\right\}.
\end{equation}
If either the local envelope bound or the covering bound in \eqref{m:local} is unavailable, we set $r_{2n}=+\infty$.
The implicit constant in the bound involving $r_{2n}$ may depend on $C$ and $\delta$.
The bound based on $r_{1n}$ alone requires neither the local bounds nor fifth moments.

\subsection{Validity of the usual Gaussian approximation}\label{m:usualsec}

In the previous subsection, we showed that introducing a second Gaussian process $W$ allows us to capture the effect of Studentization on the distribution of the supremum.
In this subsection, we examine how omitting this correction affects the accuracy of the distributional approximation.
In particular, we give a necessary and sufficient condition for the usual Gaussian approximation to be valid and characterize the settings in which it fails even though the Gaussian approximation incorporating $W$ is valid.

\begin{theorem}\label{m:usual}\prooflink{v:proofpop}
Suppose that Condition~\ref{m:entropy} holds and $r_{1n}\wedge r_{2n}\to0$.
Then
\[
 d_{\rm K}(M_T,M)\to0
 \quad\Longleftrightarrow\quad K_M(\ell_n)\to0
 \quad\Longleftrightarrow\quad K_{M^\dagger}(\ell_n)\to0,
\]
where
\begin{equation}\label{m:ell}
 K_X(l)=\sup_{t\in\R}\PP(t<X\le t+l)\quad(l>0),
 \qquad
 \ell_n=\frac{(1+\E M)^3}{4n}.
\end{equation}
Moreover,
\[
 \liminf_n d_{\rm K}(M_T,M)>0
 \quad\Longleftrightarrow\quad
 \liminf_n K_M(\ell_n)>0.
 \qedhere
\]
\end{theorem}
By Theorem~\ref{m:finite}, $d_{\rm K}(M_S,M)\to0$.
The triangle inequality and Theorem~\ref{m:usual} then give
\[
 d_{\rm K}(M_T,M_S)\to0
 \quad\Longleftrightarrow\quad K_M(\ell_n)\to0.
\]
Thus, the effect of Studentization on the distribution of the supremum is asymptotically negligible if and only if the largest probability that $M$ assigns to an interval of length $\ell_n$ tends to zero.
If $\liminf_n K_M(\ell_n)>0$, the usual Gaussian approximation remains valid for $M_S$, but its error for $M_T$ is bounded away from zero.
By Theorem~\ref{m:finite}, the approximation based on $M^\dagger$, which incorporates $W$, remains valid for $M_T$ even in this case.

The anti-concentration inequality of \citet[Theorem~2.1]{cck2014band} gives
\[
 K_M(\ell_n)\le 2\ell_n(1+\E M)=\frac{(1+\E M)^4}{2n}.
\]
Hence, we may omit $W$ if $(1+\E M)^4/n\to0$.
When this sufficient condition fails, the validity of the usual Gaussian approximation can depend on the correlation structure even for the same dimension and sample size.
To illustrate this point, consider two-sided simultaneous confidence intervals for $d$ means with $n\asymp(\log d)^2$ under the assumptions of Theorem~\ref{m:usual}.
We compare uncorrelated coordinates with coordinates that have a fixed common correlation $\rho\in(0,1)$.
In both cases, $\ell_n\asymp1/\sqrt{\log d}$.
For uncorrelated coordinates, $M$ fluctuates on the scale of $\ell_n$.
Thus, $\liminf_n K_M(\ell_n)>0$ and the usual Gaussian approximation fails.
With common correlation $\rho$, $M-\sqrt{2(1-\rho)\log d}$ converges in distribution to $\sqrt{\rho}\,|Z|$, where $Z\sim N(0,1)$.
Since the limiting distribution is continuous and $\ell_n\to0$, we have $K_M(\ell_n)\to0$ and the usual Gaussian approximation remains valid.

\section{Satterthwaite-Type Approximation}\label{m:sa}

In Section~\ref{m:results}, we showed how an additional Gaussian process $W$ captures the effect of Studentization on the distribution of the supremum of the empirical process.
In this section, we show that the proposed joint SA asymptotically reproduces this correction.
In Section~\ref{m:representations}, we derive conditions under which the joint SA provides a valid approximation to the distribution of $M_T$ under given correlation structures and degrees of freedom.
In Section~\ref{m:caltheory}, we establish the validity of the critical value obtained by the procedure described in Sections~\ref{m:cal} and~\ref{m:fitting}.

\subsection{A Gaussian approximation to the joint SA}\label{m:representations}

We first examine how the denominators in the joint SA affect the distribution of $J_\nu$.
Recall from Section~\ref{m:student} that, for a positive integer $\nu$, the squared denominators of the classical Student process are $V_f^{\rm cl}=\nu^{-1}\sum_{j=1}^\nu G_j(f)^2$.
By the Gaussian moment formula, $\sqrt{\nu/2}\,(V_f^{\rm cl}-1)$ has covariance function $R(f,g)^2$.
The joint SA uses a centered Gaussian process $W$ with this covariance function, independent of $G$, to couple the chi-square quantiles across $f$.
For $0<\nu<\infty$, \eqref{m:joint} gives
\[
 J_\nu=\sup_{f\in\cF}\frac{G_f}{\sqrt{\widetilde V_f}},
 \qquad
 \widetilde V_f=\frac{F_{\chi^2_\nu}^{-1}(\Phi(W_f))}{\nu}.
\]
For $\nu=\infty$, we set $\widetilde V_f=1$, so that $J_\infty=M$.
As in Section~\ref{m:limits}, we fix $t$ and write
\[
 J_\nu\le t
 \quad\Longleftrightarrow\quad
 \sup_{f\in\cF}\{G_f-t(\sqrt{\widetilde V_f}-1)\}\le t.
\]
Inverting the uniform expansion of the incomplete gamma function in \citet[p.~756]{temme1992} gives, for $|w|=o(\sqrt{\nu})$ as $\nu\to\infty$,
\[
 \sqrt{\frac{F_{\chi^2_\nu}^{-1}(\Phi(w))}{\nu}}
 =1+\frac{w}{\sqrt{2\nu}}
     +O\!\left(\frac{1+w^2}{\nu}\right).
\]
Setting $w=W_f$ gives the linear approximation $G_f-tW_f/\sqrt{2\nu}$ inside the supremum.
Since $W$ is symmetric and independent of $G$, we may reverse its sign in distribution.
The resulting supremum differs from $M(t)$ in Section~\ref{m:limits} only in the coefficient of $W_f$, which is $t/\sqrt{2\nu}$ in place of $t/\sqrt{2(n-1)}$.
Suppose that the conditions for convergence in Theorem~\ref{m:finite} hold and that
\begin{equation}\label{m:df}
 (1+\E M)^4\left|\frac1\nu-\frac1{n-1}\right|\to0.
\end{equation}
For $t=\E M+O(1)$, we can then linearize the denominator and replace $t/\sqrt{2\nu}$ by $(1+\E M)/\sqrt{2n}$ with an error of $o(1)$ in the cdf at $t$ (Step~2 of the proof of Proposition~\ref{prop:gauss} and Supplement~\ref{s:gain}).
We thus obtain the same Gaussian supremum $M^\dagger$ as in \eqref{m:adjusted}.

We now compare the joint SA with the marginal SA introduced in Section~\ref{m:student}.
For each fixed $f\in\cF$ and $0<\nu<\infty$, $G_f/\sqrt{\widetilde V_f}$ and $q_\nu(G_f)$ have the same $t_\nu$ distribution.
The distributions of the two suprema can therefore differ only through the dependence across $f$.
Since $q_\nu$ is increasing, the supremum in the marginal SA is $q_\nu(M)$.
Under the conditions above, $q_\nu(M)$ and $\sqrt{1+(1+\E M)^2/(2n)}\,M$ are asymptotically equivalent in Kolmogorov distance.
To express this change of scale in the form of \eqref{m:adjusted}, let $G'$ be a copy of $G$ independent of $(G,W)$.
By Gaussianity, replacing $W$ by $G'$ in \eqref{m:adjusted} gives exactly this rescaled $M$ in distribution.

We summarize the three Gaussian representations below.
In each column, $X=(X_f)_{f\in\cF}$ denotes the corresponding Gaussian process.
We write $s=(1+\E M)/\sqrt{2n}$ and $r=R(f,g)$.
\[
\setlength{\arraycolsep}{1.5em}
\begin{array}{@{}lccc@{}}
 \toprule
 & \text{Gaussian} & \text{Marginal SA} & \text{Joint SA}\\
 \midrule
 \text{Reference variable} & M & q_\nu(M) & J_\nu\\[3pt]
 \text{Gaussian process } X_f & G_f & G_f+sG'_f & G_f+sW_f\\[3pt]
 \text{Supremum } \sup_{f\in\cF} X_f & M & M^{\rm mar} & M^\dagger\\
 \midrule
 \Var(X_f) & 1 & 1+s^2 & 1+s^2\\[3pt]
 \Cov(X_f,X_g) & r & r+s^2r & r+s^2r^2\\[5pt]
 \operatorname{Corr}(X_f,X_g) & r & r & \dfrac{r+s^2r^2}{1+s^2}\\
 \bottomrule
\end{array}
\]
In their Gaussian representations, both SAs increase the variance at each $f$ by $s^2$.
The marginal SA preserves the correlation function of $G$ because $G'$ is an independent copy of $G$.
The joint SA uses $W$ in place of $G'$ and thereby reproduces the covariance structure of the correction for Studentization derived in Section~\ref{m:limits}.

The following theorem shows how this difference in covariance structure affects the validity of the two SAs.

\begin{theorem}\label{m:saresult}\prooflink{v:proofsa}
Suppose that the conditions for convergence in Theorem~\ref{m:finite} hold and that the deterministic degrees of freedom $0<\nu\le\infty$ satisfy \eqref{m:df}.
Then
\[
 \begin{aligned}
 d_{\rm K}(J_\nu,M^\dagger)&\to0,
 &d_{\rm K}(M_T,J_\nu)&\to0,\\
 d_{\rm K}(q_\nu(M),M^{\rm mar})&\to0,
 &d_{\rm K}(M_T,q_\nu(M))&=d_{\rm K}(M^{\rm mar},M^\dagger)+o(1).
 \end{aligned}
 \qedhere
\]
\end{theorem}
Under the assumptions of Theorem~\ref{m:saresult}, the joint SA remains valid even when the effect of Studentization cannot be ignored.
Indeed, if $\liminf_n K_M(\ell_n)>0$, Theorems~\ref{m:usual} and~\ref{m:saresult} give
\[
 \liminf_n d_{\rm K}(M_T,M)>0
 \qquad\text{and}\qquad
 d_{\rm K}(M_T,J_\nu)\to0.
\]
Theorem~\ref{m:saresult} also characterizes when it suffices to adjust the pointwise variances alone.
By the last equality in the theorem, the marginal SA is valid if and only if replacing $W$ by $G'$ in \eqref{m:adjusted} has an asymptotically negligible effect on the distribution of the supremum.

\par\bigskip\noindent
\begin{minipage}{\linewidth}
\begin{rmk}[Studentization and the joint SA]\label{rm:origin}
In Section~\ref{m:limits}, we derived the correction for Studentization without invoking the SA.
The contribution of the sample variances to $\Cov(L_{t,f},L_{t,g})$ led us to $W$.
In the joint SA, the same process enters through the chi-square quantiles in \eqref{m:joint}.
The double arrows below denote equivalent events.
Under the assumptions of Theorem~\ref{m:saresult}, each single arrow connects events whose probabilities differ by $o(1)$.
\[
\begin{array}{@{}l@{\quad}c@{\quad}c@{}}
 & \text{Studentization} & \text{Joint SA}\\[4pt]
 \text{Original event} &
 \displaystyle M_T=\sup_f\frac{S_f}{\sqrt{V_f}}\le t &
 \displaystyle J_\nu=\sup_f\frac{G_f}{\sqrt{\widetilde V_f}}\le t\\[2pt]
 & \Updownarrow & \Updownarrow\\[1pt]
 \text{Reformulation} &
 \displaystyle\sup_f\{S_f-t(\sqrt{V_f}-1)\}\le t &
 \displaystyle\sup_f\{G_f-t(\sqrt{\widetilde V_f}-1)\}\le t\\[1pt]
 & \downarrow & \downarrow\\[1pt]
 \text{Gaussian approximation} &
 \displaystyle\sup_f\left\{G_f+\frac{t}{\sqrt{2(n-1)}}W_f\right\}\le t &
 \displaystyle\sup_f\left\{G_f+\frac{t}{\sqrt{2\nu}}W_f\right\}\le t\\[2pt]
 & \searrow & \swarrow\\[1pt]
 \text{Common approximation} &
 \multicolumn{2}{c}{\displaystyle
 M^\dagger=\sup_f\left\{G_f+\frac{1+\E M}{\sqrt{2n}}W_f\right\}\le t}
\end{array}
\]
Thus the joint SA reproduces both $W$ and its coefficient in \eqref{m:adjusted}.
\end{rmk}
\end{minipage}

\subsection{Validity of the proposed critical value}\label{m:caltheory}

We show that the critical value implemented as in Sections~\ref{m:cal} and~\ref{m:fitting} yields asymptotically correct simultaneous coverage.

We compute $C_1,\ldots,C_B$ in \eqref{m:sphere} on a common nonempty deterministic finite grid $\cF_g\subseteq\cF$.
Let $\delta_g=\sup_{f\in\cF}\min_{g\in\cF_g}e_P(f,g)$ and suppose that
\begin{equation}\label{m:grid}
 (1+\E M)\delta_g\sqrt{v\log(e^2 A b/\delta_g)}\to0,
\end{equation}
where the left-hand side is zero if $\delta_g=0$.

\begin{theorem}\label{m:calibrate}\prooflink{v:proofboot}
Suppose that the conditions for convergence in Theorem~\ref{m:finite} hold and that $\cF_g$ satisfies \eqref{m:grid}.
Choose $B$ and $k$ in advance so that $k/(B+1)$ stays bounded away from zero and one.
Take $\nu=n-1$ or estimate $\nu$ by either method in Section~\ref{m:fitting} using deterministic weights.
Then
\[
 \PP\{M_T\le q_\nu(C_{(k)})\}=\frac{k}{B+1}+o(1).
 \qedhere
\]
\end{theorem}

We compare the three procedures using the same grid, multiplier draws and rank.
Both SAs use the same $\nu$.
Let $\widehat M_{(k)}$ be the $k$th smallest of the $B$ Gaussian multiplier maxima in Section~\ref{m:cal}.
The coverage probabilities are
\[
\begin{array}{@{}l@{\qquad}l@{}}
 \text{Gaussian}    & \pi_G=\PP\{M_T\le\widehat M_{(k)}\},\\[3pt]
 \text{Marginal SA} & \pi_M=\PP\{M_T\le q_\nu(\widehat M_{(k)})\},\\[3pt]
 \text{Joint SA}    & \pi_J=\PP\{M_T\le q_\nu(C_{(k)})\}.
\end{array}
\]

\begin{corollary}\label{m:gaincor}\prooflink{s:gainproof}
Under the assumptions of Theorem~\ref{m:calibrate}, $\pi_G\le\pi_M+o(1)$ and $\pi_M\le\pi_J+o(1)$.
For fixed $B$ and $k$,
\[
 \liminf_n d_{\rm K}(M_T,M)>0
 \quad\Longleftrightarrow\quad
 \liminf_n(\pi_J-\pi_G)>0
 \quad\Longleftrightarrow\quad
 \liminf_n(\pi_J-\pi_M)>0.
 \qedhere
\]
\end{corollary}
Thus, for fixed $B$ and $k$, the coverage gains from the joint SA persist if and only if the effect of Studentization persists.

\section{Simulations for High-Dimensional Means}\label{m:means}
\label{m:skew}\label{m:nmeans}

We compare simultaneous $95\%$ confidence intervals for $d$ means under normal and skewed factor distributions with the same correlations.

We divide the $d=rm$ coordinates into $r$ groups of size $m$.
For a single observation, the $j$th coordinate in group $a$ is
\begin{equation}\label{m:factor}
 Y_{aj}=\sqrt{\rho}\,U_a+\sqrt{1-\rho}\,E_{aj},
 \qquad a=1,\ldots,r,\quad j=1,\ldots,m,
\end{equation}
where the factors $U_a$ and $E_{aj}$ are mutually independent.
We draw all factors from the standard normal distribution in the first experiment and from the centered exponential distribution $\mathrm{Exp}(1)-1$ in the second.
In both cases, distinct coordinates have correlation $\rho=3/4$ within groups and zero across groups.
We set $m=r^3$, so $r=5$ and $10$ give $d=625$ and $10{,}000$, respectively.

\begin{rmk}\label{rm:known}
With normal factors, $M_S$ has the law of $M$, and both SAs with $\nu=n-1$ reproduce the exact $t_{n-1}$ marginals of the Studentized means.
Proposition~\ref{prop:known} compares population quantiles when $(\log d)^2/n\to\tau\in(0,\infty)$.
Even with known correlations, the Gaussian and marginal SA quantiles yield asymptotic undercoverage, whereas the joint SA attains the nominal level.
We leave a characterization of this ordering for general distributions and correlation matrices to the next revision.
\end{rmk}

For each design and $n\in\{25,50,100,250\}$, we generate $20{,}000$ samples of $n$ independent observations.
We form the intervals $\bar Y_{aj}\pm c\,s_{aj}/\sqrt n$, where $s_{aj}^2$ is the sample variance with divisor $n-1$.
We compute $c$ for the three procedures in Section~\ref{m:caltheory} using the same $B=999$ Gaussian multiplier draws and rank $k=950$.
Both SAs use the same degrees of freedom, either $\nu=n-1$ or one of the two estimates in Section~\ref{m:fitting}.
We assign equal weights to the $d$ coordinates, split each weight equally between the two signs and use $C_{(950)}$ for tail probability matching.

Table~\ref{m:meantab} reports simultaneous coverage probabilities and mean interval lengths.
With normal factors, $d=10{,}000$ and $n=25$, coverage is $59.84\%$ for the Gaussian procedure and, with $\nu=n-1$, $89.68\%$ for the marginal SA and $95.31\%$ for the joint SA.
The joint SA thus gains $5.63$ percentage points over the marginal SA (paired Monte Carlo standard error $0.16$).
With tail probability matching, the joint SA gives similar coverage ($95.19\%$), with a mean interval length of $2.0721$ compared with $1.5842$ for the Gaussian procedure.

With exponential factors, both estimators of $\nu$ bring the coverage of the joint SA closer to $95\%$ for all eight combinations of $d$ and $n$.
At $d=10{,}000$ and $n=25$, coverage rises from $73.74\%$ with $\nu=n-1$ to $84.84\%$ with variance matching and $84.18\%$ with tail probability matching, still well below the nominal level.
Increasing $n$ to $250$ raises these probabilities to $89.66\%$, $92.10\%$ and $95.73\%$.

\begin{table}[!htbp]
\centering
\caption{Simultaneous 95\% confidence intervals for $d$ means.}
\label{m:meantab}
\tablefont
\begingroup
\renewcommand{\arraystretch}{1}
\setlength{\tabcolsep}{1.5pt}
\begin{tabular*}{\linewidth}{@{\extracolsep{\fill}}lrrc*{6}{wc{33pt}}c*{2}{wc{35pt}}@{}}
\toprule
&&&\multicolumn{7}{c}{Simultaneous coverage (\%)}
 &\multicolumn{3}{c}{Mean length}\\
\cmidrule(lr){4-10}\cmidrule(l){11-13}
&&&&\multicolumn{2}{c}{$\nu=n-1$}
 &\multicolumn{2}{c}{Variance matching}
 &\multicolumn{2}{c}{Tail matching}
 &&\multicolumn{2}{c}{Joint SA}\\
\cmidrule(lr){5-6}\cmidrule(lr){7-8}\cmidrule(lr){9-10}\cmidrule(l){12-13}
Factors & $d$ & $n$ & Gauss & Marginal & Joint & Marginal & Joint & Marginal & Joint & Gauss & Variance & Tail\\
\midrule
Normal & 625 & 25 & 79.04 & 92.80 & 95.11 & 91.69 & 94.26 & 92.56 & 95.10 & 1.3999 & 1.6727 & 1.7020 \\
 &  & 50 & 88.75 & 93.88 & 94.93 & 93.64 & 94.75 & 93.88 & 94.88 & 1.0042 & 1.0953 & 1.0999 \\
 &  & 100 & 92.36 & 94.81 & 95.28 & 94.77 & 95.24 & 94.81 & 95.30 & 0.7144 & 0.7458 & 0.7465 \\
 &  & 250 & 94.33 & 95.11 & 95.36 & 95.10 & 95.33 & 95.11 & 95.35 & 0.4535 & 0.4613 & 0.4614 \\
\addlinespace[4pt]
 & 10,000 & 25 & 59.84 & 89.68 & 95.31 & 87.61 & 93.82 & 89.55 & 95.19 & 1.5842 & 2.0236 & 2.0721 \\
 &  & 50 & 82.49 & 93.17 & 94.99 & 92.71 & 94.73 & 93.12 & 94.95 & 1.1429 & 1.2849 & 1.2920 \\
 &  & 100 & 89.87 & 94.09 & 95.04 & 94.03 & 94.93 & 94.09 & 95.05 & 0.8148 & 0.8628 & 0.8640 \\
 &  & 250 & 93.12 & 94.57 & 94.94 & 94.56 & 94.93 & 94.58 & 94.94 & 0.5177 & 0.5296 & 0.5297 \\
\midrule
Exponential & 625 & 25 & 62.24 & 77.05 & 80.64 & 83.06 & 86.64 & 85.58 & 88.65 & 1.3860 & 1.8624 & 1.9113 \\
 &  & 50 & 77.30 & 83.96 & 85.42 & 89.01 & 90.25 & 92.46 & 93.61 & 0.9993 & 1.1844 & 1.2594 \\
 &  & 100 & 85.49 & 88.19 & 88.75 & 91.08 & 91.68 & 94.22 & 94.61 & 0.7134 & 0.7837 & 0.8337 \\
 &  & 250 & 90.97 & 91.85 & 92.16 & 93.26 & 93.50 & 95.20 & 95.28 & 0.4531 & 0.4719 & 0.4904 \\
\addlinespace[4pt]
 & 10,000 & 25 & 39.32 & 64.77 & 73.74 & 76.93 & 84.84 & 76.28 & 84.18 & 1.5735 & 2.3507 & 2.3102 \\
 &  & 50 & 60.97 & 74.52 & 78.18 & 84.77 & 87.90 & 89.32 & 91.76 & 1.1419 & 1.4336 & 1.5064 \\
 &  & 100 & 76.24 & 82.43 & 84.01 & 88.89 & 90.06 & 93.78 & 94.59 & 0.8158 & 0.9232 & 0.9953 \\
 &  & 250 & 87.14 & 89.16 & 89.66 & 91.73 & 92.10 & 95.49 & 95.73 & 0.5180 & 0.5461 & 0.5792 \\
\bottomrule
\end{tabular*}
\endgroup
\ptable{Gauss denotes the Gaussian multiplier procedure.
Marginal and Joint denote the marginal and joint SA, respectively.
Lengths are averaged over all $d$ coordinates and $20{,}000$ samples.}
\end{table}

\section{Simulations for Kernel Density Estimation}\label{m:kde}

We return to the example in Section~\ref{m:illustration} to examine how much of the coverage lost to Studentization we can recover by adjusting the critical value alone.
We use the same samples, grid and multiplier draws.
In \eqref{m:pairbands}, we retain the estimated standard errors $\widehat e_h(x)$ and replace the Gaussian critical value $c_T$ by the critical value from the marginal or joint SA.
When estimating $\nu$, we split the weight at each grid point equally between the two signs.

Table~\ref{m:kdetab} reports the simultaneous coverage and mean width of the confidence bands for $b$.
For the mixture density at $n=100$, estimating the standard errors reduces coverage from $95.54\%$ to $83.00\%$ (Table~\ref{m:anchor}).
The joint SA with tail probability matching raises coverage to $91.92\%$, recovering $8.92$ of the $12.54$ percentage points lost to Studentization.
The mean width of the band increases from $0.1839$ to $0.2176$.

In this experiment, the choice of $\nu$ matters more for coverage than the choice between the two SAs.
When the two SAs use the same degrees of freedom, their coverage probabilities differ by at most $0.32$ percentage points in Table~\ref{m:kdetab}.
For both SAs, variance matching brings coverage closer to $95\%$ than setting $\nu=n-1$ does, and tail probability matching brings it closer still.
This ordering holds for both densities at every sample size.

Figure~\ref{m:kdesa} compares the coverage of the joint SA band under tail probability matching with that of the standardized and Studentized bands in Figure~\ref{m:motivation}.
At $n=100$, the joint SA recovers more than half of the coverage lost to Studentization for both densities and both targets, although coverage remains below $95\%$ in all four cases.

\noindent\begin{minipage}{\linewidth}
\captionsetup{type=table}
\centering
\caption{Uniform 95\% confidence bands for the density $b$.}
\label{m:kdetab}
\tablefont
\begingroup
\setlength{\tabcolsep}{2pt}
\begin{tabular*}{\linewidth}{@{\extracolsep{\fill}}lrc*{6}{wc{33pt}}c*{2}{wc{35pt}}@{}}
\toprule
&&\multicolumn{7}{c}{Simultaneous coverage (\%)}
 &\multicolumn{3}{c}{Mean width}\\
\cmidrule(lr){3-9}\cmidrule(l){10-12}
&&&\multicolumn{2}{c}{$\nu=n-1$}
 &\multicolumn{2}{c}{Variance matching}
 &\multicolumn{2}{c}{Tail matching}
 &&\multicolumn{2}{c}{Joint SA}\\
\cmidrule(lr){4-5}\cmidrule(lr){6-7}\cmidrule(lr){8-9}\cmidrule(l){11-12}
Density & $n$ & Gauss & Marginal & Joint & Marginal & Joint
 & Marginal & Joint & Gauss & Variance & Tail\\
\midrule
Normal & 100 & 86.02 & 87.24 & 87.54 & 88.62 & 88.88 & 92.82 & 92.86 & 0.1495 & 0.1583 & 0.1746 \\
 & 250 & 89.14 & 89.66 & 89.80 & 91.18 & 91.36 & 94.30 & 94.40 & 0.1162 & 0.1200 & 0.1282 \\
 & 500 & 91.56 & 91.76 & 91.78 & 92.70 & 92.72 & 94.68 & 94.66 & 0.0949 & 0.0970 & 0.1017 \\
 & 1,000 & 92.18 & 92.36 & 92.46 & 92.96 & 92.98 & 94.42 & 94.52 & 0.0771 & 0.0782 & 0.0808 \\
 & 2,000 & 93.98 & 94.02 & 94.10 & 94.42 & 94.46 & 95.28 & 95.36 & 0.0623 & 0.0629 & 0.0644 \\
 & 5,000 & 94.28 & 94.28 & 94.20 & 94.44 & 94.52 & 95.16 & 95.14 & 0.0468 & 0.0470 & 0.0477 \\
\midrule
Mixture & 100 & 83.00 & 84.64 & 84.86 & 86.82 & 86.88 & 91.70 & 91.92 & 0.1839 & 0.1950 & 0.2176 \\
 & 250 & 87.68 & 88.28 & 88.32 & 89.62 & 89.94 & 93.48 & 93.56 & 0.1409 & 0.1457 & 0.1566 \\
 & 500 & 89.26 & 89.64 & 89.60 & 90.58 & 90.60 & 93.62 & 93.50 & 0.1143 & 0.1168 & 0.1229 \\
 & 1,000 & 91.32 & 91.52 & 91.62 & 92.24 & 92.24 & 94.02 & 94.16 & 0.0921 & 0.0935 & 0.0969 \\
 & 2,000 & 92.34 & 92.40 & 92.34 & 92.74 & 92.64 & 94.18 & 94.24 & 0.0741 & 0.0748 & 0.0767 \\
 & 5,000 & 93.22 & 93.28 & 93.30 & 93.70 & 93.68 & 94.74 & 94.66 & 0.0553 & 0.0556 & 0.0564 \\
\bottomrule
\end{tabular*}
\endgroup
\ptable{Gauss denotes the Gaussian multiplier procedure.
Marginal and Joint denote the marginal and joint SA, respectively.
Each row uses \nKDE{} samples.
We average widths over $\mathcal X_g$ and across samples.}
\end{minipage}\par\bigskip

\noindent\begin{minipage}{\linewidth}
\centering
\captionsetup{type=figure}
\resizebox{.96\linewidth}{!}{%
\begin{tikzpicture}[x=1bp,y=-1bp]
\saPanels{4.8}
\draw[saLine,saBlue] (29.55,306.46)--++(20.85,0);
\draw[saRing] (39.9750,306.46) circle[radius=2bp];
\node[saText=9.1,anchor=base west] at (54.950,309.65) {Standardized};
\draw[saLine,saRed] (112.65,306.46)--++(20.85,0);
\saSquare{123.0750,306.46}
\node[saText=9.1,anchor=base west] at (138.050,309.65) {Studentized};
\draw[saLine,saGreen] (191.5,306.46)--++(20.85,0);
\saTriangle{201.9250,306.46}
\node[saText=9.1,anchor=base west] at (216.900,309.65) {Joint SA (tail probability matching)};
\draw[saNominal] (358.28,306.46)--++(20.85,0);
\node[saText=9.1,anchor=base west] at (383.680,309.65) {Nominal 95\%};
\pgfresetboundingbox
\path[use as bounding box] (0,0) rectangle (462.24,317.376);
\end{tikzpicture}}
\caption{
Simultaneous coverage of nominal 95\% bands.
The blue area shows the gain from the joint SA over the Studentized band.
The orange area shows the gap to the standardized band.
Error bars are as in Figure~\ref{m:motivation}.
For $n\ge 250$, we offset the three series horizontally for clarity.
}
\label{m:kdesa}
\end{minipage}\par\bigskip

\clearpage
\setcounter{page}{1}
\renewcommand{\thepage}{S\arabic{page}}
\setcounter{section}{0}
\renewcommand{\thesection}{S.\arabic{section}}
\renewcommand{\theHsection}{supp.\arabic{section}}
\newcommand{\suppcounter}[1]{\setcounter{#1}{0}%
  \expandafter\def\csname the#1\endcsname{S\arabic{#1}}%
  \expandafter\def\csname theH#1\endcsname{supp.\arabic{#1}}}
\forcsvlist{\suppcounter}{theorem,proposition,corollary,lemma,example,remark,condition,equation,figure,table}
\begingroup
\IfFileExists{t1ntxtlf.fd}{\renewcommand{\rmdefault}{ntxtlf}}{%
  \typeout{Supplement: newtx text fonts unavailable, retaining the main text font.}}
\ifdefined\microtypesetup\microtypesetup{expansion=false,protrusion=false}\fi
\normalfont\normalsize
\baselineskip=18pt
\interdisplaylinepenalty=10000
\renewcommand{\step}[1]{\par\medskip\noindent\phantomsection\textbf{#1}\quad}
\pdfbookmark[0]{Supplementary Material}{part.supplement}
\begin{center}
 {\LARGE\bfseries Supplementary Materials for\\[3pt]
 \parbox{.90\linewidth}{\centering ``\papertitle''}\par}
\end{center}

\section{Proofs of Theorems~\ref{m:finite}--\ref{m:calibrate}}\label{s:mainproof}

We first derive the covariance formula in Section~\ref{m:limits}.
We then prove the two bounds in Theorem~\ref{m:finite} separately.
The remaining proofs use these bounds to compare the reference distributions and to establish coverage.

For a random variable $Y$, let $F_Y$ denote its cdf.
We use left-continuous quantiles and write $\dk(Y,Z)=\sup_t|F_Y(t)-F_Z(t)|$.
An unsubscripted vector norm is Euclidean.
Constants in $\lesssim$ and $O(\cdot)$ may depend on fixed parameters and are uniform in the sizes of the finite sets used to approximate $\cF$.

\subsection{Sample variances and Gaussian suprema}\label{s:varianceorigin}

To compute the covariance of $L_{t,f}=S_f-t(V_f-1)/2$, it suffices to find $\Cov(S_f,V_g)$ and $\Cov(V_f,V_g)$ for all $f,g\in\cF$.
For $Pf^4,Pg^4<\infty$, the Hoeffding decomposition of the sample variance with kernel $(x-y)^2/2$ \citep[Chapter~12]{vdv1998} gives
\[
 n(V_f-1)=\sum_{i=1}^n\{f(Z_i)^2-1\}
       -\frac{2}{n-1}\sum_{i<j} f(Z_i)f(Z_j).
\]
Terms involving distinct sets of observations are uncorrelated, since conditioning on all but one unpaired observation gives zero.
Consequently,
\[
 \Cov(S_f,V_g)=\frac{P(fg^2)}{\sqrt n},\qquad
 \Cov(V_f,V_g)=\frac{P(f^2g^2)-1}{n}+\frac{2R(f,g)^2}{n(n-1)}.
\]
Substitution gives the formula for $\Cov(L_{t,f},L_{t,g})$ in Section~\ref{m:limits}.
Taking $g=f$ also proves both moment identities in Section~\ref{m:fitting}.
The kernel $R^2$ is positive semidefinite since it is the covariance of $(G_f^2-1)/\sqrt2$.

We will use the following bounds to pass from finite sets to $\cF$ and to convert errors in the suprema into errors in their distribution functions.
For brevity, write
\[
 a=1+\E M,\qquad s=\frac{a}{\sqrt{2n}},\qquad
 M^\dagger=\sup_{f\in\cF}(G_f+sW_f).
\]

\begin{lemma}[Gaussian increments and interval probabilities]\label{s:gpaths}
Under Condition~\ref{m:entropy}, $G$ and $W$ have bounded separable versions uniformly continuous in $e_P$ and
\[
  1+\E\sup_f|W_f|\lesssim 1+\E\sup_f|G_f|\asymp a,\qquad
  a^2\lesssim K_n .
\]
If \eqref{m:grid} holds, $a/\sqrt n=O(1)$ and $\pi f$ is an $e_P$-nearest point of the grid, then
\begin{equation}\label{eq:grid}
 a\,\E\sup_f|G_f-G_{\pi f}|+
 \frac{a^2}{\sqrt n}\,\E\sup_f|W_f-W_{\pi f}|\to0 .
\end{equation}
Moreover,
\begin{equation}\label{eq:ac}
                K_M(l)+K_{M^\dagger}(l)\lesssim al,\qquad l>0.
\end{equation}
If $(Z_j)$ is a finite centered Gaussian vector with $\E\max_j|Z_j|\lesssim a$ and $\min_j\Var(Z_j)\ge c^2>0$, then
\begin{equation}\label{eq:offset}
 \sup_{(b_j)}K_{\max_j(Z_j+b_j)}(l)\lesssim al,\qquad l>0,
\end{equation}
where the supremum is over all deterministic offsets and the constant may depend on $c$.
\end{lemma}
\begin{proof}
We control the increments by the entropy integral and the interval probabilities by Gaussian anti-concentration.

\step{Step 1. Bounds for the suprema and their increments.}
We first extend the covering bound to $Q=P$ up to a constant change of radius, following \citet[Supplement, Section~A.1]{cck2014ep}.
For any finite packing, the empirical distances between its elements and the empirical norm of the envelope converge almost surely to their population counterparts.
Applying Condition~\ref{m:entropy} at a smaller radius therefore bounds the size of the packing.
A maximal packing gives a net at the separation radius \citep[Lemma~4.2.6]{rvhdp}.
The canonical distances for $G$ and $W$ are $e_P$ and $\sqrt{2(1-R^2)}\le\sqrt2\, e_P$, respectively.
The entropy bound of \citet{dudley1967}, in the form given by \citet[Theorem~8.1.3]{rvhdp}, gives $a\lesssim\sqrt{v\log(CAb)}$ by integration up to diameter two.
For finite classes also use the Gaussian union bound $a\lesssim\sqrt{\log(e|\cF|)}$.
For the increments over $e_P(f,g)\le\delta_g$ apply the bound to pairs, covering each index at a constant fraction of the radius.
Integrating up to $C\delta_g$ gives $C\delta_g\sqrt{v\log(e^2 A b/\delta_g)}$ for each expected absolute supremum.
On a countable dense set the same bound with an arbitrary radius tending to zero gives a vanishing expected modulus of continuity, hence almost sure uniform continuity and a continuous extension.
This proves \eqref{eq:grid}, including the case of zero distance by continuity.
The Sudakov--Fernique inequality \citep[Theorem~7.2.11]{rvhdp} gives $\E\sup_f W_f\le\sqrt2\,\E M$.
To treat absolute values, fix $f_0\in\cF$ and bound the two suprema of the signed differences from $f_0$ separately.
For example, $\E\sup_f|G_f|\le\E|G_{f_0}|+2\E M$.

\step{Step 2. Interval probabilities.}
Apply \citet[Theorem~2.1]{cck2014band} to $G$ and $(G+sW)/\sqrt{1+s^2}$.
Both processes are separable, have bounded paths and unit variances, and their expected suprema are $O(a)$.
This gives \eqref{eq:ac}.
For \eqref{eq:offset}, write $\sigma_j^2=\Var(Z_j)$.
By \citet[Corollary~1, (2.9)]{ckgeom}, uniformly in the thresholds $b_j$,
\[
 \PP(Z_j\le b_j+l\ \forall j)-\PP(Z_j\le b_j\ \forall j)
 \le (l/c)\,\E[(\max_j Z_j/\sigma_j)_+]
 \le (l/c^2)\,\E\max_j|Z_j|.
\]
This bound allows singular covariance matrices.
\end{proof}

\subsection{Proof of Theorem~\ref{m:finite}}\label{sec:transfer}
\phantomsection\label{s:proofone}

\begin{proof}
For the bound by $r_{1n}$, it suffices to approximate $M_S$ and $M_T$ by the same maximum of bounded sums.
For the bound by $r_{2n}$, we first replace the observations by Gaussian observations and then account for the fluctuations of their sample variances.

We may work throughout with a countable pointwise dense subclass containing the grid points.
Pointwise convergence implies convergence in $L^2(P)$ by dominated convergence and convergence of the empirical means and variances on every sample.
Thus the subclass also determines the infimum of the sample variances.

\step{Step 1. Approximation by bounded sums for $r_{1n}$.}
Let $L$ be the maximum of the truncated sums in Supplement~\ref{s:smallproof}.
Outside an exceptional event, Lemma~\ref{lem:envnet} bounds both $|M_S-L|$ and $|M_T-L|$ by the same random radius.
Lemma~\ref{lem:envsplit} bounds the probability that $L$ falls within this radius of a given threshold and compares $L$ with $M$.
Hence, by \eqref{s:smalltarget},
\[
 \dk(V,M)\le\dk(V,L)+\dk(L,M)\lesssim r_{1n},
 \qquad V=M_S,M_T .
\]
Since $|M^\dagger-M|\le s\sup_f|W_f|$, conditioning on $W$ and applying Lemma~\ref{s:gpaths} gives
\[
 \dk(M^\dagger,M)\lesssim as\,\E\sup_f|W_f|
 \lesssim a^3/\sqrt n\lesssim r_{1n},
\]
where the last inequality uses $a^2\lesssim K_n$ and $t_n\ge1$.
The triangle inequality gives the same bound for $\dk(M_T,M^\dagger)$.

\step{Step 2. Comparison with a Gaussian sample for $r_{2n}$.}
Suppose the local bounds in Section~\ref{m:limits} hold.
Let $M_S^G$ and $M_T^G$ denote the two statistics computed from $n$ independent copies of $G$.
By Lemma~\ref{lem:rowcomparison} in Supplement~\ref{s:matching}, replacing the sample costs at most $Cr_{2n}$ for either statistic.
Since $M_S^G$ has the law of $M$, this proves $\dk(M_S,M)\lesssim r_{2n}$.
For $M_T^G$ the denominators are still random.
Lemma~\ref{lem:gausslinear} accounts for their variation, giving
\[
 \dk(M_T,M^\dagger)
 \le \dk(M_T,M_T^G)+\dk(M_T^G,M^\dagger)
 \lesssim r_{2n}+\frac{a}{(n-1)^{1/3}}\lesssim r_{2n}.
\]

Combining the bounds and using $\dk\le1$ proves the three inequalities.
Finally, $M^\dagger$ is finite almost surely by Lemma~\ref{s:gpaths}.
Since $F_0$ is finite almost surely, so is $\sup_f|S_f|$.
By our convention for $M_T$, letting the threshold tend to infinity gives
\[
 \PP\big\{\inf_f V_f=0\big\}=\PP(M_T=+\infty)\le\dk(M_T,M^\dagger).
\]
This proves the remaining assertions when $r_{1n}\wedge r_{2n}\to0$.
\end{proof}

\paragraph{Additional results for Theorems~\ref{m:usual}--\ref{m:calibrate}.}
For Theorem~\ref{m:usual}, we need a bound on the difference between $M^\dagger$ and $M$ on the same probability space.
For Theorems~\ref{m:saresult} and~\ref{m:calibrate}, we compare the joint SA and its multiplier implementation with $M^\dagger$.
Write $F$ for the cdf of $M^\dagger$ and put $h=as^2=2\ell_n$.
For $\nu=\infty$ use $F_\infty=\Phi$, $q_\infty(x)=x$ and $J_\infty=M$.

To compare a single multiplier draw with $M^\dagger$, we first use the degrees of freedom in the sample correlation transformation in \eqref{m:sphere}.
Write $\PP_\xi$ for probability over the multipliers conditional on the data and put
\[
 Y_b=q_{n-2}(C_b)=\frac{\sqrt{n-2}\,r_b}{\sqrt{1-r_b^2}}.
\]

If a grid column is constant, set $C_b=Y_b=\wh M_b=0$ for all $b$ and both fitted degrees of freedom to $n-1$.
Theorem~\ref{m:finite} shows that this convention affects probabilities by $o(1)$ under its conditions for convergence.

\begin{lemma}[The statistic and the simulated maximum]\label{s:reference}\prooflink{s:collect}
Suppose that the conditions for convergence in Theorem~\ref{m:finite} hold.
Then
\begin{align}
 &\dk(M_S,M)+\dk(M_T,M^\dagger)\to0,\qquad
       M^\dagger-M=O_P(s+h), \label{eq:bench}\\
 &\sup_f |S_f|=O_P(a),\qquad
       \inf_f V_f\ge 1-o_P(1). \label{eq:good}
\end{align}
If $r_{1n}\to0$, we also have $\sup_f|V_f-1|=o_P(1)$.
For deterministic $\nu$ satisfying \eqref{m:df}, $\dk(J_\nu,M^\dagger)\to0$.
If \eqref{m:grid} holds, then
\begin{equation}\label{eq:ranks}
       \sup_t|\PP_\xi(Y_1\le t)-F(t)|=o_P(1).
       \qedhere
\end{equation}
\end{lemma}

\phantomsection\label{s:collect}
\begin{proof}[Proof of Lemma~\ref{s:reference}]
Theorem~\ref{m:finite} already gives the distributional comparisons in \eqref{eq:bench}.
It remains to bound the difference between the two Gaussian suprema and to verify the assertions about the sample and the simulation.

\step{Step 1. Comparing the reference distributions.}
To apply Lemma~\ref{lem:coef}, we first verify that $a^3/n\to0$.
Indeed, partition the sample sizes according to which rate is smaller.
On the part where $r_{1n}\le r_{2n}$, Lemma~\ref{s:gpaths} gives $a^3/\sqrt n\lesssim r_{1n}\to0$.
On the remaining part, $a/n^{1/3}\le r_{2n}\to0$.
Thus Lemma~\ref{lem:coef} gives $M^\dagger-M=O_P(s+h)$ on the full sequence.
Proposition~\ref{prop:gauss} and the passage to $\cF$ in Supplement~\ref{s:proofreference} give $\dk(J_\nu,M^\dagger)\to0$ under \eqref{m:df}.

\step{Step 2. The sample and the conditional distribution.}
We use the same partition to prove \eqref{eq:good} and, under \eqref{m:grid}, \eqref{eq:ranks}.
When $r_{1n}\to0$, these follow from Lemmas~\ref{lem:envmom} and~\ref{lem:envmult} as shown in Supplement~\ref{sec:envnet}.
Lemma~\ref{lem:envmom} also gives uniform convergence of the sample variances.

When $r_{2n}\to0$, Lemma~\ref{lem:rowcomparison} gives the lower bound on the variances in \eqref{eq:good}.
Applying the bound for $M_S$ to $\cF$ and $-\cF$ gives the other assertion.
For \eqref{eq:ranks}, apply Lemma~\ref{lem:rowcomparison} to one and two multiplier draws on the same data.
This compares the first two moments of the conditional cdf with their Gaussian sample counterparts.
Supplement~\ref{s:mapply} shows how Lemma~\ref{lem:mesh} then gives \eqref{eq:ranks}.
The two cases exhaust the sample sizes.
\end{proof}

\subsection{Proof of Theorem~\ref{m:usual}}\label{v:proofpop}

By Theorem~\ref{m:finite}, it suffices to compare $M^\dagger$ with $M$.
Put $D=\dk(M,M^\dagger)$ and recall that $h=as^2=2\ell_n$.
For $K_Y$ in \eqref{m:ell}, subdivision gives $K_Y(cl)\le\lceil c\rceil K_Y(l)$ for $c,l>0$.
We can therefore use $h$ in place of $\ell_n$.
The upper bound on $|M^\dagger-M|$ in \eqref{eq:bench} will give sufficiency.
For necessity we need the following two lower bounds, according to the size of $h/s=as$.

\begin{lemma}[Lower bounds for the effect of $W$]\label{lem:lower}\prooflink{pf:lower}
Under Condition~\ref{m:entropy}, $D\gtrsim K_M(s)^2$.
If $as\to\infty$ and $s\to0$, then for some universal $c>0$,
\begin{equation}\label{eq:persistent}
                 \PP(M^\dagger\ge M+ch)\to1.
\end{equation}
\end{lemma}

\begin{proof}[Proof of Theorem~\ref{m:usual}]
On any subsequence we may pass to a further subsequence along which $as$ converges in $[0,\infty]$.
If $as\to0$, both concentration conditions and the desired approximation follow directly.
Indeed, $a(M^\dagger-M)=o_P(1)$ by \eqref{eq:bench}.
Since $ah=(as)^2$, \eqref{eq:ac} gives both concentration conditions and $\dk(M,M^\dagger)\to0$.

For the rest of the proof suppose that $\liminf as>0$.

\step{Step 1. Sufficiency of the interval probability condition.}
Since $s=O(h)$, \eqref{eq:bench} gives $M^\dagger-M=O_P(h)$.
For every $L>0$,
\[
 K_{M^\dagger}(h)\le K_M((1+2L)h)+\PP(|M^\dagger-M|>Lh),
\]
and the same bound holds with $M$ and $M^\dagger$ interchanged.
The right-hand side also bounds $\dk(M,M^\dagger)$ by comparing the events at thresholds $t\pm Lh$.
Subdivision and then letting $L\to\infty$ give the equivalence of the two concentration conditions and their sufficiency.

\step{Step 2. Necessity.}
We show that $D\to0$ implies $K_M(h)\to0$.
If $as$ is bounded, subdivision and Lemma~\ref{lem:lower} give $K_M(h)\lesssim K_M(s)\lesssim\sqrt D$.
If $as\to\infty$, then $s\to0$ since $a^3/n\to0$.
By \eqref{eq:persistent}, $F_{M^\dagger}(t)\le F_M(t-ch)+o(1)$ uniformly in $t$, so $K_M(ch)\le D+o(1)$.
Subdivision again gives necessity.
Since $|\dk(M_T,M)-D|\le\dk(M_T,M^\dagger)=o(1)$, the equivalences hold on every subsequence.
A nonnegative sequence has positive lower limit exactly when no subsequence converges to zero, which gives the last assertion.
\end{proof}

\phantomsection\label{pf:lower}
\begin{proof}[Proof of Lemma~\ref{lem:lower}]
For the first bound, we evaluate the perturbed process at a maximizer of $G$.
For the second, we need to allow the maximizing index to change.

\step{Step 1. A lower bound in terms of $K_M(s)$.}
Let $Z$ be standard normal and independent of $G$.
On a finite set, at a maximizing index $I$ of $G$ chosen using $G$ alone, $W_I$ is standard normal conditionally on $G$.
Evaluating the perturbed maximum at $I$ and passing to the full class along increasing finite sets gives
\begin{equation}\label{eq:onecoord}
 F_M(t)-D\le F_{M^\dagger}(t)\le F_{M+sZ}(t),\qquad t\in\R .
\end{equation}
To relate this bound to an interval probability, put
\[
 J(t)=\E[(M+sZ-t)_+-(M-t)_+]
     =s\,\E j((M-t)/s),\qquad
 j(x)=\phi(x)-|x|\Phi(-|x|).
\]
Here $\phi$ is the standard normal density.
The function $j$ is positive, bounded away from zero on $[-1,1]$, and has integral $1/2$ by integration by parts.
Thus $\sup_t J(t)\gtrsim sK_M(s)$ and $\int J(t)\cd t=s^2/2$.
Since both cdfs are continuous, \eqref{eq:onecoord} yields $J'(t)=F_{M+sZ}(t)-F_M(t)\ge-D$.
Positivity and integrability rule out $D=0$.
It follows that
\[
 \frac{J(t)^2}{2D}=\int_0^\infty [J(t)-Du]_+\cd u
 \le\int_0^\infty J(t+u)\cd u\le\frac{s^2}{2}.
\]
Taking the supremum over $t$ gives $D\gtrsim K_M(s)^2$.

\step{Step 2. Comparing the two processes near the maximum.}
Suppose $as\to\infty$ and $s\to0$.
To prove \eqref{eq:persistent}, work first on a finite set.
For $v=\delta s$ with a small fixed $\delta>0$, let $A_v=\{i:G_i\ge M-av^2\}$.
Then
\begin{equation}\label{eq:nearshift}
 M^\dagger-M\ge s\max_{i\in A_v}W_i-av^2.
\end{equation}
To bound the maximum on the right, write $w_G(A)=\E\max_{i\in A}G_i$ for a nonempty deterministic subset $A$ and define $w_W(A)$ similarly.
We first prove that
\begin{equation}\label{eq:widthcomp}
 w_G(A)\le C\{1+w_W(A)\}.
\end{equation}
Take a maximal $1/2$-separated subset of size $N$ in the canonical distance of $W$.
The Sudakov--Fernique inequality \citep[Theorem~7.2.11]{rvhdp} applied to independent normals of variance $1/8$ gives $\sqrt{\log N}\lesssim w_W(A)$.
Assign each index to its nearest center and split each group by the sign of its $G$-correlation with the center.
The absolute correlation is at least $\sqrt{7/8}$.
Within each part, projection onto the center gives pairwise correlations at least $7/8-1/8=3/4$.
Thus the canonical distance of $G$ is bounded by that of $W$ there.
Sudakov--Fernique bounds the expected maximum of $G$ on each part by $w_W(A)$.
By Gaussian concentration \citep[Theorem~5.2.2]{rvhdp}, taking the maximum over the parts adds at most $C\sqrt{\log(2N)}$ in expectation.

It therefore suffices to find a lower bound for $w_G(A_v)$.

\step{Step 3. A shift of order $h$.}
We show that $A_v$ contains an index at which an independent copy of $G$ takes a value of order $av$ with probability tending to one.
Let $G'$ be an independent copy of $G$ and put $M_v=\max_i(G_i\cos v+G'_i\sin v)$.
At each fixed angle the derivative $\dot M_v$ is standard normal, since the velocity vector is independent of the rotated vector and ties have probability zero after merging duplicates.
The paths are absolutely continuous on compact intervals, so $\E|M_v-M|\le v\sqrt{2/\pi}$ for $v>0$.
For $v=\delta s$, this gives $M_v-M=O_P(v)=o_P(av^2)$ since $av\to\infty$.
Since $s\to0$ and $M_v/a\toP1$, the maximizing index $I$ at angle $v$ satisfies
\[
 \begin{aligned}
 G_I&=M_v\cos v-\dot M_v\sin v=M-(1/2+o_P(1))av^2,\\
 G'_I&=M_v\sin v+\dot M_v\cos v=(1+o_P(1))av .
 \end{aligned}
\]
It follows that $I\in A_v$ and $\max_{i\in A_v}G'_i\ge av/2$ with probability tending to one.
Conditionally on $G$, this maximum has expectation $w_G(A_v)$ and differs from it by $O_P(1)$ by Gaussian concentration.
Since $av\to\infty$, we obtain $w_G(A_v)\ge av/3$ with probability tending to one.
Applying \eqref{eq:widthcomp} to the realized set $A_v$ and using the same concentration bound for $W$ gives $\max_{i\in A_v} W_i\ge c_0av$ with probability tending to one, where $c_0>0$ is independent of $\delta$.
Substitution into \eqref{eq:nearshift} gives $M^\dagger-M\ge(c_0\delta-\delta^2)h$ on this event.
Choose $0<\delta<c_0$.

For a separable class, take a deterministic finite subset at each $n$ approximating $M$ from below in $L^1$ to within $o(h)$.
This is possible by monotone convergence along a countable determining set.
Its expected maximum divided by $a$ still tends to one, and the full perturbed supremum dominates the finite one.
This proves \eqref{eq:persistent} with a smaller $c$.

\end{proof}

\paragraph{The examples in Section~\ref{m:usualsec}.}\label{s:quantileexamples}
Let $b=\Phi^{-1}(1-1/(2d))=\sqrt{2\log d}+o(1)$ by Mills' ratio \citep{gordon1941}.
With uncorrelated coordinates and both signs, $\PP\{b(M-b)\le y\}=\{2\Phi(b+y/b)-1\}^d\to\exp(-e^{-y})$ by the same ratio.
With common correlation $\rho$, write the coordinates as $\sqrt\rho\,Z+\sqrt{1-\rho}\,Z_j$ for independent standard normal variables.
Both $\max_j Z_j$ and $\max_j(-Z_j)$ are $b+O_P(1/b)$ by the same calculation.
Thus $M=\sqrt{1-\rho}\,b+\sqrt\rho\,|Z|+O_P(1/b)$.
Gaussian concentration gives $a\asymp b$ in either case, so $h\asymp1/b$ when $n\asymp(\log d)^2$.
The first limit assigns positive mass to any fixed interval of positive length, whereas in the second case uniform cdf convergence to a continuous law after centering gives $K_M(h)\to0$.
Both examples satisfy the convergence assumptions for normal samples since the signed coordinates have singleton neighborhoods of fixed radius and $r_{2n}\lesssim\sqrt{\log d}/n^{1/3}\to0$.

\subsection{Proof of Theorem~\ref{m:saresult}}\label{v:proofsa}
\begin{proof}
The two approximations require different comparisons.
For the joint SA we use $M^\dagger$ directly.
For the marginal SA it suffices to compare $q_\nu(M)$ with a rescaling of $M$.

\step{Step 1. The joint SA.}
Lemma~\ref{s:reference} gives $\dk(J_\nu,M^\dagger)\to0$ under \eqref{m:df}.
By Theorem~\ref{m:finite} and the triangle inequality, $\dk(M_T,J_\nu)\to0$.

\step{Step 2. The marginal SA.}
Set $k_s=\sqrt{1+s^2}$.
The centered Gaussian processes $G+sG'$ and $k_s G$ have the same covariance, so $M^{\rm mar}$ has the law of $k_s M$ by separability.
Since $M=a+O_P(1)$, we first show that for each fixed $L$,
\begin{equation}\label{eq:marwindow}
 \sup_{|t-a|\le L}a|q_\nu(t)-k_s t|\to0 .
\end{equation}
By \eqref{m:df} and $a^3/n\to0$ we have $\nu\to\infty$, $a^3/\nu\to0$ and $a^4|1/\nu-1/n|\to0$.
For bounded $a$ use uniform convergence of $q_\nu$ to the identity on compact intervals.
For $a\to\infty$, \eqref{eq:quant} gives, uniformly on this window,
\[
 q_\nu(t)^2-k_s^2 t^2
 =\frac{t^4}{2}\left(\frac1\nu-\frac1n\right)
   +\frac{t^2(t^2-a^2)}{2n}+o(1)=o(1).
\]
Indeed $t^6/\nu^2=o(1)$, the second term is $O_L(a^3/n)$, and the expansion applies to every sequence in the window, including $\nu=\infty$ by the identity convention.
Dividing by $q_\nu(t)+k_s t\ge t\asymp a$ gives the desired bound.
Every subsequence admits a further subsequence on which $a$ is bounded or $a\to\infty$.

By \eqref{eq:marwindow}, $q_\nu(M)-k_s M=o_P(1/a)$.
For each $\epsilon>0$,
\[
 \dk(q_\nu(M),k_s M)\le
 \PP\{a|q_\nu(M)-k_s M|>\epsilon\}+K_M(2\epsilon/(a k_s)).
\]
The right-hand side tends to zero on letting $n\to\infty$ and then $\epsilon\downarrow0$ by \eqref{eq:ac}.
Finally, the reverse triangle inequality gives
\[
 |\dk(M_T,q_\nu(M))-\dk(M^{\rm mar},M^\dagger)|
 \le \dk(M_T,M^\dagger)+\dk(q_\nu(M),M^{\rm mar}).
\]
Both terms on the right-hand side tend to zero.
\end{proof}

\subsection{Proof of Theorem~\ref{m:calibrate}}\label{v:proofboot}

Write $p_n=k/(B+1)$.
We call the ranks central if $p_n$ stays bounded away from zero and one.
To establish coverage, we first compare the critical value before and after fitting $\nu$.
The same argument will also give, for each of the three choices of $\nu$ in Theorem~\ref{m:calibrate},
\begin{equation}\label{s:actualconditional}
 \sup_t\big|\PP_\xi\{q_\nu(C_1)\le t\}-\PP(M_T\le t)\big|\toP0 .
\end{equation}
The probability in \eqref{s:actualconditional} conditions only on the data and includes all draws used to estimate $\nu$.

\begin{proof}
The fitted draws may be dependent even conditionally on the data.
We therefore use the rank of the draw before estimating the degrees of freedom and control the change in the critical value due to estimation.

\step{Step 1. The rank before estimation.}
Since $s+h=o(1)$, \eqref{eq:bench} and Gaussian concentration give $M^\dagger=a+O_P(1)$.
Write $H(t)=\PP_\xi(Y_1\le t)$.
Conditionally on the sample, the $Y_b=q_{n-2}(C_b)$ are i.i.d.
On the event of positive column lengths $H$ is continuous, since each individual statistic has a Student distribution and the grid is finite.
Hence, conditionally on the data, $U:=H(Y_{(k)})$ has the same distribution as the $k$th order statistic of $B$ independent uniform random variables on $(0,1)$.
In particular, $U\sim\mathrm{Beta}(k,B+1-k)$ \citep[Chapter~6, Theorems~6.2(c) and~6.3(c)]{dasguptaorder}.
On samples with a zero column, define $U$ by an independent draw from this law.
The conditional law of $U$ is now the same for every sample, so $U$ is independent of the data.
By \eqref{eq:ranks},
\begin{equation}\label{eq:urank}
                F(Y_{(k)})=U+o_P(1).
\end{equation}
For central ranks,
\begin{equation}\label{eq:central}
 \lim_{\delta\downarrow0}\sup_n\PP\{U\notin[\delta,1-\delta]\}=0 .
\end{equation}
Indeed, $\Var(U)=p_n(1-p_n)/(B+2)$ tends to zero when $B\to\infty$, and only finitely many beta distributions arise when $B$ is bounded.
Combining \eqref{eq:urank} and \eqref{eq:central} with $M^\dagger=a+O_P(1)$ gives $Y_{(k)}=a+O_P(1)$.
Since $Y_{(k)}=q_{n-2}(C_{(k)})$, we also have $C_{(k)}=a+O_P(1)$.
For $a\to\infty$ use Lemma~\ref{s:quantlemma} at $a\pm L$ for each fixed $L$, and for bounded $a$ use convergence on compact intervals.

Applying the same argument to the first draw, using $H(Y_1)$ on samples with positive grid variances and an independent uniform variable otherwise, gives $C_1=a+O_P(1)$.

\step{Step 2. Estimation of the degrees of freedom.}
By Step~1, Lemma~\ref{thm:fit} applies and gives, for both estimators and trivially for $\nu=n-1$,
\begin{equation}\label{m:fitcondition}
       a^4\left|\frac1\nu-\frac1{n-1}\right|\toP0.
\end{equation}
Hence $a^3/\nu\toP0$ and $a^4|1/\nu-1/(n-2)|\toP0$.
For either $C=C_1$ or $C=C_{(k)}$,
\begin{equation}\label{eq:sub}
                a\{q_\nu(C)-q_{n-2}(C)\}=o_P(1).
\end{equation}
Indeed, when $a\to\infty$, \eqref{eq:quant} gives a difference of squares of order $o_P(1)$ and the sum is at least $2C$ with probability tending to one.
The expansion applies to random arguments by taking almost surely convergent further subsequences of $C/a$, $a^3/\nu$ and the left side of \eqref{m:fitcondition}.
For bounded $a$, use tightness of $C$ and convergence of the quantile maps to the identity uniformly on compact intervals.

\step{Step 3. The fitted distribution and coverage.}
We first apply \eqref{eq:sub} to the first draw and then to the selected order statistic.
For fixed $\epsilon>0$, the conditional probability of an error exceeding $\epsilon$ in \eqref{eq:sub} tends to zero in probability by Markov's inequality.
Thus for $C_1$ the fitted cdf lies between $H(t-\epsilon/a)-o_P(1)$ and $H(t+\epsilon/a)+o_P(1)$ simultaneously in $t$.
Use \eqref{eq:ranks}, \eqref{eq:ac} and \eqref{eq:bench}, then let $\epsilon\downarrow0$, to obtain \eqref{s:actualconditional}.

For the critical value $Q=q_\nu(C_{(k)})$, \eqref{eq:sub}, \eqref{eq:ac} and \eqref{eq:urank} give $F(Q)=U+o_P(1)$.
Set $F(+\infty)=1$ on the exceptional event $M_T=+\infty$.
Since $F$ is continuous, \eqref{eq:bench} implies that the cdf of $F(M_T)$ differs uniformly from the uniform cdf by $o(1)$.
Indeed the inverse images of lower half-lines under $F$ are lower intervals, and $F(M^\dagger)$ is uniform.
By monotonicity, the events $\{M_T\le Q\}$ and $\{F(M_T)\le U\}$ agree whenever $|F(M_T)-U|>\epsilon$ and $|F(Q)-U|\le\epsilon$.
Consequently,
\[
 \begin{aligned}
 \big|\PP(M_T\le Q)-\PP(F(M_T)\le U)\big|
 &\le \PP\{|F(Q)-U|>\epsilon\}\\
 &\quad+\PP\{|F(M_T)-U|\le\epsilon\}.
 \end{aligned}
\]
The first term is $o(1)$, and the second is at most $2\epsilon+o(1)$ by independence of $U$ and the data.
Letting $\epsilon\downarrow0$ yields
\[
 \PP(M_T\le Q)=\PP(F(M_T)\le U)+o(1)=\E U+o(1)=k/(B+1)+o(1).
\]
This argument uses independence only before fitting $\nu$.
\end{proof}

\section{Proof of Corollary~\ref{m:gaincor}}\label{v:comparison}\label{s:gainproof}

To prove Corollary~\ref{m:gaincor}, we first determine how the length of the centered multiplier vector affects the three critical values.
This length cancels in the correlations used by the joint SA and remains random in both competing procedures.

Write $Q_1=\wh M_{(k)}$ and $Q_{1/2}=q_\nu(\wh M_{(k)})$, with $\nu$ as in Theorem~\ref{m:calibrate}.
The subscripts indicate the fraction of the shift $h$ that remains after the adjustment.
For $\theta=1,1/2$, put
\[
 R_\theta(t)=\E F(t+\theta h-sZ),\qquad Z\sim N(0,1),
 \qquad h=as^2=2\ell_n .
\]
Thus $R_\theta$ is the cdf of $M^\dagger+sZ-\theta h$ for $Z$ independent of $M^\dagger$.
The next lemma relates $R_\theta(Q_\theta)$ to the rank of the Gaussian multiplier maximum.
The beta variable below is formed from the Gaussian multiplier maxima and need not coincide with the one in \eqref{eq:urank}.

\begin{lemma}[Multiplier critical values]\label{lem:rad}
Under the assumptions of Theorem~\ref{m:calibrate}, there exists a variable $U\sim\mathrm{Beta}(k,B+1-k)$ independent of the data such that, for both $\theta=1,1/2$,
\begin{align}
 \sup_t\{F(t)-R_\theta(t)\}&=o(1),\label{eq:oconv}\\
 Q_\theta&=Q_1+(1-\theta)h+o_P(1/a),\qquad
 R_\theta(Q_\theta)=U+o_P(1).\label{eq:fixedshift}
\end{align}
\end{lemma}

\begin{proof}
We first compare one draw from each procedure and then apply the comparison at the selected rank.
For one draw, condition on data with positive grid variances, an event of probability tending to one.
Let $D\sim\chi_{n-1}$ and $u$ be the length and direction of the centered multiplier vector.
They are independent and $u$ is uniform on the unit sphere in the centered subspace \citep[Proposition~3.3.2 and Exercise~3.3.7]{rvhdp}.
Write $v_j$ for the centered unit columns, $r=\max_j u^\T v_j$ and $H$ for the common cdf of the $u^\T v_j$.
For two-sided inference on $d\ge n-1$ means, $\sqrt{n-1}\,r$ is the spherical statistic of \citet[Section~4.3]{giessingfan} with the sample correlation matrix, sphere dimension parameter $n-1$ and the maximum norm.
By \eqref{m:sphere},
\[
 C=\Phi^{-1}(H(r)),\qquad Y=q_{n-2}(C),\qquad
 \wh M=Dr=DY/\sqrt{n-2+Y^2}.
\]

\step{Step 1. Comparing $\wh M$ with $C$ conditionally on the data.}
We adapt the conditioning argument of \citet[Lemmas~5 and~6]{cckcompare} to the uniform distribution on a sphere.
To compare the cdfs by Jensen's inequality, we show that $g(p)=\PP_\xi\{H(r)\le p\}$ is convex on $[0,1]$.
To see this, remove duplicate columns and condition on $u^\T v_j=x$.
Index $j$ attains the maximum precisely when
\[
 v_i^\T u_j\le (1-v_i^\T v_j)x/\sqrt{1-x^2}\quad(i\ne j),
\]
where $u_j$ is uniform on the unit sphere orthogonal to $v_j$ in the centered subspace.
This conditional probability is nondecreasing in $x$.
Since ties have probability zero, summing over $j$ and integrating in $H(x)$ expresses $g(p)$ as the integral from zero to $p$ of a nondecreasing function.
Now $\E_D H(t/D)=\Phi(t)$ since $Du^\T v_j$ is standard normal.
Jensen's inequality gives
\begin{equation}\label{eq:sphereorder}
 \PP_\xi(\wh M\le t)=\E_D g(H(t/D))\ge g(\Phi(t))=\PP_\xi(C\le t).
\end{equation}

\step{Step 2. Approximating the conditional cdf of $\wh M$.}
To obtain $R_1$, we express $\wh M$ in terms of $Y$ and the independent length $D$.
By \eqref{eq:bench}, \eqref{eq:ranks} and Gaussian concentration, $Y=a+O_P(1)$.
Put $Z_n=\sqrt2(D-\sqrt{n-1})$.
Expanding $\wh M=DY/\sqrt{n-2+Y^2}$ and using $a^3/n\to0$ gives
\[
 \wh M=Y+\frac{YZ_n}{\sqrt{2(n-1)}}-\frac{Y(Y^2-1)}{2(n-1)}
       +O_P(a^3/n^{3/2}+a^5/n^2)
       =Y+sZ_n-h+o_P(1/a).
\]
Replacing $Y$ by $a$ in the two corrections costs $O_P(n^{-1/2}+a^2/n)=o_P(1/a)$.
The central limit theorem and the delta method give $Z_n\Rightarrow Z$, with uniform convergence of the cdfs by \citet[Lemma~2.11]{vdv1998}.
Conditionally on the data $Z_n$ is independent of $Y$.
Convolution therefore gives $\sup_t|\PP_\xi(\wh M\le t)-R_1(t)|=o_P(1)$.
Indeed, for the leading terms the error is bounded by the sum of the two cdf errors.
For each $\eps>0$ the conditional probability of a remainder exceeding $\eps/a$ in absolute value tends to zero in probability by Markov's inequality.
The shift by $\eps/a$ costs at most $C\eps$ by \eqref{eq:ac} and integration.

\step{Step 3. The shift due to the marginal SA.}
We show that the Student quantile transformation offsets half of the shift $-h$ in Step~2.
Specifically, for $x=a+O_P(1)$ and $m\in\{n-2,\nu\}$,
\[
 q_m(x)=x+h/2+o_P(1/a).
\]
For $a\to\infty$, \eqref{m:fitcondition} gives $a^4|1/m-1/n|=o_P(1)$ and $a^3/m=o_P(1)$.
Thus \eqref{eq:quant} gives $q_m(x)^2-x^2=a^4/(2n)+o_P(1)$, and taking the square root gives the expansion since $a^3/n\to0$.
For bounded $a$, use convergence to the identity on compact intervals.
Both arguments apply to random inputs by uniformity on fixed windows about $a$ and do not require independence.

Consequently $q_{n-2}(\wh M)$ has conditional cdf uniformly within $o_P(1)$ of $R_{1/2}(t)=R_1(t-h/2)$, by the same remainder bound.
Applying \eqref{eq:sphereorder} at $q_{n-2}^{-1}(t)$ and using \eqref{eq:ranks} gives, uniformly in $t$,
\[
 R_{1/2}(t)+o_P(1)=\PP_\xi\{q_{n-2}(\wh M)\le t\}
 \ge \PP_\xi(Y\le t)=F(t)+o_P(1).
\]
Since $F$ and $R_\theta$ are deterministic and $R_1\ge R_{1/2}$, this proves \eqref{eq:oconv}.

\step{Step 4. Passing to the selected rank.}
The conditional cdf of $\wh M$ is continuous, so its value at $Q_1$ has the stated beta law conditionally on the data.
On exceptional samples use an independent beta draw.
This gives $R_1(Q_1)=U+o_P(1)$ and $Q_1=a+O_P(1)$ by \eqref{eq:central}.
Applying the quantile expansion in Step~3 at $Q_1$ and using the interval bound for $R_{1/2}$ proves \eqref{eq:fixedshift}.
\end{proof}

To apply Theorem~\ref{m:usual}, we relate the error in $R_\theta$ to an interval probability for $M^\dagger$.

\begin{lemma}[Effect of the multiplier length on the cdf]\label{lem:radmass}
For $\theta=1,1/2$, we have
\begin{equation}\label{eq:massrad}
 \|R_\theta-F\|_\infty\to0
 \quad\Longleftrightarrow\quad K_{M^\dagger}(h)\to0 .
\end{equation}
\end{lemma}
\begin{proof}
For sufficiency, bound the effect of translating the argument of $F$ by $\theta h-sZ$.
Put $\beta=h/s=as$.
If $\beta\to0$, the left side follows from \eqref{eq:ac} since $a(h+s)=\beta^2+\beta$.
If $\liminf\beta>0$, then $s=O(h)$.
On $|Z|\le L$, subdivision bounds the cdf difference inside the expectation by $C_L K_{M^\dagger}(h)$.
Letting $L\to\infty$ gives sufficiency on all subsequences.

For necessity, we iterate the translation.
After $j$ iterations its mean grows in proportion to $j$ and its standard deviation in proportion to $\sqrt j$.
Set $\gamma=\sup_t\{R_\theta(t)-F(t)\}$ and $Tf(t)=\E f(t+\theta h-sZ)$.
Since $T$ preserves order and constants, iterating $TF\le F+\gamma$ gives, for every integer $j\ge1$,
\[
 F(t)+j\gamma\ge T^jF(t)=\E F(t+j\theta h-\sqrt j\,sZ)
 \ge F(t+h)-\Phi((1-j\theta)\beta/\sqrt j).
\]
The last inequality follows by restricting to $j\theta h-\sqrt j\,sZ\ge h$ and using $h/s=\beta$.
Taking the supremum gives $K_{M^\dagger}(h)\le j\gamma+\Phi((1-j\theta)\beta/\sqrt j)$.
If $K_{M^\dagger}(h)$ stays bounded away from zero on a subsequence, so does $\beta$ by \eqref{eq:ac}.
Choosing $j$ large but fixed then bounds $\gamma$ away from zero there.
\end{proof}

\begin{proof}[Proof of Corollary~\ref{m:gaincor}]
To compare $M_T$ with a critical value computed from the same data, we use the independent rank variable $U$ in Lemma~\ref{lem:rad}.
Write $\pi_1=\pi_G$ and $\pi_{1/2}=\pi_M$.

\step{Step 1. Bounding the coverage probabilities.}
For any $\eps>0$, \eqref{eq:fixedshift} gives
\begin{equation}\label{eq:gainbracket}
 \PP\{R_\theta(M^\dagger)\le U-\eps\}-o(1)
 \le\pi_\theta\le
 \PP\{R_\theta(M^\dagger)\le U+\eps\}+o(1),
\end{equation}
where $M^\dagger$ is independent of $U$.
Indeed, $R_\theta$ is strictly increasing by normal convolution.
First compare $R_\theta(M_T)$ with $R_\theta(Q_\theta)$.
After shifting $U$ by $\pm\eps$, we may substitute $M^\dagger$ for $M_T$ by independence of $U$ from the data and \eqref{eq:bench}.
This step allows the critical value and $M_T$ to depend on the same data.

\step{Step 2. Ordering the three procedures.}
Since $F$ is continuous, $F(M^\dagger)$ is uniform and \eqref{eq:oconv} bounds the right side of \eqref{eq:gainbracket} by $p_n+\eps+o(1)$.
Letting $\eps\downarrow0$ and using Theorem~\ref{m:calibrate} gives $\pi_\theta\le\pi_J+o(1)$.
If $\|R_\theta-F\|_\infty\to0$, the lower bound likewise gives $\pi_\theta=p_n+o(1)$.
For bounded $a$ this holds for both competitors by \eqref{eq:ac} since $a(h+s)\to0$.
For $a\to\infty$, $Q_1>0$ with probability tending to one and $q_\nu(x)\ge x$ for $x>0$ by Lemma~\ref{s:quantlemma}.
This proves the ordering by subsequences.

\step{Step 3. The coverage gain for fixed $B$ and $k$.}
We show that a gap between $R_\theta$ and $F$ at a single threshold yields a lower bound on the gain.
When $B,k$ are fixed, $b(u)=\PP(U\ge u)$ is continuous and strictly decreasing on $[0,1]$.
Since $\E b(F(M^\dagger))=\E U=p_n$, uniform continuity of $b$ lets us send $\eps\downarrow0$ in \eqref{eq:gainbracket} to obtain
\[
 \pi_J-\pi_\theta
 =\E\{b(F(M^\dagger))-b(R_\theta(M^\dagger))\}+o(1).
\]
By \eqref{eq:oconv} the negative part of the integrand is uniformly $o(1)$.
If $R_\theta(t)\ge F(t)+c$ for some $t$ and a fixed $c>0$, then on $F(t)<F(M^\dagger)<F(t)+c/2$ we have $R_\theta(M^\dagger)\ge F(M^\dagger)+c/2$.
This event has probability $c/2$, and strict decrease and compactness bound the integrand away from zero there.
Together with \eqref{eq:massrad} and Step~2, this shows that the gain vanishes along exactly the subsequences on which $K_{M^\dagger}(h)\to0$.
Since $\ell_n=h/2$, subdivision and Theorem~\ref{m:usual} show that the gain and $\dk(M_T,M)$ vanish along exactly the same subsequences.
This proves the two equivalences.
\end{proof}

\paragraph{Coverage at a given confidence level.}
If $B\to\infty$ and $p_n\to p\in(0,1)$, then $U\toP p$.
Put $L_n(u)=\PP\{R_\theta(M^\dagger)\le u\}$.
Use \eqref{eq:gainbracket} with $\eps/2$ and restrict to $|U-p|\le\eps/2$.
For every fixed $\eps>0$, this gives $L_n(p-\eps)-o(1)\le\pi_\theta\le L_n(p+\eps)+o(1)$.
In particular, $\pi_\theta=L_n(p)+o(1)$ if
$\lim_{\eps\downarrow0}\limsup_n\{L_n(p+\eps)-L_n(p-\eps)\}=0$.
The fixed-rank proof uses a continuous beta tail and does not require this local condition.

For either competitor, validity at \emph{every} fixed $p$ along a given sequence $B\to\infty$, taking the nearest ranks, is equivalent to $K_M(\ell_n)\to0$.
Sufficiency follows from Step~2, Lemma~\ref{lem:radmass} and Theorem~\ref{m:usual}.
Otherwise the proof of Lemma~\ref{lem:radmass} gives a subsequence and $t_n$ with $R_\theta(t_n)\ge F(t_n)+c$ for some $c>0$.
Pass to a further subsequence with $F(t_n)\to u$ and take $p=u+c/2$.
For $\eps<c/4$ the upper bound is then at most $F(t_n)+o(1)$, strictly below $p$ in the limit.

\section{Estimation of the Degrees of Freedom}\label{pd:fitting}

We give the two computations in Section~\ref{m:fitting} and verify \eqref{m:fitcondition} for each of them.
For tail probability matching, we use an expansion of the Student quantile to translate an error in the fitted quantile into an error in the reciprocal degrees of freedom.

\subsection{Computation}

Let $v_j$ and $u_b$ denote the centered unit vectors in Steps~1 and~2 of Remark~\ref{m:implementation}.
The sample standardized moment of order $l$ for column $j$ is $n^{l/2-1}\sum_i v_{ij}^l$.
Use $u_b$ in place of $v_j$ for the corresponding multiplier moment.
We work on samples with positive column lengths and use the convention in Supplement~\ref{sec:transfer} otherwise.

\paragraph{Variance matching.}
Applying the variance matching rule of \citet{satt1941,satterthwaite} in \eqref{m:vmatch} with the sample standardized fourth moment in place of $Pf_j^4$ gives
\begin{equation}\label{pd:var}
 \frac1{\widehat\nu}
 =\frac1{n-1}+\frac1{2n}
   \sum_j w_j\left(n\sum_{i=1}^n v_{ij}^4-3\right).
\end{equation}
Since $n\sum_{i=1}^n v_{ij}^4\ge(\sum_{i=1}^n v_{ij}^2)^2=1$, the right-hand side is bounded from below by $1/\{n(n-1)\}$.
The population identities used in \eqref{m:vmatch} follow from Supplement~\ref{s:varianceorigin} and the fact that the expected variance ratio is one for every selected column.

\paragraph{Tail probability matching.}
We seek a threshold at which the weighted average of the marginal upper tail probabilities agrees with a prescribed normal tail probability.
Write $z_0=\max\{1,C_{(k)}\}$, where the truncation keeps the fitted quantile positive.
The weighted average is $\pi(z)=\sum_jw_j\PP(T_{f_j}\ge z)$, counting a zero variance as an infinite statistic.
Each standardized column has a positive point in its support.
With positive probability all observations lie sufficiently close to that point, so $\pi(z)>0$ for finite $z$.
Here $\pi$ is a deterministic function of the threshold, which we will evaluate at sample-dependent arguments.
For an initial Student quantile, put $m=n-1$ and $c=q_m(z_0)$.
Since $1-F_m(c)=1-\Phi(z_0)$, we can write the target equation $\pi(z)=1-\Phi(z_0)$ as
\begin{equation}\label{pd:match}
 \log\frac{1-F_m(c)}{1-F_m(z)}
 =\log\frac{\pi(z)}{1-F_m(z)}.
\end{equation}

We first estimate the right-hand side of \eqref{pd:match}.
As in Section~\ref{m:fitting}, we use the terms in the expansion of \citet[Theorem~2.1, (2.5)]{sangge}, with the further approximation of replacing $x$ by $z$.
We estimate the moments of $f_j$ from the $j$th coordinate and the standard normal moments from each of the $B$ samples of multipliers.
This gives
\begin{equation}\label{pd:delta}
 \delta(z)=\log
 \frac{\sum_j w_j\psi_z(v_j)}
      {(2B)^{-1}\sum_{b=1}^B\{\psi_z(u_b)+\psi_z(-u_b)\}},
\end{equation}
where, for $v=(v_i)_{i=1}^n$,
\[
 \psi_z(v)=\exp\left\{-\frac{z^3}{3}\sum_{i=1}^n v_i^3
                       -\frac{z^4}{12}\sum_{i=1}^n v_i^4\right\}.
\]
In the denominator, we use both $u_b$ and $-u_b$ by symmetry of the Gaussian multipliers.
For two-sided inference, we also give $v_j$ and $-v_j$ equal weights in the numerator.
The third moment still enters the calculation since
\[
 \frac{\psi_z(v)+\psi_z(-v)}{2}
 =\exp\left\{-\frac{z^4}{12}\sum_{i=1}^n v_i^4\right\}
   \cosh\left(\frac{z^3}{3}\sum_{i=1}^n v_i^3\right).
\]

Next, writing $p_m$ for the Student $t_m$ density, we approximate the left-hand side of \eqref{pd:match} by
\[
 \log\frac{1-F_m(c)}{1-F_m(z)}
 =\int_c^z\frac{p_m(t)}{1-F_m(t)}\cd t
 \approx \int_c^z t\cd t=\frac{z^2-c^2}{2}.
\]
The approximation uses the leading term of the hazard for large $t$ with $t^2/m$ small, as seen from \eqref{s:studentmills} below.
It defines the numerical rule even outside that range.
Thus we seek $z$ satisfying $z^2\approx c^2+2\delta(z)$.
Since $q_\nu(z_0)\ge z_0$ for any $\nu\in(0,\infty]$, we impose the restriction $z\ge z_0$.
Specifically, we compute
\begin{equation}\label{pd:update}
 z_{i+1}=\sqrt{\max\{z_0^2,c^2+2\delta(z_i)\}},
 \qquad i=0,1,
\end{equation}
and choose $\widehat\nu$ such that $q_{\widehat\nu}(z_0)=z_2$.

If $z_2=z_0$, we take $\widehat\nu=\infty$.
Otherwise, Lemma~\ref{s:quantlemma} implies that $1-F_{1/r}(z_2)$ increases continuously from $1-\Phi(z_2)$ to $1/2$ as $r$ increases from zero to infinity.
Hence, we can solve $1-F_{1/r}(z_2)=1-\Phi(z_0)$ for $r=1/\widehat\nu$ by bisection.
We start with the interval $[0,1]$ and double the upper endpoint until the interval contains the solution.
The critical value in Step~3 of Remark~\ref{m:implementation} is $q_{\widehat\nu}(C_{(k)})$.
In particular, if $C_{(k)}\ge1$ and we are only interested in the critical value, we can use $z_2$ directly.

For numerical stability, we compute upper tail probabilities on the log scale.
To evaluate the logarithm of a sum of exponentials, we subtract the largest exponent before exponentiation and add it back after taking the logarithm.

\subsection{Student quantiles}

We next establish the quantile expansion used in Theorems~\ref{m:saresult} and~\ref{m:calibrate}.
When $y\to\infty$ and $y^4/m\to\beta<\infty$, the term $y^4/(2m)$ in \eqref{eq:quant} corresponds to the tail ratio limit of \citet{finner2008}, stated also in the proof of Lemma~4.1 of \citet{finner2007}.
We give the argument for real $m$ and retain the next term since $y^4/m$ may diverge.
\begin{lemma}[Student quantiles]\label{s:quantlemma}
For $y>0$, $q_m(y)$ decreases continuously from infinity to $y$ as $m$ increases from zero to infinity.
If $y\to\infty$ and $y^3/m=O(1)$, then
\begin{equation}\label{eq:quant}
 q_m(y)^2=y^2+\frac{y^4}{2m}+\frac{y^6}{6m^2}+o(1).
\end{equation}
\end{lemma}
\begin{proof}
We first verify that the quantile determines the degrees of freedom uniquely.
To obtain the expansion, we compare the Student and normal tails at thresholds of the same order.

\step{Step 1. Invertibility in the degrees of freedom.}
Strict monotonicity follows from the tail ordering in \citet[Theorem~1.1 in the arXiv version]{pinelis2015}.
Continuity follows from the density formula.
Since $0\le F_m(x)-1/2\le x p_m(0)$ for fixed $x>0$ and $p_m(0)\to0$ as $m\downarrow0$, every positive normal quantile maps to infinity at this endpoint.
At the other endpoint the normal limit gives $q_m(y)\to y$.
Convergence is uniform on compact intervals by monotonicity in $y$ and continuity of the limit.

\step{Step 2. Comparing the two tail probabilities.}
For $m>1$ and $x>0$, integrate $[(m+t^2)p_m(t)]'=-(m-1)tp_m(t)$ after dividing by $t$ to obtain
\[
 (m-1)\{1-F_m(x)\}
 =\frac{(m+x^2)p_m(x)}{x}
   -\int_x^\infty(1+m/t^2)p_m(t)\cd t .
\]
Bounding $1+m/t^2$ by $1+m/x^2$ in the remainder gives
\begin{equation}\label{s:studentmills}
 1\le\frac{(m+x^2)p_m(x)}{(m-1)x\{1-F_m(x)\}}
    \le 1+\frac{1+m/x^2}{m-1}.
\end{equation}
Suppose $y\to\infty$, $y^3/m=O(1)$ and $x/y$ stays bounded above and away from zero.
Then $x^2/m=o(1)$ and $p_m(0)=(2\pi)^{-1/2}\{1+O(1/m)\}$ by Stirling's formula.
Using $p_m(x)=p_m(0)(1+x^2/m)^{-(m+1)/2}$ in \eqref{s:studentmills} and Mills' ratio \citep{gordon1941} yields
\begin{equation}\label{s:studentlog}
 \log\frac{1-F_m(x)}{1-\Phi(y)}
 =\tfrac12\{y^2-m\log(1+x^2/m)\}+\log(y/x)+o(1).
\end{equation}

\step{Step 3. Inverting the comparison.}
To substitute $x=q_m(y)$ in \eqref{s:studentlog}, we first verify that $q_m(y)/y\to1$.
For $x=(1\pm\epsilon)y$ with fixed $0<\epsilon<1$, the right-hand side divided by $y^2$ tends to $\{1-(1\pm\epsilon)^2\}/2$.
The two signs therefore give $q_m(y)/y\to1$.
Substituting $x=q_m(y)$ into \eqref{s:studentlog} gives $m\log(1+q_m(y)^2/m)=y^2+o(1)$ and hence
\[
 q_m(y)^2=m\{\exp(y^2/m)-1\}+o(1)
 =y^2+\frac{y^4}{2m}+\frac{y^6}{6m^2}+O(y^8/m^3)+o(1).
\]
This proves \eqref{eq:quant} since $y^8/m^3=O(1/y)$.
For $m=\infty$ the formula is exact.
\end{proof}

\subsection{Accuracy of the estimated degrees of freedom}

Assume the conditions for convergence in Theorem~\ref{m:finite}.
Variance matching uses the fourth moment, while tail probability matching uses an exponential function of the third and fourth moments.
The next two lemmas control the quantities entering these two rules.
We use them to prove Lemma~\ref{thm:fit} before turning to their proofs.
Since the weights are deterministic, it suffices to bound the mean absolute error uniformly in the choice of a single column.
Put $\epsilon=a/\sqrt n$, $A_l=n\epsilon^l$ and $V_{l,j}=a^l\sum_i v_{ij}^l$.
Recall that $a\ge1$ and $a^3/n\to0$ by the proof of Lemma~\ref{s:reference}.

\begin{lemma}[Standardized moments]\label{lem:fitmoments}\prooflink{pf:fitmoments}
There exist events $\mathcal E$ on which all centered columns have positive length, with $\PP(\mathcal E)\to1$ and
\[
 \sup_j \E\big[\one_{\mathcal E}\big(|V_{3,j}|+|V_{4,j}-3A_4|\big)\big]=o(1).\qedhere
\]
\end{lemma}

\begin{lemma}[Tail probability adjustment]\label{lem:fittails}\prooflink{pf:fittails}
For any deterministic probability weights, $\delta$ in \eqref{pd:delta} satisfies
\begin{equation}\label{s:fitdelta}
 \sup_{r_0\le r\le r_1}|\delta(ra)|=o_P(1)
\end{equation}
for fixed $0<r_0<r_1<\infty$ and any number $B$ of multiplier draws.
\end{lemma}

\begin{lemma}[Accuracy of the two estimators]\label{thm:fit}
Under the conditions for convergence in Theorem~\ref{m:finite}, suppose $C_{(k)}=a+O_P(1)$.
Then both estimators with deterministic probability weights satisfy $a^4|\widehat\nu^{-1}-(n-1)^{-1}|\toP0$.
\end{lemma}

\begin{proof}[Proof of Lemma~\ref{thm:fit}]
For variance matching we apply Lemma~\ref{lem:fitmoments} directly.
For tail probability matching we first bound the change in the squared quantile and then invert the quantile map.

\step{Step 1. Variance matching.}
On $\mathcal E$, \eqref{pd:var} gives
\[
 a^4\left|\frac1{\widehat\nu}-\frac1{n-1}\right|
 \le\frac12\sum_j w_j|V_{4,j}-3A_4|.
\]
By Lemma~\ref{lem:fitmoments}, the expectation of the bound multiplied by $\one_{\mathcal E}$ is $o(1)$.
Markov's inequality and $\PP(\mathcal E)\to1$ give the result.

\step{Step 2. Tail probability matching when $a\to\infty$.}
Lemma~\ref{lem:fittails} allows us to evaluate $\delta$ at both random arguments in \eqref{pd:update}.
In this case $z_0/a\toP1$ and $c/a\toP1$ by Lemma~\ref{s:quantlemma}.
Since $c\ge z_0$, the positive-part constraint in \eqref{pd:update} gives $|z_{i+1}^2-c^2|\le2|\delta(z_i)|$.
Applying \eqref{s:fitdelta} at $z_0$ first gives $z_1/a\toP1$.
Applying it at $z_1$ and using $a^3/n\to0$ gives
\[
 z_2^2-z_0^2=c^2-z_0^2+o_P(1)=z_0^4/\{2(n-1)\}+o_P(1)=o_P(a).
\]
Before applying \eqref{eq:quant} at the random $\widehat\nu$, we need to check its growth relative to $a^3$.
For every fixed $\eta>0$, \eqref{eq:quant} gives $\{q_{a^3/\eta}(z_0)^2-z_0^2\}/a\toP\eta/2$.
Monotonicity therefore implies $a^3/\widehat\nu=o_P(1)$.
In fact on $\{a^3/\widehat\nu\ge\eta\}$ we would have $z_2\ge q_{a^3/\eta}(z_0)$.
Now \eqref{eq:quant} applies to $z_2=q_{\widehat\nu}(z_0)$ by taking almost surely convergent further subsequences of $z_0/a$ and $a^3/\widehat\nu$.
Subtracting the expansions yields
\[
 \frac{z_0^4}{2}\left(\frac1{\widehat\nu}-\frac1{n-1}\right)
   =z_2^2-c^2+o_P(1)=o_P(1).
\]
As $z_0/a\toP1$, this proves \eqref{m:fitcondition}.

\step{Step 3. Tail probability matching for bounded $a$.}
It suffices in this case to prove $\widehat\nu\toP\infty$.
Here $z_0\ge1$ is tight and $c^2-z_0^2=o_P(1)$ by uniform convergence on compact intervals.
Since $a\ge1$, \eqref{s:fitdelta} gives $z_1^2-z_0^2=o_P(1)$ and then $z_2^2-z_0^2=o_P(1)$.
For fixed $L>1$ and $m>0$, $\inf_{1\le z\le L}\{q_m(z)-z\}>0$ by Lemma~\ref{s:quantlemma}.
Hence $\PP(\widehat\nu\le m,z_0\le L)\to0$, so tightness gives $\widehat\nu\toP\infty$ and thus \eqref{m:fitcondition}.
Every subsequence admits a further subsequence of one of the two types considered in Steps~2 and~3.
\end{proof}

\phantomsection\label{pf:fitmoments}
\begin{proof}[Proof of Lemma~\ref{lem:fitmoments}]
We first reduce the problem to a moment bound for a single observation.
We then show that this bound controls the sums of powers, both before and after centering and scaling.

\step{Step 1. Reducing the two rate conditions to a common moment bound.}
We verify, uniformly in the column $f$,
\begin{equation}\label{eq:lyap}
 |A_3Pf^3|+A_4|Pf^4-3|+
 nP[(\epsilon f)^4\min\{1,(\epsilon f)^2\}]=o(1),
\end{equation}
allowing changes to the columns that preserve the estimates with probability tending to one.
Work along subsequences on which the same term attains $r_{1n}\wedge r_{2n}$.
When $r_{2n}\to0$, repeated indices in $\Delta_3$ and $\Delta_4$ bound the first two terms by $A_l\Delta_l$, $l=3,4$, respectively, and \eqref{m:ratetwo} gives $A_l\Delta_l\le r_{2n}^l$.
The local envelope bound implies uniformly bounded sixth moments.
Thus the truncated term in \eqref{eq:lyap} is $O(a^6/n^2)=o(1)$.

When $r_{1n}\to0$, put $u=t_n$, $K=K_n$, $T=\sqrt n/a$ and $R_0=P[F_0^2\one_{\{F_0>u\}}]$.
By \eqref{eq:smallwidth}, $u<T$ eventually and $nP(F_0>T)\le a^2 R_0\le a^2u^2K/n=o(1)$.
For each $f$ put $g=f\one_{\{F_0\le T\}}$ and $\tilde f=(g-Pg)/\sqrt{\Var_P(g)}$.
Since $\|g-f\|_{P,2}^2\le R_0=o(1)$, the normalizing constants converge uniformly to one.
For $l=3,4$, splitting at $u$ gives
\[
 nT^{-l}P|\tilde f|^l
 \lesssim nT^{-l}(u^{l-2}+T^{l-2}R_0)
 = nT^{-l}u^{l-2}+a^2R_0=o(1).
\]
Indeed $a^3u/\sqrt n\lesssim auK/\sqrt n\to0$ and $u/T\to0$.
Here $A_4=o(1)$ by \eqref{eq:smallwidth}, so this proves \eqref{eq:lyap} for $\tilde f$.
On $\max_i F_0(Z_i)\le T$ the changes are positive affine transformations, preserving every centered unit column and the rank.
We retain the original $a$ throughout.

\step{Step 2. The uncentered sums and the sample variance.}
Write $X_i=f_j(Z_i)$ for the resulting column, $\bar X=P_n f_j$ and $D^2=P_n f_j^2-\bar X^2$.
Put $E_j=\{D^2\ge 1/2,\ P_n f_j^2\le C_0\}$ for a large fixed $C_0$.
The lower bound holds simultaneously with probability tending to one by \eqref{eq:good} and the preceding reduction.
For $r_{1n}\to0$, Lemma~\ref{lem:envmom} gives \eqref{eq:smallvar} and $\sup_f|P_n f|=o_P(1)$ for the original columns.
Since $Pg=o(1)$ and $\Var_P(g)\to1$ uniformly, the upper bound then holds simultaneously as well.
Put $x_i=\epsilon X_i$, $U_l=\sum_i x_i^l$ and $\mu_l=\E U_l$.
Then $\mu_1=0$, $\mu_2=a^2$, $\mu_3=o(1)$ and $\mu_4=3A_4+o(1)$.
For $l=3,4$, $\E|U_l-\mu_l|=o(1)$.
In fact on $|x_i|\le1$ the variance of the truncated sum is at most $n\E[x_1^6\bOne_{\{|x_1|\le1\}}]$.
On the complement the sum of expected absolute values is bounded by $n\E[x_1^4\bOne_{\{|x_1|>1\}}]$.
Both bounds vanish by \eqref{eq:lyap}.
Also $\epsilon^2\E|U_1|\le a^3/n$ and $\epsilon^2\E|U_2-a^2|\le\epsilon^2\sqrt{\mu_4}=o(1)$.
Since $D^2=U_2/a^2-\bar X^2$, $\E\bar X^2=1/n$ and $\mu_4=3A_4+o(1)$, we also have
\[
 (1+A_4)\E|D^2-1|
 \le(1+A_4)(\sqrt{\mu_4}/a^2+1/n)=o(1).
\]
Indeed $\sqrt{\mu_4}/a^2=O(n^{-1/2})+o(1)$ and $A_4/a^2=\epsilon^2$.

\step{Step 3. Centering and scaling the sums.}
We first work on $E_j$, where the sample second moment and the inverse sample variance are bounded.
For the transformed column write $V_l=D^{-l}\sum_i\{\epsilon(X_i-\bar X)\}^l$ when $D>0$.
The identities
\begin{align}
 D^3 V_3&=U_3-3\epsilon\bar X U_2+2 A_3\bar X^3,\notag\\
 D^4 V_4&=U_4-4\epsilon\bar X U_3
                +6\epsilon^2\bar X^2 U_2-3A_4\bar X^4
 \label{s:fitpowers}
\end{align}
give, on $E_j$,
\[
 |D^3 V_3-U_3|\le C A_3|\bar X|,\qquad
 |D^4 V_4-U_4|\le4\epsilon|\bar X|\,|U_3|+C A_4\bar X^2 .
\]
Their expectations on $E_j$ are $o(1)$ since $A_3\E|\bar X|\le a^3/n$, $|\bar X|\le\sqrt{C_0}$ on $E_j$, $\E|U_3|=o(1)$ and $A_4/n=o(1)$.
Finally, $D^{-l}$ is bounded and $|D^{-l}-1|\le C|D^2-1|$ on $E_j$.
It follows that
\begin{equation}\label{s:fitmom}
 \E[\one_{E_j}|V_l-\mu_l|]
 \le C\E[\one_{E_j}|D^lV_l-U_l|]+C\E|U_l-\mu_l|
    +C|\mu_l|\E|D^2-1|=o(1).
\end{equation}

\step{Step 4. Choosing one event for all columns.}
Let $\mathcal E$ be the event that $D^2\ge1/2$ for all columns.
On the $r_{1n}$ subsequence, we also require $P_n f_j^2\le C_0$ for all transformed columns and no truncation in Step~1.
Thus $\PP(\mathcal E)\to1$ and $V_l=V_{l,j}$ on $\mathcal E$.
On the $r_{2n}$ subsequence we must still account for $P_n f_j^2>C_0$.
For $B_j=\{D^2\ge1/2,\ P_n f_j^2>C_0\}$, Chebyshev's inequality and the fourth moment bound give $\PP(B_j)\lesssim1/n$.
Since $V_4\le C U_4$ on $B_j$ by Jensen's inequality, $\E[\one_{B_j}V_4]\lesssim\E|U_4-\mu_4|+\mu_4/n=o(1)$.
Also $|V_3|\le a\sqrt{V_4}$ by Cauchy--Schwarz, so $\E[\one_{B_j}|V_3|]\le a\sqrt{\PP(B_j)\E[\one_{B_j}V_4]}=o(1)$.
These bounds are uniform in $j$ and, together with \eqref{s:fitmom}, prove the claim.
\end{proof}

\phantomsection\label{pf:fittails}
\begin{proof}[Proof of Lemma~\ref{lem:fittails}]
It suffices to find a common normalization under which the numerator and denominator in \eqref{pd:delta} both converge to one uniformly.
We use the notation of the proof of Lemma~\ref{lem:fitmoments} and take all suprema over $r\in[r_0,r_1]$.
On $D>0$ put $H_j(r)=-r^3 V_3/3-r^4(V_4-3A_4)/12$.
On $\mathcal E$, this equals $\log\psi_{ra}(v_j)+r^4A_4/4$.
By Lemma~\ref{lem:fitmoments}, $\one_{\mathcal E}\sup_r|H_j(r)|\toP0$ uniformly in the choice of $j$.
To average the exponentials we also need uniform integrability.
We prove a second moment bound on $E_j$ and then account for the part of $\mathcal E$ outside $E_j$.

\step{Step 1. Bounded sample second moments.}
We show that
\begin{equation}\label{eq:exp}
       \sup_j\E[\bOne_{E_j}\sup_r e^{2H_j(r)}]=O(1).
\end{equation}
Substituting \eqref{s:fitpowers} and using $\mu_3=o(1)$ and $\mu_4=3A_4+o(1)$ gives, on $E_j$,
\[
 2H_j(r)\le C+
 \sup_{\alpha,\beta,\gamma,\lambda}
 \big\{\alpha(U_3-\mu_3)-\beta(U_4-\mu_4)
     +\epsilon^2\gamma U_1+\epsilon^2\lambda(U_2-a^2)\big\},
\]
where $|\alpha|,|\gamma|,|\lambda|\le C$, $0<c\le\beta\le C$.
Here $\beta=r^4/(6D^4)$ is bounded away from zero by the upper bound on $D$.
The term $\epsilon\bar X U_3$ can be included in the coefficient of $U_3-\mu_3$ at cost $O(\epsilon)$.
Centering errors of order $A_3|\bar X|+A_4\bar X^2$ are at most $C\epsilon^2|U_1|$.
The scale corrections from $\mu_3$ and the bounded part of $\mu_4$ are $O(1)$.
The remaining positive scale correction is at most $C A_4(D^2-1)_+\le C\epsilon^2(U_2-a^2)_+$.

The supremum of this linear function over the coefficient box is attained at one of its finitely many vertices.
We bound the exponential of the supremum by the sum of the exponentials at these vertices.
At each vertex put $g(x)=\alpha x^3-\beta x^4+\epsilon^2(\gamma x+\lambda x^2)$.
For $|x|\le1$, $0\le e^{g(x)}-1-g(x)\le C(x^6+\epsilon^4 x^2)$.
For $|x|>1$ the uniform negative quartic term bounds this remainder by $C x^4$.
Consequently $n\E(e^{g(x_1)}-1-g(x_1))=o(1)$, using $\epsilon^4a^2=a^6/n^2\to0$.
Independence and $\log y\le y-1$ give
\[
 \log\E\exp\left\{\sum_i(g(x_i)-\E g(x_i))\right\}
 =n\{\log\E e^{g(x_1)}-\E g(x_1)\}
 \le n\E[e^{g(x_1)}-1-g(x_1)]=o(1).
\]
This proves \eqref{eq:exp}.

\step{Step 2. Large sample second moments.}
When $r_{1n}\to0$, $\mathcal E$ already bounds every sample second moment.
For $r_{2n}\to0$ we next prove
\begin{equation}\label{s:fitrare}
 \sup_j\E\left[\one_{\{D^2\ge1/2,\ P_n f_j^2>C_0\}}\sup_r e^{2H_j(r)}\right]=o(1).
\end{equation}
Put $T_0=C''\log n$ for large $C''$, so $nP(|f_j|>T_0)=o(1)$ by the local envelope bound.
For the exponential bound put $I=\{i:|X_i|>T_0\}$.
By Bernstein's inequality,
\[
        \PP\left(\sum_{i\notin I}X_i^2>2n\right)
                  \le C\exp(-c n/T_0^2).
\]
For bounded $a$ use $\PP(P_n f_j^2>C_0)=O(1/n)$ and $H_j(r)\le C a^2$, by completing the square.
Let $a\to\infty$.
Retaining half the negative quartic term gives $2H_j(r)\le C a^2-c a^4\sum_i v_{ij}^4$ since $A_4=o(a^2)$.
For $C'>(C+1)/c$, the integrand is at most $e^{-a^2}$ if $\sum_i v_{ij}^4>C'/a^2$.
It remains to consider $\sum_i v_{ij}^4\le C'/a^2$.
Impose $\sum_{i\notin I}X_i^2\le 2n$, at the cost just given.
On $P_n f_j^2>C_0$ put $r_i=X_i/(\sum_l X_l^2)^{1/2}$, so that $\sum_{i\in I}r_i^2\ge 1-2/C_0$ on this event.
The unit vector $(r_i)_i$ is a linear combination of $v_j$ and $\one/\sqrt n$ with coefficients of absolute value at most one.
Hence $\sum_i r_i^4\le 8\sum_i v_{ij}^4+8/n\lesssim 1/a^2$.
Thus $|I|\ge c a^2$ by Cauchy--Schwarz.
For large $n$ the probability of this many large entries is at most
\[
       \{nP(|f_j|>T_0)\}^{\lceil ca^2\rceil}
                                      \le \exp(-L_n a^2)
\]
for some $L_n\to\infty$.
Both exceptional probabilities absorb $e^{C a^2}$ since $a^2T_0^2=o(n)$.
This proves \eqref{s:fitrare}.

\step{Step 3. Averaging over columns and multiplier draws.}
Combining \eqref{eq:exp} with \eqref{s:fitrare} when needed, we obtain a uniform $L^2$ bound on $\one_{\mathcal E}\sup_r e^{H_j(r)}$.
Uniform integrability and the convergence of the logarithms therefore yield
\begin{equation}\label{s:fitrelative}
 \sup_j\E\left[\one_{\mathcal E}\sup_r
 \left|e^{r^4A_4/4}\psi_{ra}(v_j)-1\right|\right]=o(1).
\end{equation}
For a standard Gaussian multiplier column and its negative the same bound holds without the indicator.
Indeed \eqref{eq:lyap} holds with $\mu_3=0$ and $\mu_4=3A_4$ by the bounded sixth moment.
The omitted events $D^2<1/2$ and $P_n f_j^2>C_0$ for such a column have probability $O(e^{-cn})$ by chi-square tails, and $\log\psi_{ra}\le C a^2$ on unit vectors, with $A_4=o(a^2)$.
Multiply both averages in \eqref{pd:delta} by $e^{r^4 A_4/4}$.
By \eqref{s:fitrelative}, the triangle inequality and Markov's inequality, both rescaled averages tend to one in probability uniformly over $r$, for any $B$.
Taking logarithms proves \eqref{s:fitdelta}.
\end{proof}

\section{Gaussian Approximation of the Variance Fluctuations}\label{app:variance}

We first justify fixing the coefficient of $W$ in Section~\ref{m:limits}.
We then show how to replace the fluctuations of the sample variances on a Gaussian sample by $W$.

\subsection{Changing the coefficient of the second process}
\label{s:gain}

To compare $M(t)$ with $M^\dagger$, we regard the supremum as a function of the coefficient of $W$.
For $r\in\R$ and $u\ge0$, put
\[
 X(r)=\sup_f(G_f+rW_f),\qquad
 D(u)=\sup_f(G_f+u|W_f|)-M.
\]
Thus $X(0)=M$ and $X(s)=M^\dagger$.
The gain $D(u)$ controls the variation of $X$ on $[-u,u]$.

\begin{lemma}[Fixing the coefficient of $W$]\label{lem:coef}
Under Condition~\ref{m:entropy}, for every $u\ge0$,
\begin{equation}\label{eq:gain}
 0\le \E D(u)\le C(u+au^2).
\end{equation}
Consequently $\E|M^\dagger-M|\lesssim s+as^2$.
If $a^3/n\to0$, then $M^\dagger=a+O_P(1)$ and, for $N=n-O(1)$ and each fixed $C>0$,
\begin{equation}\label{s:coefwindow}
 a\sup_{|t-a|\le C}|X(t/\sqrt{2N})-X(s)|
 =O_P(a/\sqrt n+a^3/n)=o_P(1).
\end{equation}
The same bound holds with both coefficients negated.
\end{lemma}
\begin{proof}
We first bound $\E D(u)$ by comparing two Gaussian processes indexed by $(f,\sigma)$, where $\sigma=\pm1$ accounts for the absolute value of $W_f$.
Let $G'$ be a copy of $G$ and $Z$ a standard normal variable, independent of each other and of $(G,W)$.
For $\sigma,\tau\in\{-1,1\}$, we have
\[
 \E(\sigma W_f-\tau W_g)^2
 \le 2\E(W_f-W_g)^2+2(\sigma-\tau)^2
 \le 4\E(G_f-G_g)^2+2(\sigma-\tau)^2 .
\]
The increment variances of $G_f+u\sigma W_f$ are therefore bounded by those of $G_f+2uG'_f+2u\sigma Z$.
By the Sudakov--Fernique inequality \citep[Theorem~7.2.11]{rvhdp}, $\E D(u)\le(\sqrt{1+4u^2}-1)\E M+2u\E|Z|$, which gives \eqref{eq:gain}.

Since $X$ is convex and $X(0)=M$, we have $X(r)+X(-r)\ge2M$.
Both $X(r)$ and $X(-r)$ are at most $M+D(u)$ for $|r|\le u$, so $|X(r)-M|\le D(u)$.
Taking $r=u=s$ gives the expectation bound for $M^\dagger-M$.
If $a^3/n\to0$, then $s+as^2=o(1)$ and Gaussian concentration gives $M=a+O_P(1)$.
Hence $M^\dagger=a+O_P(1)$ and its fixed interior quantiles are $a+O(1)$.

For \eqref{s:coefwindow} we need to control $X$ over a shorter interval.
For fixed $L\ge1$, compare its secant slopes on $[-Ls,Ls]$ with the slopes to the endpoints $\pm(L+1)s$.
Convexity and \eqref{eq:gain} give
\[
 \sup_{\substack{|r|,|r'|\le Ls\\r\ne r'}}
 \frac{|X(r)-X(r')|}{|r-r'|}
 \le\frac{2D((L+1)s)}s=O_P(1+as).
\]
For these $N$ and $|t-a|\le C$ we have $|t/\sqrt{2N}-s|=O(n^{-1/2})$ and $|t|/\sqrt{2N}\le Ls$ for a suitable $L$.
Multiplying the slope bound by $a|t/\sqrt{2N}-s|$ gives \eqref{s:coefwindow} for both choices of sign.
\end{proof}

\subsection{Localization of the maximum}\label{s:localize}

We now work on a finite subset of $\cF$.
Represent its elements by unit vectors $f_1,\ldots,f_d$ with $R_{ij}=\langle f_i,f_j\rangle$, and write $G_i=\langle g,f_i\rangle$ for a standard normal vector $g$ on their span.
Take $W$ independent of $G$ with covariance $R\circ R$, where $\circ$ denotes entrywise multiplication.
Let $H$ have $N$ independent rows with the law of $G$, independently of $(G,W)$, and denote its $i$th column by $H_i$.
Put
\[
 C_{ij}=\frac{H_i^\T H_j}{N},\qquad
 Z_{ij}=\sqrt{N/2}(C_{ij}-R_{ij}),\qquad
 Z_i=Z_{ii},\qquad T_N=\max_i\frac{G_i}{\sqrt{C_{ii}}}.
\]
Thus $T_N$ is the maximum of the classical Student process with $N$ degrees of freedom.
In the finite-dimensional bounds we may take any $a\ge1+\E\max_iG_i$ such that $a^3/N$ is sufficiently small.
The constants are independent of $d$.

When we linearize $\sqrt{C_{ii}}$, the remainder at index $i$ is bounded by $Z_i^2/N$.
The first assertion of the next lemma lets us control this remainder at the two maximizing indices before and after linearization.
The second controls $Z_{ij}$ when both indices are near the maximum, as needed in Lemma~\ref{s:wishart}.

\begin{lemma}[Localization at a maximum]\label{s:localized}
Let $A=Z$ or $W$, $l>0$, and $|E_i|\le c l(1+|A_i|)$ for a fixed $c$.
If $I$ maximizes $G_i+E_i$, then $\E|A_I|\lesssim 1+la$.
The $E_i$ may depend on all the random arrays.

For $1\le z\le2$ and $|b_1|,|b_2|\le l$, set
\[
 Y_i=zG_i+b_1Z_i+b_2W_i,\qquad
 d_i=\max_jY_j-Y_i,\qquad
 B_l=\max_{i,j}\{|Z_{ij}|-(d_i+d_j)/l\}.
\]
Then
\begin{equation}\label{s:near}
 0\le \E B_l\lesssim 1+la .
\end{equation}
\end{lemma}
\begin{proof}
We prove the bound for pairs first and then deduce the assertion for a single index by taking $i=j$.

\step{Step 1. Bounds for the column lengths.}
We first show that
\begin{equation}\label{eq:gcols}
 \begin{aligned}
 \E\max_i\big|\|H_i\|-\sqrt N\big|&\lesssim a,\qquad
 \E\max_i\|H_i\|^2\lesssim N+a^2,\\
 \E\max_{i,j}|Z_{ij}|&\lesssim a+a^2/\sqrt N .
 \end{aligned}
\end{equation}
Write $H_i=\mathcal A f_i$ for a matrix $\mathcal A$ of independent standard normal entries.
For $\mathcal T=\{f_i,f_i\pm f_j\colon i,j\}$, the Gaussian complexity is bounded by $2\E\max_i|G_i|\lesssim a$.
By \citet[Theorem~9.1.1]{rvhdp}, $D_0=\sup_{x\in\mathcal T}|\|\mathcal A x\|-\sqrt N\|x\||$ has expectation $O(a)$.
Since $D_0$ is $2$-Lipschitz in the Frobenius norm, Gaussian concentration gives $\E D_0^2\lesssim a^2$.
Now apply polarization to
\[
 \sup_{x\in\mathcal T}|\|\mathcal A x\|^2-N\|x\|^2|
 \le D_0(4\sqrt N+D_0)
\]
to obtain the last bound in \eqref{eq:gcols}.
For vectors of norm at most one and $\E\max_i|G_i|\lesssim a$, the same bounds hold with $\sqrt N\|f_i\|$ in the first one.

\step{Step 2. The bound for pairs near the maximum.}
Taking $i=j$ at a maximizer of $Y$ gives $B_l\ge0$, and
\[
 lB_l+2\max_iY_i=\max_{i,j,\sigma=\pm1}(Y_i+Y_j+\sigma l Z_{ij}).
\]
Since $\E\max_iY_i\ge z\E\max_iG_i$ by Jensen's inequality, it suffices to bound the expectation on the right by $2z\E\max_iG_i+C(l+l^2a)$.

To apply Gaussian comparison, we first make the array conditionally Gaussian.
By conditional Jensen's inequality, subtracting an independent copy $Z'_{ij}$ from each $Z_{ij}$, including the diagonal terms of $Y$, can only increase the expected maximum.
If $H'$ is the corresponding copy of $H$, the matrices $U=(H+H')/\sqrt2$ and $V=(H-H')/\sqrt2$ are independent copies of $H$, and $Z_{ij}-Z'_{ij}=(U_i^\T V_j+U_j^\T V_i)/\sqrt{2N}$.
Conditional on $U$, the resulting array is centered Gaussian.
For $D=1+\max_i\|U_i\|/\sqrt N$, its increment variances are bounded by those of
\begin{equation}\label{s:paircomparison}
 z(G_i+G_j)+C l\{D(G_i'+G_j''+N_\sigma)
                 +(U_i^\T g_1+U_j^\T g_2)/\sqrt N\}.
\end{equation}
Here $G',G''$ are copies of $G$, $N_+,N_-$ are standard normal variables and $g_1,g_2$ are standard normal $N$-vectors, all independent of each other and of $(G,U)$.
To verify the comparison, the conditional standard deviation of $U_i^\T V_j-U_{i'}^\T V_{j'}$ is
\[
 \|U_i\otimes f_j-U_{i'}\otimes f_{j'}\|
 \le\|U_i-U_{i'}\|+\max_k\|U_k\|\|f_j-f_{j'}\|.
\]
A change of sign adds at most $2\max_k\|U_k\|$ before normalization.
Apply the same bound to the transposed and diagonal terms and use $\E(W_i-W_{i'})^2\le2\|f_i-f_{i'}\|^2$.
Squaring the sum of these finitely many bounds proves the comparison for a sufficiently large absolute $C$, since the $G$ term is independent of the rest.

Apply the Sudakov--Fernique inequality conditionally on $U$.
The maximum in \eqref{s:paircomparison} separates over $i,j$ and $\sigma$.
For example, the terms indexed by $i$ have maximum bounded by
\[
 \max_i(zG_i/2+ClDG_i')+
 \max_i(zG_i/2+ClU_i^\T g_1/\sqrt N).
\]
For the first maximum, condition on $U$.
For the second, condition on $g_1$, so that $(U_i^\T g_1/\sqrt N)_i$ has covariance $\|g_1\|^2R/N$.
The two conditional expectations are therefore
$\sqrt{z^2/4+C^2l^2d_0^2}\,\E\max_iG_i$ with $d_0=D$ and $d_0=\|g_1\|/\sqrt N$, respectively.
Since $\E D^2\lesssim1$ by \eqref{eq:gcols} and $\E\|g_1\|^2=N$, their sum has expectation at most $z\E\max_iG_i+Cl^2a$.
The same bound applies to $j$, and the sign contributes at most $Cl\E D\lesssim l$.
This proves \eqref{s:near}.

\step{Step 3. The bound at a maximizing index.}
Taking $Y=G$ and $i=j$ in the definition of $B_{2l}$ gives $\max_i(G_i+l|Z_i|)-\max_iG_i\le lB_{2l}$.
Thus the expectation on the left is $O(l+l^2a)$ by \eqref{s:near}.
The same bound holds for $W$ by \eqref{eq:gain}.
Let $I_0$ be a maximizer of $G$ chosen using $G$ alone.
Comparing the perturbed scores at $I$ and $I_0$ gives
\[
 l|A_I|\le\max_i\{G_i+(c+1)l|A_i|\}-G_{I_0}
                   +cl(2+|A_{I_0}|).
\]
Taking expectations and using $\E|A_{I_0}|\le1$ by independence proves the lemma.
\end{proof}

\subsection{A Gaussian approximation for the sample variances}\label{s:varreplace}

By the Gaussian moment formula, $\Cov(Z_i,Z_j)=R_{ij}^2=\Cov(W_i,W_j)$.
We compare the maxima of $G_i+bZ_i$ and $G_i+bW_i$ directly.
The independent numerator $G$ allows us to use \eqref{s:near} in the comparison.

\begin{lemma}[Replacing variance fluctuations by $W$]\label{s:wishart}
Let $A=C_0(a+\sqrt{\log(eN)})$ for a sufficiently large fixed $C_0$.
For $|b|\le A/\sqrt N$,
\begin{equation}\label{eq:wish}
 \dk(\max_i(G_i+bZ_i),\max_i(G_i+bW_i))
 \lesssim \epsilon,\qquad \epsilon=a/N^{1/3} .
\end{equation}
The implicit constant may depend on $C_0$.
\end{lemma}
\begin{proof}
We interpolate between the two maxima after smoothing both the maximum and the indicator of a half-line.
We need bounds that remain valid as we remove the smoothing of the maximum at each fixed $N$ and $d$.
Since a Kolmogorov distance is at most one, we may assume $\epsilon$ sufficiently small, so that $A^2/N$ is also small.

\step{Step 1. Differentiating along the interpolation.}
For $\lambda>0$, set
\[
 m(y)=\lambda^{-1}\log\sum_i e^{\lambda y_i},\qquad
 p=\nabla m,\qquad L=\nabla^2m=\lambda(\diag p-pp^\T).
\]
For any symmetric matrix $B$ we retain the signs of the entries of $L$ by writing
\begin{equation}\label{s:hesspair}
 \ell_B:=\tr(BL)=\frac{\lambda}{2}\sum_{i,j}p_ip_j
                       (B_{ii}+B_{jj}-2B_{ij}).
\end{equation}
In particular, $\ell_B\ge0$ for positive semidefinite $B$.

We interpolate as in the proof of Proposition~2.1 of \citet[Appendix~B.1]{koikewiener}.
For $0<t<1$ and $1\le z\le1+A^{-2}$, let $Y=zG+b(\sqrt t Z+\sqrt{1-t}W)$.
Write $\E_z$ for averaging uniformly over this interval of $z$, independently of the Gaussian arrays.
The small variation in the coefficient of $G$ lets us integrate $\partial_z^2m(Y)$ in Step~2.
We remove it in Step~4.
Let $g$ be a smooth decreasing step from one to zero on any interval of length $\epsilon/A$, with $\|g^{(j)}\|_\infty\lesssim(A/\epsilon)^j$ for $j=1,2$.
Set $g_z(x)=g(x/z)$ and $\varphi=g_z\circ m$.
By \citet[Lemmas~3 and~4]{cckcompare},
\[
 \nabla\varphi=g_z'(m)p,\qquad
 \varphi''=g_z'(m)L+g_z''(m)pp^\T.
\]
All derivatives of $m$ and $\varphi$ below are evaluated at $Y$.
To bound the terms involving $G$ in Step~2, use a smooth cutoff $\chi=\chi(G)$ in $[0,1]$ equal to one for $\|G\|_\infty\le A$ and zero for $\|G\|_\infty\ge2A$, with $\|\nabla\chi\|_1\le C/A$.
Convolving a sup-norm Lipschitz cutoff with a smooth density supported on $\{\|x\|_\infty<A/4\}$ gives such a function.

For smooth $\psi$ with bounded first derivatives, integration by parts \citep[Lemma~2]{cckcompare} in row $k$ of $H$ gives
\[
 \E\{(H_{ki}^2-1)\psi(Z)\}
 =\sqrt{2/N}\sum_j R_{ij}\E[H_{ki}H_{kj}\partial_j\psi(Z)].
\]
Summing in $k$ and dividing by $\sqrt{2N}$ gives $\E Z_i\psi(Z)=\sum_jR_{ij}\E[C_{ij}\partial_j\psi(Z)]$.
The corresponding identity for $W$ has $R_{ij}^2$ in place of $R_{ij}C_{ij}$.
Apply the first identity conditionally on $(G,W)$ and the second conditionally on $(G,H)$.
For each fixed $z$ we obtain
\begin{align}
 \partial_t\E[\chi\varphi(Y)]
 &=\frac b2\sum_i\E\left[\chi\varphi_i
               \left(\frac{Z_i}{\sqrt t}-\frac{W_i}{\sqrt{1-t}}\right)\right]\notag\\
 &=\frac{b^2}2\E\!\left[\chi\tr\{[R\circ(C-R)]\varphi''\}\right].
 \label{s:wishdiff}
\end{align}
At fixed finite dimension and $\lambda$, the singularities in the first line are integrable at both endpoints.
We separate the matrix in \eqref{s:wishdiff} into two terms,
\begin{equation}\label{eq:splitwish}
 R\circ(C-R)=(C-R)+B,\qquad B=(R-\bOne\bOne^\T)\circ(C-R).
\end{equation}

We use a rotation for $C-R$ and exploit the zero diagonal of $B$ for the second term.

\step{Step 2. A uniform bound for the contribution of $C-R$.}
For fixed $z$ put
\[
 k=b\sqrt{2t/N}/z,\qquad P=\diag G,\qquad D=I-kP,\qquad C^*=DCD .
\]
We first replace $C$ by $C^*$ because a rotation gives an identity for $C^*-R$ involving only first derivatives of $\varphi$.
Rotate $G$ and row $H_l$ by the same angle in every coordinate, with velocities $H_l,-G$ at angle zero.
This preserves their joint law since the two rows are independent with the same Gaussian law.
The velocities of $Y_i$ and $D_{ii}H_{li}$ are, respectively,
\[
 zD_{ii}H_{li},\qquad -G_i+k(G_i^2-H_{li}^2).
\]
Differentiate $\E[\chi\sum_iD_{ii}H_{li}\varphi_i]$ at angle zero and average over $l$.
Writing $\chi_j=\partial_j\chi$ and using invariance gives
\[
 z\E[\chi\tr(C^*\varphi'')]
 =\E\chi\sum_i\{G_i+k(C_{ii}-G_i^2)\}\varphi_i
    -\E\sum_{j,i}\chi_j C_{ji}D_{ii}\varphi_i.
\]
Integrating the term with $G_i$ by parts yields
\begin{align}
 z\E[\chi\tr((C^*-R)\varphi'')]
 &= k\E\chi\sum_i(C_{ii}-G_i^2)\varphi_i\notag\\
 &\quad-\E\sum_{j,i}\chi_j(C_{ji}D_{ii}-R_{ji})\varphi_i .
 \label{s:rotation}
\end{align}
On $\{\|G\|_\infty\le2A\}$, we have $|k|\lesssim A/N$ and
\[
 \max_{i,j}|C_{ji}D_{ii}-R_{ji}|
 \le\max_{i,j}|C_{ij}-R_{ij}|+2A|k|\max_i C_{ii}.
\]
The right-hand side has expectation $O(A/\sqrt N)$ by \eqref{eq:gcols}.
Since $\sum_i|\varphi_i|\le\|g_z'\|_\infty$, the absolute value in \eqref{s:rotation} is at most $C\|g_z'\|_\infty(A^3/N+1/\sqrt N)$.

To return to $C$, we treat $g_z'(m)L$ and $g_z''(m)pp^\T$ separately.
The first term requires a bound on $|\ell_{C^*}-\ell_C|$.
Apply \eqref{s:rotation} with $\varphi=m$.
Conditional on $(H,W)$, integration by parts gives $z\E_G\ell_R=\E_G\sum_i p_iG_i\le a$.
As $\ell_R\ge0$, the preceding bound gives $\E[\chi\ell_{C^*}]\lesssim A$.
For the Frobenius norm $\|\cdot\|_{\mathrm F}$ we have
$\sqrt{\ell_{C^*}}=\|L^{1/2}DC^{1/2}\|_{\mathrm F}$, so
\[
 |\sqrt{\ell_{C^*}}-\sqrt{\ell_C}|\le |k|\sqrt{\ell_{PCP}},\qquad
 \ell_{PCP}\le 2\|G\|_\infty^2\ell_C+2\max_i C_{ii}\,\ell_{GG^\T}.
\]
The second inequality follows from \eqref{s:hesspair} by writing
$G_iH_i-G_jH_j=G_i(H_i-H_j)+(G_i-G_j)H_j$.
We can now use the average over $z$ to control $\ell_{GG^\T}$.
For each realization,
\[
 \E_z\ell_{GG^\T}
 =A^2\big[\partial_zm(Y)\big]_{z=1}^{1+A^{-2}}
 \le 2A^2\|G\|_\infty ,
\]
since $\partial_z^2m(Y)=\ell_{GG^\T}$ and $\partial_zm(Y)=p^\T G$.
Define $B_0=\E_z\E[\chi\ell_C]$ and $B_1=\E_z\E[\chi k^2\ell_{PCP}]$.
By \eqref{eq:gcols} and the cutoff,
\[
 B_1\lesssim (A^4/N^2)(B_0+A),\qquad
 B_0\le 2\E_z\E[\chi\ell_{C^*}]+2B_1 .
\]
Since $A^4/N^2$ is small, substituting the first bound into the second gives $B_0\lesssim A$.
The bound on $|\sqrt{\ell_{C^*}}-\sqrt{\ell_C}|$ and Cauchy--Schwarz then give
\[
 \E_z\E[\chi|\ell_{C^*}-\ell_C|]
 \le2\sqrt{B_0B_1}+B_1\lesssim A^3/N .
\]
For the term with $g_z''$ use
$|p^\T(C^*-C)p|\le\max_{i,j}|C^*_{ij}-C_{ij}|\lesssim (A^2/N)\max_i C_{ii}$ on the support of $\chi$.
Combining the last two estimates with \eqref{s:rotation} yields
\begin{equation}\label{s:wishfirst}
 \left|\E_z\E[\chi\tr((C-R)\varphi'')]\right|
 \lesssim (A^4/N+A/\sqrt N)/\epsilon^2 .
\end{equation}

\step{Step 3. Bounding the contribution of $B$ near the maximum.}
We may delete duplicate vectors $f_i$ at the outset.
Then $Y$ has a unique maximizer almost surely by independence of $G$.
As $\lambda\to\infty$, $p$ tends to the corresponding coordinate vector, so $p^\T Bp\to0$ since $B_{ii}=0$.
The absolute value is bounded by $2\max_{i,j}|C_{ij}-R_{ij}|$, which is integrable by \eqref{eq:gcols}.

It remains to bound $\ell_B$.
Since $p_i\le e^{-\lambda d_i}$, we can use the gaps $d_i$ to localize the sum.
Take $l=1/a+|b|$ and use $d_i,B_l$ from \eqref{s:near} for the present $Y$.
Since $0\le1-R_{ij}\le2$, \eqref{s:hesspair} gives
\begin{align*}
 |\ell_B|
 &\le\sqrt{2/N}\,\lambda\sum_{i,j}p_ip_j(1-R_{ij})
                      \{B_l+(d_i+d_j)/l\}\\
 &\le\sqrt{2/N}\left\{B_l\ell_R+\frac4l\sum_i\lambda d_i e^{-\lambda d_i}\right\}.
\end{align*}
For fixed finite dimension, the sum in the last line tends to zero in mean by dominated convergence.
To bound $\E[\chi B_l\ell_R]$, integrate by parts in $G$ to obtain
\[
 \begin{aligned}
 z\E[\chi B_l\ell_R]
 &=\E\left[\chi B_l\sum_i p_iG_i\right]
    -\E\sum_{j,i}R_{ji}p_i\partial_j(\chi B_l)\\
 &\lesssim A\,\E B_l+1/l\lesssim A(1+a|b|).
 \end{aligned}
\]
Indeed, as a function of $G$, $B_l$ has Lipschitz constant at most $4z/l$ in the ambient sup norm.
Convolving $B_l$ with a smooth density bounds the $\ell_1$ norm of the resulting gradient by $4z/l$.
Apply the identity to the smooth approximation and pass to the limit in the bound, which also covers singular $R$.
The last inequality uses \eqref{s:near}.
Since $|b|\le A/\sqrt N$ and $a\le A$, we have shown that
\begin{equation}\label{s:wishsecond}
 \limsup_{\lambda\to\infty}\int_0^1
 \left|\E_z\E[\chi\tr(B\varphi'')]\right|\cd t
 \lesssim (A^2/\sqrt N+A^4/N)/\epsilon .
\end{equation}
Here both applications of dominated convergence also apply to integration in $t$ and $z$ at fixed $N$ and dimension.

\step{Step 4. Passing to distribution functions.}
Integrate \eqref{s:wishdiff}, average in $z$ and let $\lambda\to\infty$.
For $U=Z,W$, write $T_U(v)=\max_i(G_i+vU_i)$.
By \eqref{eq:splitwish}, \eqref{s:wishfirst} and \eqref{s:wishsecond},
\[
 \begin{aligned}
 &\left|\E_z\E\left[\chi\{g(T_Z(b/z))-g(T_W(b/z))\}\right]\right|\\
 &\qquad\lesssim\frac{b^2}{\epsilon^2}(A^2/\sqrt N+A^4/N)
 \lesssim\frac{A^4/N^{3/2}+A^6/N^2}{\epsilon^2}
 \lesssim\epsilon .
 \end{aligned}
\]
Indeed, $a^4/N^{3/2}+a^6/N^2\lesssim a^3/N=\epsilon^3$ for $1\le a\le N^{1/3}$, and the terms from $\sqrt{\log(eN)}$ in $A$ are $O(N^{-1})$.
Removing $\chi$ costs at most $\PP(\|G\|_\infty>A)=O(N^{-2})$ by Gaussian concentration for large $C_0$.

We next replace $b/z$ by $b$.
For either $U$, condition on $U$ and use
$|T_U(b/z)-T_U(b)|\le |b|\max_i|U_i|/A^2$.
The interval bound in Lemma~\ref{s:gpaths}, integrated against $-g'$, gives
\[
 |\E g(T_U(b/z))-\E g(T_U(b))|
 \lesssim a|b|\E\max_i|U_i|/A^2
 \lesssim a^2|b|/A^2\lesssim\epsilon
\]
by \eqref{eq:gcols} for $Z$ and Lemma~\ref{s:gpaths} for $W$.
Finally bracket the indicator of $(-\infty,x]$ by steps decreasing on $[x-\epsilon/A,x]$ and $[x,x+\epsilon/A]$.
The interval cost at $T_W(b)$ is $O(a\epsilon/A)$, uniformly in $x$, proving \eqref{eq:wish}.
\end{proof}

\section{The Reference Distributions}\label{app:reference}

Consider a sample of $n$ independent copies of $G$, which we call the reference sample.
On a finite set, a rotation of the reference sample gives $M_T$ the law of $T_{n-1}$ in Supplement~\ref{s:localize}.
We compare $T_N$ and $J_\nu$ with the same Gaussian maximum and establish \eqref{eq:ranks} on the reference sample.

\subsection{Conditional probabilities with shared denominators}

To control the second moment of the conditional cdf in \eqref{eq:ranks}, we use two independent multiplier draws on the same sample.
After a rotation, the two denominators share $n-3$ Gaussian rows.
The following lemma bounds the variation in a conditional probability due to the shared rows.

\begin{lemma}[Shared denominators]\label{s:variance}
Let $f$ range over a finite collection of unit vectors, $G_f$ be their isonormal evaluations, and $H$ be an independent matrix with $N$ independent standard normal rows.
Then for each $t$,
\[
 \Var_H\left[\PP_G\{G_f\le t\|Hf\|/\sqrt N
                   \text{ for all } f\}\right]\le Ct^2/N .
\]
\end{lemma}
\begin{proof}
By the Gaussian Poincar\'e inequality, it suffices to bound the gradient in $H$ of a smooth approximation to the conditional probability.
Write $G_f=\langle g_0,f\rangle$ for a standard normal vector $g_0$.
Let $g$ be a smooth decreasing function with values in $[0,1]$ and derivative of compact support.
Set
\[
 Z=\max_f\{G_f-t\|Hf\|/\sqrt N\},\qquad
 p_f=\E_G[-g'(Z)\one_{\{I=f\}}],
\]
where $I$ is the maximizing vector, unique almost surely after deletion of duplicates.
We first bound a weighted sum of projections to avoid a factor depending on the number of vectors.
For any vector $v$,
\begin{equation}\label{s:projgrad}
 \sum_f p_f|\langle v,f\rangle|\le C\|v\|.
\end{equation}
To see this, take $\|v\|=1$ and condition on the projection of $g_0$ onto $v^\perp$.
As a function of $\langle g_0,v\rangle$, $Z$ is convex, so $g(Z)$ has total variation at most two.
Its absolute derivative is $-g'(Z)|\langle v,I\rangle|$ almost everywhere.
Integrating against the standard normal density proves \eqref{s:projgrad}.

To apply \eqref{s:projgrad}, differentiate $\E_G g(Z)$ with respect to $H$.
Almost surely, the gradient is
\[
 \frac{t}{\sqrt N}\sum_f p_f\frac{Hf}{\|Hf\|} f^\T .
\]
For a matrix $D'$ of Frobenius norm one and an independent standard normal $N$-vector $z$, \eqref{s:projgrad} gives
\[
 \sum_f p_f\|D'f\|
 =\sqrt{\pi/2}\,\E_z\sum_f p_f|\langle D'^\T z,f\rangle|
 \le C\E_z\|D'^\T z\|\le C .
\]
Taking the supremum over $D'$ bounds the squared Frobenius norm of the gradient by $Ct^2/N$.
The Gaussian Poincar\'e inequality \citep[Proposition~10.1(b) with $c=1$]{sw} applies by smooth approximation since $\E_G g(Z)$ is Lipschitz in $H$.
Thus $\Var_H[\E_G g(Z)]\le Ct^2/N$.
Let $g$ tend to the indicator of $(-\infty,0]$ and apply bounded convergence.
\end{proof}

We follow the two-replicate argument of \citet{hoeffding1952} as in \citet[Lemma~4.1]{dumbgen2013} and \citet[Lemma~2.3]{bucher2019}.
The next lemma reduces uniform convergence of the conditional cdf to a second moment bound.

\begin{lemma}[Uniform convergence of conditional cdfs]\label{lem:mesh}
Let $D$ be a random cdf and $F^\circ$ a continuous deterministic cdf, both possibly depending on $n$.
Then
\begin{equation}\label{s:mesh}
 \sup_t\E[(D(t)-F^\circ(t))^2]=o(1)
 \quad\Longrightarrow\quad
 \|D-F^\circ\|_\infty=o_P(1).
\end{equation}
\end{lemma}
\begin{proof}
By monotonicity it suffices to control the error at finitely many quantiles.
For any integer $l\ge2$, consider the quantile grid $t_j=(F^\circ)^{-1}(j/l)$, $1\le j<l$.
By continuity $F^\circ(t_j)=j/l$, so monotonicity gives
\[
 \|D-F^\circ\|_\infty
 \le 1/l+\max_{1\le j<l}|D(t_j)-j/l|.
\]
For fixed $l$, Chebyshev's inequality and a union bound give convergence in probability of the maximum to zero.
Now let $l\to\infty$.
\end{proof}

\subsection{Classical and proposed Student processes}
\begin{proposition}[Comparison on the Gaussian sample]\label{prop:gauss}
Suppose $a^3/n\to0$ and $N=n-O(1)$.
On the finite set, the cdf of $T_N$ at $t$ equals
\begin{equation}\label{eq:gaussbench}
       \PP\{\max_i(G_i-tW_i/\sqrt{2n})\le t\}+o(1)
\end{equation}
uniformly for $|t|\le La$ for each fixed $L$.
The same assertion holds for $J_\nu$ if $a^4|1/\nu-1/(n-1)|\to0$.
On the reference sample the conditional cdf of $Y_1$ on the grid is within $o_P(1)$ in sup norm of the cdf of $T_N$ on that grid.
\end{proposition}
\begin{proof}
We first linearize the two denominators at a fixed threshold $t$.
For the classical process this leaves the sample variance fluctuations $Z_i$ to be replaced by $W_i$.
For the joint SA the linear term already involves $W_i$.
We then use the comparison for the classical process to analyze the multiplier draws.

Fix $L$ and restrict attention to $|t|\le La$.
If $U$ and $V$ are the maxima before and after a replacement, then for any $\delta>0$,
\begin{equation}\label{s:bracketmax}
 |\PP(U\le t)-\PP(V\le t)|
 \le\PP(a|U-V|>\delta)+\PP(|V-t|\le\delta/a).
\end{equation}
For $V=\max_i(G_i+bW_i)$ the second term is $O(\delta)$ by \eqref{eq:offset} conditional on $W$.
For $V=\max_i(G_i+bZ_i)$ the same bound follows by conditioning on $Z$.
Thus it suffices to show that the first probability tends to zero uniformly in $t$ for each $\delta>0$ and then let $\delta\downarrow0$.

\step{Step 1. Linearizing the classical Student process.}
The event $T_N\le t$ is equivalent to $\max_i\{G_i-t(\sqrt{C_{ii}}-1)\}\le t$.
For $x=C_{ii}$, rationalization gives
\[
 |\sqrt x-1|\le\sqrt{2/N}|Z_i|,\qquad
 \left|\sqrt x-1-\frac{Z_i}{\sqrt{2N}}\right|
 =\tfrac12(\sqrt x-1)^2\le Z_i^2/N .
\]
It suffices to control the remainder at two indices.
Let $I,J$ be maximizers of the original score and of $G_i-tZ_i/\sqrt{2N}$, respectively.
The first inequality and Lemma~\ref{s:localized} with $l=a/\sqrt N$ give
$|Z_I|+|Z_J|=O_P(1+a^2/\sqrt N)$.
By the second inequality the absolute difference of the two maxima, multiplied by $a$, is at most
\[
 \frac{a|t|}N\max(Z_I^2,Z_J^2)
 =O_P(a^2/N+a^6/N^2)=o_P(1).
\]
By \eqref{s:bracketmax}, linearization changes the cdf by $o(1)$.
To replace $Z_i$ by $W_i$, apply Lemma~\ref{s:wishart} with $b=-t/\sqrt{2N}$ and $C_0$ large enough for $L$.
Replacing $N$ by $n$ in the resulting coefficient of $W$ costs $O_P(a^3n^{-3/2})$ on the same scale since $\max_i|W_i|=O_P(a)$.
This proves \eqref{eq:gaussbench} for $T_N$.

\step{Step 2. Linearizing the joint SA.}
We need a global bound on the chi-square quantile for localization and a local expansion at the selected indices.
For real $m\to\infty$ define
\[
 Q_m(w)=\sqrt{2m}\left\{\sqrt{F_{\chi^2_m}^{-1}(\Phi(w))/m}-1\right\}.
\]
We show that
\begin{equation}\label{eq:chi}
 \begin{aligned}
 |Q_m(w)|&\le C(1+|w|) && (w\in\R),\\
 Q_m(w)&=w+O((1+w^2)/\sqrt m) && (|w|=o(\sqrt m)).
 \end{aligned}
\end{equation}
For the first bound write $x=\sqrt{F_{\chi^2_m}^{-1}(\Phi(w))/m}$.
Use the upper chi-square tail if $x\ge1$ and the lower tail otherwise.
The Chernoff bound from the chi-square moment generating function gives
\[
 \Phi(-|w|)\le \exp\{-m(x^2-1-2\log x)/2\}
 \le \exp\{-m(x-1)^2/2\}.
\]
The normal Mills lower bound \citep{gordon1941} now gives the first inequality.

For the local expansion, write $y=\operatorname{sign}(x-1)\{m(x^2-1-2\log x)\}^{1/2}$ for $x>0$.
With shape $m/2$ and argument $mx^2/2$, \citet[eqs.~(2.1) and (2.3)--(2.6)]{temme1992} gives
\[
 F_{\chi^2_m}(mx^2)=\Phi(y)+O\!\left(\phi(y)/\sqrt m\right)
 \qquad (|y|=o(\sqrt m)).
\]
Indeed, Temme's variable $\eta=y\sqrt{2/m}$ tends to zero and the leading coefficient is bounded near zero.
For $|w|=o(\sqrt m)$, $\phi(y)/\phi(w)\to1$ uniformly on $|y-w|\le C/\sqrt m$ for fixed $C$.
Evaluating at $y=w\pm C/\sqrt m$ for sufficiently large $C$ brackets $\Phi(w)$.
Hence at the required quantile $y=w+O(m^{-1/2})$.
Inverting at $x=1$ gives $x=1+y/\sqrt{2m}+O(y^2/m)$ and proves \eqref{eq:chi}.

We now set $m=\nu$.
Under \eqref{m:df},
\[
 a^4|1/\nu-1/n|\le a^4|1/\nu-1/(n-1)|+a^4/\{n(n-1)\}=o(1),
 \qquad a^3/\nu=o(1).
\]
For finite $\nu$, compare the maxima of
\[
 G_i-tQ_m(W_i)/\sqrt{2m}\qquad\text{and}\qquad G_i-tW_i/\sqrt{2m}.
\]
The event that the first maximum is at most $t$ is exactly $J_m\le t$.
By the global bound in \eqref{eq:chi} and Lemma~\ref{s:localized}, at either maximizing index $I$, $|W_I|=O_P(1+a^2/\sqrt m)=o_P(m^{1/6})$.
The local expansion in \eqref{eq:chi} therefore applies at both indices.
It bounds the difference of the maxima, multiplied by $a$, by $O_P(a^2/m+a^6/m^2)=o_P(1)$.
For $m=\infty$ the two maxima both equal $M$.

To change the linear coefficient from $-t/\sqrt{2\nu}$ to $-t/\sqrt{2n}$, apply Lemma~\ref{s:localized} at both maximizing indices again.
Writing $d=|1/\nu-1/n|$, the error on the scale multiplied by $a$ is
\[
 O_P\left(a^2|\nu^{-1/2}-n^{-1/2}|
                 \{1+a^2(\nu^{-1/2}+n^{-1/2})\}\right)
 =O_P(a^2\sqrt d+a^4d)=o_P(1).
\]
Here we used $|\sqrt x-\sqrt y|\le\sqrt{|x-y|}$ and the difference of squares.
This proves \eqref{eq:gaussbench} for $J_\nu$ by \eqref{s:bracketmax}.

\step{Step 3. The conditional cdf of the multiplier maximum.}
On the grid write $F_N^T$ for the cdf of $T_N$ and $D(t)=\PP_\xi(Y_1\le t)$ on the reference sample.
For two independent multiplier draws conditional on this sample, put $E_j=\{Y_j\le t\}$, $j=1,2$.
To apply Lemma~\ref{lem:mesh}, it suffices to show that, uniformly in $t$,
\begin{equation}\label{s:twodraws}
 \E D(t)=\PP(E_1)=F_N^{T}(t)+o(1),\qquad
 \E[D(t)^2]=\PP(E_1\cap E_2)=F_N^{T}(t)^2+o(1).
\end{equation}

\emph{One draw.}
Write $x_i$ for the $i$th grid column on the reference sample and $P_0=I_n-\one\one^\T/n$ for the projection off the constants.
Condition on the two centered unit multiplier directions $u_1,u_2$.
By \eqref{m:sphere},
\[
 E_j=\left\{u_j^\T x_i\le
 t\|(P_0-u_ju_j^\T)x_i\|/\sqrt{n-2}\ \text{for all }i\right\}.
\]
For each $j$, rotation of the rows gives $\PP(E_j\mid u_1,u_2)=F_{n-2}^{T}(t)$.
By Step~1 this equals $F_N^{T}(t)+o(1)$.

\emph{Two draws.}
We first give the two statistics the same denominators.
For $n\ge4$, let $P_\perp$ project onto the orthogonal complement of $\operatorname{span}(\one,u_1,u_2)$, of dimension $n-3$ almost surely.
Let $E_j'$ denote $E_j$ with $P_\perp$ in the denominator in place of $P_0-u_ju_j^\T$, keeping the divisor $n-2$.
These two events are nested for each sign of $t$ since the projected length can only decrease.
With $t'=t\sqrt{(n-3)/(n-2)}$,
\[
 \PP(E_j\mathbin\triangle E_j'\mid u_1,u_2)
 =|F_{n-2}^{T}(t)-F_{n-3}^{T}(t')|=o(1).
\]
Indeed, Step~1 compares $F_{n-2}^{T}$ and $F_{n-3}^{T}$ at $t$.
Conditioning on the denominator lengths, the threshold change from $t$ to $t'$ costs at most
$Ca|t-t'|\E\max_i\sqrt{C_{ii}}\lesssim a^2/n$ by Lemma~\ref{s:gpaths} and \eqref{eq:gcols}.

It remains to control the covariance of the two indicators with shared denominators.
We condition on the directions and the $n-3$ common Gaussian rows.
The two Gaussian numerators are independent of the common rows and have cross covariance $rR$, where $r=\langle u_1,u_2\rangle$.
Their indexing subspaces consist of $u_j\otimes v$ with $v$ in the span of the grid vectors.
Thus the largest absolute inner product of unit vectors in the two subspaces is $|r|$.
The centered indicators of $E_1',E_2'$ have Hermite rank at least one unless they vanish identically.
Gebelein's inequality \citep[Theorem~6 in the arXiv version]{npy2019} therefore bounds their conditional covariance in absolute value by $|r|$.
The two conditional probabilities coincide and do not depend on the directions.
By Lemma~\ref{s:variance}, their common variance over the shared rows is at most $C(t')^2/(n-3)$.
Since the directions are independent and isotropic on the centered unit sphere, $\E|r|\le(\E r^2)^{1/2}=1/\sqrt{n-1}$.
The law of total covariance therefore gives
\[
 |\PP(E_1'\cap E_2')-F_{n-3}^{T}(t')^2|
 \le 1/\sqrt{n-1}+C(t')^2/(n-3)=o(1).
\]
Combining the last two comparisons proves \eqref{s:twodraws} uniformly on $|t|\le La$.

\emph{Uniformity in the threshold.}
For $N=n-O(1)$, \eqref{eq:gcols} and $\E\max_i|G_i|\lesssim a$ give
\[
 \PP(|T_N|>La)
 \le\PP(\min_i\sqrt{C_{ii}}<1/2)+\PP(\max_i|G_i|>La/2)
 \le o(1)+C/L .
\]
For $t<-La$, both moments of $D(t)$ are bounded by $\PP(T_{n-2}<-La)$.
For $t>La$, $1-D(t)^2\le2(1-D(t))$ gives the corresponding bound with twice the upper tail probability.
Letting $L$ increase proves \eqref{s:twodraws} on the whole line.
Expanding the square now gives the premise of \eqref{s:mesh} with $F^\circ=F_N^T$.
This cdf is continuous by conditioning on the positive denominators.
Lemma~\ref{lem:mesh} now gives the conditional assertion.
\end{proof}

\subsection{Comparison on the reference sample}
\label{s:proofreference}

\begin{proof}[Verification of \eqref{eq:bench}--\eqref{eq:ranks} on the reference sample]
Return to the original class and set $a=1+\E M$.
Suppose $a^3/n\to0$ and, for \eqref{eq:ranks}, assume \eqref{m:grid}.
We extend \eqref{eq:gaussbench} to $\cF$ before fixing the coefficient of $W$.

\step{Step 1. Passing to the full class.}
On each finite set, rotating the reference rows to put the normalized sum first gives $M_S$ the law of the corresponding Gaussian maximum and $M_T$ the law of $T_{n-1}$.
Pass to a countable determining class by exhaustion.
For the sample variances, \eqref{eq:gcols} and monotone convergence give $\E\sup_f|V_f-1|\lesssim a/\sqrt n+a^2/n=o(1)$.
This and Lemma~\ref{s:gpaths} give \eqref{eq:good}.
In particular, the event $\inf_fV_f=0$ has probability $o(1)$.

The bounds in \eqref{eq:gaussbench} are uniform in the size of the finite set.
The events that all the ratios are at most $t$ decrease to the corresponding event for the countable class, up to the exceptional event just bounded for $M_T$.
For $J_\nu$ with $\nu<\infty$, boundedness of $W$ ensures that the denominators are bounded away from zero almost surely at each $n$.

\step{Step 2. A common Gaussian supremum.}
It suffices to compare both cdfs with $F$, the cdf of $M^\dagger$, on $|t-a|\le C$ for each fixed $C$.
On this interval, \eqref{s:coefwindow}, symmetry of $W$ and \eqref{eq:ac} give
\[
 \PP\left\{\sup_f(G_f-tW_f/\sqrt{2n})\le t\right\}
 =F(t)+o(1)
\]
uniformly in $t$.
Thus both the reference cdf of $M_T$ and the cdf of $J_\nu$ under \eqref{m:df} are within $o(1)$ of $F$ on this window.
Since $M^\dagger=a+O_P(1)$, monotonicity extends both conclusions to the whole line by increasing $C$.
Together with Lemma~\ref{lem:coef}, this proves \eqref{eq:bench} on the reference sample and the assertion for $J_\nu$, including $\nu=\infty$ when allowed by \eqref{m:df}.

\step{Step 3. The multiplier distribution on the grid.}
By Proposition~\ref{prop:gauss}, it remains to compare the grid cdf of $T_N$ with $F$.
Under \eqref{m:grid}, \eqref{eq:grid} gives $a\,\E\left|M^\dagger-\max_{f\in\cF_g}(G_f+sW_f)\right|=o(1)$.
The coefficient comparison \eqref{s:coefwindow} is valid on the grid with the original $a$, since its proof uses only the upper bound $1+\E\max_{\cF_g}G_f\le a$.
Thus $T_N$ on the grid has cdf $F+o(1)$ uniformly by \eqref{eq:gaussbench}, \eqref{eq:ac} and the same window argument.
Proposition~\ref{prop:gauss} now gives \eqref{eq:ranks}.
\end{proof}

\noindent\emph{Justification of Remark~\ref{rm:origin}.}
It suffices to compare the probability of each intermediate Gaussian event with $F(t)$.
For $|t-a|\le C$, \eqref{s:coefwindow} suffices for the coefficient $t/\sqrt{2c}$ with $c=n-1$.
For $c=\nu$, first use Step~2 of Proposition~\ref{prop:gauss} to replace $\nu$ by $n$ and then apply \eqref{s:coefwindow}.
In either case $\sup_f|W_f|/\sqrt{2c}=o_P(1)$ by Lemma~\ref{s:gpaths} and $a^3/c\to0$.
When this ratio is below one, the event $G_f\le t(1-W_f/\sqrt{2c})$ for all $f$ is increasing in $t$.
The same window argument applies to its probability up to $o(1)$.
Together with Theorem~\ref{m:finite} on the original sample this justifies the single arrows in the remark.

\section{Bounds under the Envelope Condition}\label{s:smallproof}

We prove the bounds involving $r_{1n}$ in Theorem~\ref{m:finite} and Lemma~\ref{s:reference}.
We approximate $M_S$ and $M_T$ by the same maximum of bounded sums.
Since the approximation error and the maximum depend on the same observations, we control the cdf error by conditioning on one half of the sample at a time.

Throughout this section, we assume Condition~\ref{m:entropy} and use the countable subclass in Supplement~\ref{sec:transfer}, including the net points.
Write $K=K_n$, $u=t_n$ and $\eta=uK/\sqrt n$, so $r_{1n}=a\eta$.
The smallest admissible $u$ exists by right continuity of the tail integral and its convergence to zero.
By definition,
\begin{equation}\label{s:tailenvelope}
 P[F_0^j\one_{\{F_0>u\}}]
 \le u^{j-2}P[F_0^2\one_{\{F_0>u\}}]\le u^j K/n,
 \qquad j=1,2.
\end{equation}
To verify the inequality following \eqref{m:rateone} when $K\le n$, put $z=b(n/K)^{1/q}\ge1$.
For finite $q$, $P[F_0^2\one_{\{F_0>z\}}]\le b^qz^{2-q}=z^2 K/n$, and for $q=\infty$ the tail integral is zero.
Thus $u\le z$.
When $K>n$, both sides of the inequality equal one.

If $\cF$ is finite and $K=\log(e|\cF|)$, the bound $\dk(M_S,M)\lesssim r_{1n}$ follows directly from \citet[Corollary~1.3, (1.5)]{hecheng}.
Indeed, take $X_i=(f(Z_i)/\sqrt n)_{f\in\cF}$ in their notation.
Then $g_\Sigma=\E\max_f|G_f|\lesssim a$ and
\[
 v(u/\sqrt n)=\sum_{i=1}^n\E\big[\|X_i\|_\infty^2\one_{\{\|X_i\|_\infty>u/\sqrt n\}}\big]
 \le P[F_0^2\one_{\{F_0>u\}}]\le u^2K/n .
\]
Thus both terms $uK/\sqrt n$ and $v(u/\sqrt n)/(u/\sqrt n)$ in that bound are at most $\eta$.
For the conditional truncation argument in the finite-dimensional case, see \citet[Appendix~E.1]{cckksharp} and \citet[Appendix~C.1]{hecheng}.

\subsection{Approximation on a finite net}\label{sec:envnet}

Since a Kolmogorov distance is at most one, it suffices to consider $r_{1n}$ below a sufficiently small absolute constant.
In particular, $1\le u\le\sqrt n$.
If $r_{1n}\to0$, Lemma~\ref{s:gpaths} and $u\ge1$ give
\begin{equation}\label{eq:smallwidth}
    auK/\sqrt n\to0,\qquad a^2\lesssim K,\qquad
    a^3/\sqrt n\to0 .
\end{equation}
Put $f^o=f\one_{\{F_0\le u\}}$ and $r=2n^{-2}$.
For a deterministic set $I$ of indices, denote the empirical measure of $(Z_i)_{i\in I}$ by $P_I$.

\begin{lemma}[Truncation and estimation of the variances]\label{lem:envmom}\prooflink{pf:envmom}
For $n/3\le |I|\le n$, taking both suprema over $e_P(f,g)<r$, we have
\[
 \E\sup |\sqrt n(P_I-P)(f^o-g^o)|\lesssim\eta,\qquad
 \E\sup e_{P_I}(f^o,g^o)^2\lesssim u^2K/n .
\]
If $r_{1n}\to0$, then
\begin{equation}\label{eq:smallvar}
\begin{aligned}
 \sup_f|P_nf|&=O_P(\sqrt{K/n}),\\
 \sup_f|V_f-1|+\sup_f|P_n[(f^o)^2]-1|
     &=O_P(u\sqrt{K/n})=o_P(a^{-2}).
\end{aligned}
\qedhere
\end{equation}
\end{lemma}

To control the error from omitting the quadratic term in \eqref{m:decomposition}, we include one further statistic.
Since $L_{t,f}=S_f-t(V_f-1)/2$ and $1+V_f>0$, we have
\[
 \sup_f L_{t,f}\le t
 \quad\Longleftrightarrow\quad
 M_L:=\sup_f\frac{2S_f}{1+V_f}\le t
 \qquad(t\in\R).
\]
We can therefore bound the cdf error due to linearization by comparing both $M_T$ and $M_L$ with $M$.

By the covering argument in Lemma~\ref{s:gpaths}, we may take an $n^{-2}$-net $\cD\subseteq\cF$ in $e_P$ with $\log(e|\cD|)\lesssim K$.
Take $\cD=\cF$ when $K=\log(e|\cF|)$.
Choose $\pi f\in\cD$ within $r$ of $f$, fixing the points of the net.
Split the sample indices into two deterministic sets $I_1,I_2$ with sizes differing by at most one.
Write $h_f=f^o-Pf^o$ and put
\[
 L_{jf}=n^{-1/2}\sum_{i\in I_j}h_f(Z_i),\qquad
 L_f=L_{1f}+L_{2f},\qquad L=\max_{f\in\cD}L_f .
\]
The next two lemmas give a bound on the approximation error and then control the probability that $L$ lies within this bound of a threshold.
\begin{lemma}[Approximation by bounded sums]\label{lem:envnet}\prooflink{pf:envnet}
There are nonnegative $D_1,D_2$, each $D_j$ depending only on the observations in $I_j$, such that $\E D_j\lesssim\eta$ and
\[
 \PP\big\{\max_{V\in\{M_S,M_T,M_L\}}|V-L|>D_1+D_2\big\}\lesssim\eta .
 \qedhere
\]
\end{lemma}

\begin{lemma}[Gaussian comparison and random intervals]\label{lem:envsplit}\prooflink{pf:envsplit}
We have $\dk(L,M)\lesssim a\eta$.
For any nonnegative $D_j$ measurable with respect to the observations in $I_j$, $j=1,2$,
\begin{equation}\label{eq:splitprob}
 \sup_x\PP(|L-x|\le D_1+D_2)\lesssim a(\E D_1+\E D_2+\eta).
 \qedhere
\end{equation}
\end{lemma}
For \eqref{eq:ranks}, we first consider the Gaussian multiplier maximum $\wh M_1$ in Section~\ref{m:cal}.
\begin{lemma}[Gaussian multipliers on the grid]\label{lem:envmult}\prooflink{pf:envmult}
If $r_{1n}\to0$ and \eqref{m:grid} holds, then
\[
 \sup_t|\PP_\xi(\wh M_1\le t)-F_M(t)|=o_P(1).
 \qedhere
\]
\end{lemma}

\begin{proof}[Proof of the bounds by $r_{1n}$ in Theorem~\ref{m:finite}]
For $V=M_S,M_T,M_L$, it suffices to bound the probability that $\one_{\{V\le t\}}$ and $\one_{\{L\le t\}}$ differ.
Outside the exceptional event of Lemma~\ref{lem:envnet}, this requires $|L-t|\le D_1+D_2$.
Since $\E D_j\lesssim\eta$, Lemma~\ref{lem:envsplit} gives
\begin{equation}\label{s:smalltarget}
 \dk(V,M)\le \dk(V,L)+\dk(L,M)\lesssim a\eta,
 \qquad V=M_S,M_T,M_L .
\end{equation}
In particular, $\dk(M_T,M_L)\lesssim r_{1n}$.
To replace $M$ by $M^\dagger$, use $|M^\dagger-M|\le s\sup_f|W_f|$.
Conditioning on $W$ and applying Lemma~\ref{s:gpaths} gives
\[
 \dk(M^\dagger,M)\lesssim as\,\E\sup_f|W_f|
 \lesssim a^3/\sqrt n\lesssim r_{1n}
\]
since $a^2\lesssim K_n$ and $t_n\ge1$.
The triangle inequality gives $\dk(M_T,M^\dagger)\lesssim r_{1n}$.
\end{proof}

\begin{proof}[Proof of \eqref{eq:good} and \eqref{eq:ranks} when $r_{1n}\to0$]
For \eqref{eq:good}, it remains to bound $\sup_f|S_f|$ since Lemma~\ref{lem:envmom} gives uniform convergence of the sample variances.
Apply \eqref{s:smalltarget} to $\cF$ and $-\cF$ and use $\E\sup_f|G_f|\lesssim a$ to obtain $\sup_f|S_f|=O_P(a)$.
Since $a(s+as^2)=o(1)$ by \eqref{eq:smallwidth}, Lemma~\ref{lem:coef} gives $M^\dagger-M=O_P(s+h)=o_P(1/a)$.
Together with \eqref{eq:ac}, this proves \eqref{eq:bench}.

For \eqref{eq:ranks}, it suffices to show $Y_1-\wh M_1=o_P(1/a)$.
Under \eqref{m:grid}, $\wh M_1=O_P(a)$ by Lemma~\ref{lem:envmult}, boundedness of the cdf error and $M=O_P(a)$.
Let $D=\|P_0\xi\|$ be the length of the centered multiplier vector.
On samples with positive grid variances, the formula for the sample correlations in Section~\ref{m:cal} gives
\[
 Y_1=\frac{\sqrt{n-2}\,\wh M_1}{\sqrt{D^2-\wh M_1^2}}
      =\wh M_1+O_P(a/\sqrt n+a^3/n)
      =\wh M_1+o_P(1/a)
\]
since $D^2\sim\chi^2_{n-1}$ implies $D^2=n+O_P(\sqrt n)$ and \eqref{eq:smallwidth} gives $a^2/\sqrt n+a^4/n=o(1)$.
For each $\delta>0$, $\PP_\xi(a|Y_1-\wh M_1|>\delta)=o_P(1)$ by Markov's inequality since its expectation tends to zero.
Bracketing at $t\pm\delta/a$, applying \eqref{eq:ac} and Lemma~\ref{lem:envmult}, and letting $\delta\downarrow0$ give \eqref{eq:ranks} since $\dk(M,M^\dagger)\to0$.
\end{proof}

\subsection{Truncation and comparison of maxima}\label{sec:envmom}

\phantomsection\label{pf:envmom}
\begin{proof}[Proof of Lemma~\ref{lem:envmom}]
It suffices to bound the empirical process for the four classes below and use \eqref{s:tailenvelope} for the discarded terms.

\step{Step 1. A maximal inequality for the four classes.}
For each class in the table, $U$ is a constant envelope and $\sigma$ bounds the individual $L^2(P)$ norms.
\[
\begin{array}{lcc}
\toprule
  \text{Class} & U & \sigma\\
\midrule
 \{f^o\} &u&1\\
 \{(f^o)^2\}&u^2&u\\
 \{f^o-g^o\colon e_P(f,g)<r\}&2u&r\\
 \{(f^o-g^o)^2\colon e_P(f,g)<r\}&4u^2&2ur\\
\bottomrule
\end{array}
\]
In each row $f,g\in\cF$.
The classes are pointwise measurable by dominated convergence for $e_P$ and the strict distance cutoff.
When $K=\log(e|\cF|)$, each row has at most $|\cF|^2$ elements.
Otherwise $K=v\log(Anb)$ and each row has covering numbers at radius $\eps U$ bounded by $(CA/\eps)^{2v}$ for finitely supported $Q$.
Indeed, for $B=\{F_0\le u\}$ and $Q(B)>0$,
\[
 e_Q(f^o,g^o)=\sqrt{Q(B)}\,e_{Q(\cdot\mid B)}(f,g),\qquad
 \sqrt{Q(B)}\,\|F_0\|_{Q(\cdot\mid B),2}\le u .
\]
Apply Condition~\ref{m:entropy} to $Q(\cdot\mid B)$, using a trivial cover if $Q(B)=0$.
For differences, take product covers and choose one admissible pair in each occupied cell.
For squares, use $|x^2-y^2|\le2U|x-y|$ on $[-U,U]$ with $U$ the envelope before squaring.
For a general entropy bound for Lipschitz functions of several classes, see \citet[Supplement, Lemma~A.6]{cck2014ep}.

Let $\mathcal H$ be any row of the table.
When $K=\log(e|\cF|)$, apply Bernstein's inequality \citep[Theorem~2.8.4]{rvhdp} and integrate the union bound.
Otherwise apply \citet[Corollary~5.1]{cck2014ep}, using $v\log(CAU/\sigma)\lesssim K$ since $r=2n^{-2}$ and $1\le u\le\sqrt n$.
In both cases $|I|\ge n/3$ gives
\begin{equation}\label{s:smallvc}
 \E\sup_{h\in\mathcal H}|\sqrt n(P_I-P)h|
 \lesssim \sigma\sqrt K+U K/\sqrt n .
\end{equation}
\step{Step 2. Increments and sample variances.}
Applying \eqref{s:smallvc} to the third row gives the first increment bound since $r\le u\sqrt{K/n}$.
For the second, add the population squared distance to the bound for the fourth row divided by $\sqrt n$.
This gives $r^2+C(ur\sqrt{K/n}+u^2K/n)\lesssim u^2K/n$.

For the full sample, the first row and \eqref{s:tailenvelope} yield
\[
 \sup_f|P_nf|\le\sup_f|(P_n-P)f^o|+(P_n+P)[F_0\one_{\{F_0>u\}}]
 =O_P(\sqrt{K/n}).
\]
The second row gives $\sup_f|P_n[(f^o)^2]-1|=O_P(u\sqrt{K/n})$ since the truncation bias is at most $u^2K/n\le u\sqrt{K/n}$.
Restoring the discarded squares costs at most $P_n[F_0^2\one_{\{F_0>u\}}]=O_P(u^2K/n)$.
Using $V_f=n\{P_nf^2-(P_nf)^2\}/(n-1)$ gives the same rate $O_P(u\sqrt{K/n})$ for $\sup_f|V_f-1|$.
When $r_{1n}\to0$, \eqref{eq:smallwidth} gives $a^2u\sqrt{K/n}=(a/\sqrt K)a\eta=o(1)$, proving \eqref{eq:smallvar}.
\end{proof}

\phantomsection\label{pf:envnet}
\begin{proof}[Proof of Lemma~\ref{lem:envnet}]
To construct $D_1,D_2$, we must separate the contributions of the two halves even in products of the numerator and the error in the denominator.

\step{Step 1. Bounds for each half of the sample.}
For $j=1,2$, put $P_j'=P_{I_j}$ and define
\[
 \begin{aligned}
 A_j&=\sup_f\left|n^{-1/2}\sum_{i\in I_j}f(Z_i)-L_{j,\pi f}\right|,
 &U_j&=\max_{f\in\cD}|L_{jf}|,\\
 B_j&=\sup_f\left|\sqrt{P_j'f^2}-1\right|+u\sqrt{K/n}.
 \end{aligned}
\]
We show that
\[
 \E A_j\lesssim\eta,\qquad
 \E U_j^2\lesssim K,\qquad \E B_j^2\lesssim u^2 K/n .
\]
To bound $A_j$, write $f-h_{\pi f}=(f-h_f)+(h_f-h_{\pi f})$.
The first term is the centered tail $f-f^o-P(f-f^o)$.
Apply \eqref{s:tailenvelope} to this term and the increment bound in Lemma~\ref{lem:envmom} to the second to obtain
\[
 \E A_j\lesssim
 \sqrt n\,P[F_0\one_{\{F_0>u\}}]+\eta\lesssim\eta .
\]
For $U_j$ and $V_j^o=\max_{g\in\cD}|(P_j'-P)(g^o)^2|$, Bernstein's inequality and a union bound give, for $x\ge0$,
\[
 \PP\{U_j+(\sqrt n/u)V_j^o>
 C(\sqrt{K+x}+u(K+x)/\sqrt n)\}\le 2e^{-x}.
\]
Indeed $P(g^o)^4\le u^2$ and $\log|\cD|\lesssim K$.
Integrating this bound gives $\E U_j^2+(n/u^2)\E (V_j^o)^2\lesssim K+u^2K^2/n\lesssim K$ since $u^2K/n\le1$.
For $B_j$ the triangle inequality for empirical norms gives
\[
 B_j\lesssim\sqrt{P_j'[F_0^2\one_{\{F_0>u\}}]}
 +\sup_f e_{P_j'}(f^o,(\pi f)^o)+V_j^o+u\sqrt{K/n}.
\]
Here $|\sqrt x-1|\le |x-1|$ for $x\ge0$ and $1-P[(g^o)^2]\le u^2 K/n$.
The first two terms have expected squares $O(u^2K/n)$ by \eqref{s:tailenvelope} and Lemma~\ref{lem:envmom}, respectively.

\step{Step 2. Construction of $D_1$ and $D_2$.}
Put $A_*=\sum_j A_j$, $U_*=\sum_j U_j$ and $B_*=\sum_j B_j$.
By Step~1 and Markov's inequality, except on an event of probability $O(\eta)$, we have $A_*\le1$ and $B_*+U_*/\sqrt n$ below a sufficiently small constant.
On this event,
\[
 \sup_f|S_f|\le U_*+A_*,\qquad
 \sup_f|V_f-1|\le C(B_*+U_*/\sqrt n)\le 1/2 .
\]
Indeed $\sup_f|P_nf^2-1|\le 2B_*+B_*^2$ and $\sup_f(P_nf)^2\le(U_*+1)^2/n$.
Since $\pi$ fixes each net point, $\sup_f L_{\pi f}=L$.
Thus $|M_S-L|\le A_*$ on every sample.
On the event above, both $v^{-1/2}$ and $2/(1+v)$ are Lipschitz on the range $[1/2,3/2]$ of the variances and equal one at $v=1$.
Consequently $|M_T-L|$ and $|M_L-L|$ are bounded by
\[
 C\{A_*+U_*B_*+U_*^2/\sqrt n\}
 \lesssim\sum_{j=1}^2
       \{A_j+(u/\sqrt n)U_j^2+(\sqrt n/u)B_j^2\}.
\]
In the last inequality we used $2U_jB_k\le(u/\sqrt n)U_j^2+(\sqrt n/u)B_k^2$, including when $j\ne k$.
Take $D_j$ equal to a sufficiently large constant times the $j$th summand.
Step~1 gives $\E D_j\lesssim uK/\sqrt n=\eta$.
\end{proof}

\phantomsection\label{pf:envsplit}
\begin{proof}[Proof of Lemma~\ref{lem:envsplit}]
Once we approximate $L$ by a Gaussian maximum on the net, the same conditioning argument yields both \eqref{eq:splitprob} and the comparison with $M$.

\step{Step 1. Gaussian approximation on the net.}
Use a common isonormal process on $L^2(P)$ for $f$, $f^o$ and $h_f$.
We need $h_f$ for the centered sums in $L$ and $f^o$ for the multiplier sums in Lemma~\ref{lem:envmult}.
For $k_f=h_f$ or $f^o$, we have
\begin{align}
 \E\sup_{f\in\cF}|G_f-G_{k_{\pi f}}|
 &\le \E\sup_f|G_f-G_{\pi f}|+\E\max_{f\in\cD}|G_f-G_{k_f}|\notag\\
 &\lesssim n^{-2}\sqrt K+\sqrt K\sup_f\|f-f^o\|_{P,2}
 \lesssim\eta .
 \label{s:netiso}
\end{align}
The increment estimate in the proof of Lemma~\ref{s:gpaths} bounds the first term, which vanishes for the full net.
For the second use a Gaussian union bound on $\cD$, $\|f-h_f\|_{P,2}\le\|f-f^o\|_{P,2}$ by centering, and \eqref{s:tailenvelope}.
Thus the expected maximum of $|G_{k_f}|$ on the net is $O(a)$.
Also $\|k_f\|_{P,2}\ge1-u\sqrt{K/n}\ge1/2$.

We use \citet[Corollary~1, (5)]{cckksharp}, equivalently \citet[Theorem~1.1]{hecheng}.
Specifically, for independent centered vectors $X_i$ in $\R^p$, let $Z$ be Gaussian with the same mean and covariance as $n^{-1/2}\sum_i X_i$.
If $\|X_i\|_\infty\le B_0$ and each variance of $Z$ equals one, then for the class $\mathcal R_p$ of rectangles,
\begin{equation}\label{s:smallrect}
 \sup_{A'\in\mathcal R_p}
 \left|\PP\left(n^{-1/2}\sum_i X_i\in A'\right)-\PP(Z\in A')\right|
 \lesssim B_0\log(ep)\E\|Z\|_\infty/\sqrt n.
\end{equation}
Singular covariance is allowed.
Apply \eqref{s:smallrect} to $(h_f(Z_i))_{f\in\cD}$ after dividing each coordinate by its standard deviation.
Since $\|h_f\|_{P,2}\ge1/2$, we can use $B_0=4u$ and $\E\|Z\|_\infty\lesssim a$.
Positive diagonal scaling preserves rectangles, so for $L^o=\max_{f\in\cD}G_{h_f}$ we get $\dk(L,L^o)\lesssim a\eta$.

\step{Step 2. Intervals with random radii.}
For either half and all deterministic offsets $b_f$ and radii $l\ge0$, we have
\[
 \sup_x\PP\bigg(\bigg|\max_{f\in\cD}(L_{jf}+b_f)-x\bigg|
                                  \le l\bigg)\lesssim a(l+\eta).
\]
Indeed, after scaling by $\sqrt{n/|I_j|}$ the same rectangle bound \eqref{s:smallrect} applies with $|I_j|\ge n/3$ rows.
Since the offsets translate the rectangle, the bound is uniform in $(b_f)$.
Lemma~\ref{s:gpaths} bounds the corresponding Gaussian interval probability by $Cal$.
The use of closed intervals follows by taking limits at the lower endpoint.
Conditioning on the observations in $I_j$ fixes both the offsets $L_{jf}$ and the radius $2D_j$.
The preceding bound applied to the other half gives
\[
 \PP\big(|L-x|\le2D_j\mid (Z_i)_{i\in I_j}\big)\lesssim a(D_j+\eta).
\]
Since $D_1+D_2\le2\max(D_1,D_2)$, taking expectations and summing over $j$ proves \eqref{eq:splitprob}.

\step{Step 3. Passing from the net to $M$.}
Represent $G$ as the sum of two independent isonormal processes $(G_{jf})_f$, $j=1,2$, scaled by $\sqrt{|I_j|/n}$.
Step~2 applies to $L^o$ with $\eta$ omitted since only the Gaussian interval bound is needed.
Here each $D_j$ must be measurable with respect to the $j$th Gaussian process.
Take $D_j=\sup_f|G_{jf}-G_{j,h_{\pi f}}|$.
By \eqref{s:netiso}, $\E D_j\lesssim\eta$.
Since $|M-L^o|\le D_1+D_2$, we obtain
\[
 \dk(L,M)\le\dk(L,L^o)+\sup_x\PP(|L^o-x|\le D_1+D_2)
 \lesssim a\eta.
\]
\end{proof}

\subsection{Conditional approximation on the grid}\label{sec:envmult}

\phantomsection\label{pf:envmult}
\begin{proof}[Proof of Lemma~\ref{lem:envmult}]
We first approximate the conditional distribution of the Gaussian multiplier maximum for the truncated functions on a net of the grid.
We introduce Rademacher multipliers to apply \eqref{s:smallrect} first unconditionally and then conditionally on the sample.

Take an $n^{-2}$-net of $\cF_g$ in $e_P$ with points in $\cF_g$ and log cardinality $O(K)$.
Use the entire grid when $K=\log(e|\cF|)$.
By \eqref{eq:grid} and the increment bound in \eqref{s:netiso}, the Gaussian maximum on this net differs from $M$ by $o_P(1/a)$.
In Steps~1 and~2, maxima indexed by $f$ are over this net unless otherwise stated.
Write
\[
 \Xi_f=n^{-1/2}\sum_i \xi_i f^o(Z_i),\qquad
 L_e=\max_f n^{-1/2}\sum_i e_i f^o(Z_i),
\]
where the $e_i$ are independent Rademacher variables, independent of the data.
The covariance of the sums in $L_e$ at $f,g$ is $P(f^og^o)$ unconditionally and $P_n(f^og^o)$ conditionally on the data.
The latter is precisely the conditional covariance of $\Xi_f$ and $\Xi_g$.
Let $H_e$ be the conditional cdf of $L_e$ given the data.
Our two comparisons are
\begin{equation}\label{s:signcdf}
 \|H_e-F_M\|_\infty=o_P(1),\qquad
 \sup_t|\PP_\xi(\max_f\Xi_f\le t)-H_e(t)|=o_P(1).
\end{equation}
\step{Step 1. The conditional cdf of the Rademacher maximum.}
By \eqref{s:mesh}, it suffices to show that $\sup_t\E[(H_e(t)-F_M(t))^2]=o(1)$.
Let $(e_i')$ be an independent copy of $(e_i)$, independent of the observations, and form $L_{e'}$ using the same sample.
By conditional independence,
\[
 \E H_e(t)=\PP(L_e\le t),\qquad
 \E[H_e(t)^2]=\PP(L_e\le t,L_{e'}\le t).
\]
Apply \eqref{s:smallrect} first to $X_i=(e_i f^o(Z_i))_f$ and then to $(X_i,X_i')$, where $X_i'=(e'_i f^o(Z_i))_f$.
Each block is centered with covariance $(P[f^og^o])_{f,g}$ and the cross covariance vanishes.
Thus the Gaussian blocks are independent copies of $(G_{f^o})_f$.
Write $F^o$ for the cdf of $\max_fG_{f^o}$.
By \eqref{s:netiso} and the bounds following it, the minimum standard deviation is at least $1/2$ and the expected maximum absolute value across both blocks is $O(a)$.
After standardizing, \eqref{s:smallrect} with $B_0=2u$ gives
\[
 \sup_t|\E H_e(t)-F^o(t)|+
 \sup_t|\E[H_e(t)^2]-F^o(t)^2|\lesssim auK/\sqrt n=o(1).
\]
Moreover, $\|F^o-F_M\|_\infty=o(1)$ by \eqref{s:netiso} on the grid, \eqref{eq:grid} and \eqref{eq:ac}.
Expanding the square now gives the desired second moment bound and hence the first assertion of \eqref{s:signcdf}.

\step{Step 2. From Rademacher to Gaussian multipliers.}
Given the data, the Gaussian counterpart of the vector of sign sums is $\Xi$.
To apply \eqref{s:smallrect} conditionally, we first bound $\E_\xi\max_f|\Xi_f|$.
For this purpose only, include both signs of each truncated function.
For any difference $h$ of signed truncated functions, $Ph^4\le4u^2Ph^2$.
Bernstein's inequality and a union bound over pairs give $\Delta=\max_h(P_nh^2-2Ph^2)_+=O_P(u^2K/n)$, using $Cu\sqrt{Ph^2 K/n}\le Ph^2+ C'u^2K/n$.
For such a difference $h$, the conditional variance of the corresponding increment of $\Xi$ is $P_nh^2\le2Ph^2+\Delta$.
The increment variances of $\sqrt2 G_{f^o}$ with independent $N(0,\Delta/2)$ noise added at each signed index are at least as large.
The Sudakov--Fernique inequality \citep[Theorem~7.2.11]{rvhdp} therefore gives
\[
 \E_\xi\max_f|\Xi_f|\lesssim a+\sqrt{\Delta K}=O_P(a),
\]
since $\sqrt{\Delta K}=O_P(\eta)$.

For each $f$, put $d_f^2=P_n[(f^o)^2]$.
By \eqref{eq:smallvar}, $\min_f d_f>1/2$ with probability tending to one.
On this event, apply \eqref{s:smallrect} conditionally to the independent centered rows $(e_i f^o(Z_i)/d_f)_f$.
Each normalized sum has conditional variance one.
We may take $B_0=2u$ and use $\E_\xi\max_f|\Xi_f/d_f|=O_P(a)$.
Thus the second distance in \eqref{s:signcdf} is $O_P(auK/\sqrt n)=o_P(1)$.

\step{Step 3. Passing to the grid.}
We show that extending the maximum of $\Xi$ to the grid changes it by $o_P(1/a)$ in conditional mean.
If the net is the entire grid, there are no increments to control.
Otherwise $K=v\log(Anb)$ and we use Dudley's bound \citep[Theorem~8.1.3]{rvhdp} conditionally on the sample with the covering numbers of the third row in the proof of Lemma~\ref{lem:envmom}.
Specifically, set $d_n=r+u\sqrt{K/n}$.
On the event that the class of increments has $e_{P_n}$-diameter at most $C_1d_n$, we have
\[
 \E_\xi\sup_{\substack{f,g\in\cF_g\\ e_P(f,g)<r}}|\Xi_f-\Xi_g|
 \lesssim \int_0^{C_1d_n}\sqrt{v\log(CAu/x)}\cd x
 \lesssim_{C_1} d_n\sqrt K=o(1/a).
\]
Indeed, substitute $x=C_1d_n y$ in the integral and use $\int_0^1\sqrt{\log(1/y)}\cd y<\infty$.
Since $d_n\ge r$ and $u\le\sqrt n$, the logarithm at the upper endpoint is $O_{C_1}(\log(Anb))$.
By Lemma~\ref{lem:envmom}, Markov's inequality and the triangle inequality, the probability of this event can be made arbitrarily close to one by choosing $C_1$ large.
Thus the desired increment bound holds and $\E_\xi\max_{\cF_g}|\Xi_f|=O_P(a)$ by Step~2.

\step{Step 4. Centering and Studentization.}
To restore the discarded observations and center the numerator, put $\Xi_f'=n^{-1/2}\sum_i\xi_i\{f(Z_i)-P_nf\}$.
By the triangle inequality,
\[
 \E_\xi\max_{f\in\cF_g}|\Xi_f'-\Xi_f|
 \le\sqrt n\,P_n[F_0\one_{\{F_0>u\}}]+\sup_f|P_nf|=o_P(1/a).
\]
Indeed, the first term has expectation at most $\eta$ by \eqref{s:tailenvelope}, and the second is $O_P(\sqrt{K/n})$.
On the event $\inf_fV_f\ge1/2$, the multiplier maximum $\wh M_1$ is the maximum of $\Xi_f'/\sqrt{(1-1/n)V_f}$ on the grid.
By \eqref{eq:smallvar} and $\E_\xi\max_{\cF_g}|\Xi_f'|=O_P(a)$,
\[
 \E_\xi\left|\wh M_1-\max_{\cF_g}\Xi_f'\right|
 \lesssim\big(n^{-1}+\sup_f|V_f-1|\big)\E_\xi\max_{\cF_g}|\Xi_f'|
 =o_P(1/a).
\]
By Steps~3 and~4 and Markov's inequality, for fixed $\delta>0$ the conditional probability that $\wh M_1$ differs from the net maximum of $\Xi$ by more than $\delta/a$ is $o_P(1)$.
Bracketing at $t\pm\delta/a$, using \eqref{s:signcdf} and \eqref{eq:ac}, and letting $\delta\downarrow0$ gives $\sup_t|\PP_\xi(\wh M_1\le t)-F_M(t)|=o_P(1)$.
\end{proof}

\section{Bounds under the Mixed Moment Conditions}\label{s:matching}

We prove the bounds involving $r_{2n}$ in Theorem~\ref{m:finite} and Lemma~\ref{s:reference}.
Replacing the observations by independent copies of $G$ gives the desired approximation for $M_S$ (Lemma~\ref{lem:rowcomparison}).
For $M_T$ we must also account for the sample variances on the Gaussian sample (Lemma~\ref{lem:gausslinear}).

\subsection{The statistic and the multiplier distribution}\label{s:adjustreplace}\label{s:mapply}

Assume Condition~\ref{m:entropy} and the local bounds in Section~\ref{m:limits}.
We first express the sample statistics and the multiplier maxima in a common form.
For a column $x=(f(Z_i))_{i=1}^n$, a unit vector $w$ and a nonzero orthogonal projection $\Pi$ with $\Pi w=0$, put
\begin{equation}\label{s:mrow}
 \mathcal R(x)=\frac{w^\T x}{\psi(D_x)},\qquad
 D_x=\|\Pi x\|/\sqrt N,\qquad N=\tr\Pi .
\end{equation}
For the sample statistics take $w=w_0=\one/\sqrt n$ and $\Pi=P_0=I_n-w_0w_0^\T$, so that $w^\T x=S_f$ and $D_x^2=V_f$.
The choices $\psi(y)=1$, $\psi(y)=y$ and $\psi(y)=(1+y^2)/2$ give the scores defining $M_S$, $M_T$ and $M_L$ in Supplement~\ref{s:smallproof}, respectively.
For a centered unit multiplier direction $w$, take $\Pi=P_0-ww^\T$ and $\psi(y)=y$.
Then the maximum over $\cF_g$ is $Y_b$ since $D_x^2=(\|P_0x\|^2-(w^\T x)^2)/(n-2)$ in \eqref{m:sphere}.
Set this maximum to zero if any projected grid column vanishes.

To compare the first two moments of the conditional cdf in \eqref{eq:ranks}, we need one or two multiplier draws on the same sample.
We fix the directions and let $\mathcal W$ consist of $w_0$ and up to two centered unit directions.
For a sufficiently large fixed $C_1$ consider
\begin{equation}\label{s:directions}
 \omega_i=1+\sqrt n\max_{w\in\mathcal W}|w_i|,\qquad
 \max_i\omega_i\le C_1\sqrt{\log(en)},\qquad
 \sum_i\omega_i^6\le C_1 n .
\end{equation}
Let $\mathfrak W$ be the set of choices of $\mathcal W$ satisfying \eqref{s:directions}.
For Gaussian multipliers, $\PP(\mathcal W\in\mathfrak W)\to1$ by the normal tail bound and the law of large numbers for the centered second and sixth sample moments.

\begin{lemma}[Comparison with Gaussian observations]\label{lem:rowcomparison}\prooflink{s:rowproof}
Let $V$ denote $M_S$, $M_T$, $M_L$ or a vector of one or two multiplier maxima above.
For the multiplier maxima assume $\E\max_{\cF_g}G_f\ge\E M-1$.
Let $V^G$ be the corresponding statistic on the Gaussian sample with the same directions.
Writing $\PP$ for probability over the rows and interpreting inequalities componentwise, we have
\begin{equation}\label{s:rectjoint}
 \sup_{\mathcal W\in\mathfrak W}
 \sup_x\left|\PP(V\le x)-\PP(V^G\le x)\right|\lesssim r_{2n}.
\end{equation}
Moreover, if $r_{2n}\to0$, then $\inf_f V_f\ge1-o_P(1)$.
\end{lemma}

\begin{lemma}[Studentization on the Gaussian sample]\label{lem:gausslinear}\prooflink{pf:gausslinear}
For the Gaussian counterparts of $M_T$ and $M_L$, we have
\[
 \dk(M_T^G,M^\dagger)+\dk(M_L^G,M^\dagger)\lesssim a/(n-1)^{1/3}.
 \qedhere
\]
\end{lemma}

\begin{proof}[Proof of the bounds by $r_{2n}$ in Theorem~\ref{m:finite}]
By Lemma~\ref{lem:rowcomparison}, it suffices to approximate the statistics on the Gaussian sample.
Since $M_S^G$ has the law of $M$, we have $\dk(M_S,M)\lesssim r_{2n}$.
For either $V=M_T$ or $V=M_L$, Lemma~\ref{lem:gausslinear} gives $\dk(V^G,M^\dagger)\lesssim a/(n-1)^{1/3}\lesssim r_{2n}$, so $\dk(M_T,M^\dagger)+\dk(M_L,M^\dagger)\lesssim r_{2n}$.
In particular, $M_T$ and $M_L$ have the same approximating distribution.
Combining this fact with Supplement~\ref{s:smallproof} gives
\[
 \sup_{t\in\R}\left|\PP(M_T\le t)-\PP\{\sup_f L_{t,f}\le t\}\right|
 =\dk(M_T,M_L)\lesssim 1\wedge r_{1n}\wedge r_{2n},
\]
as asserted after \eqref{m:decomposition}.
\end{proof}

\begin{proof}[Proof of \eqref{eq:good} and \eqref{eq:ranks} when $r_{2n}\to0$]
Lemma~\ref{lem:coef} and the preceding bounds give \eqref{eq:bench}.
For \eqref{eq:good} use the variance assertion of Lemma~\ref{lem:rowcomparison} and apply the bound for $M_S$ to $\cF$ and $-\cF$, which have the same rates.

It remains to prove \eqref{eq:ranks} under \eqref{m:grid}.
Let $D(x)=\PP_\xi(Y_1\le x)$ and denote its Gaussian sample counterpart by $D_G(x)$.
By \eqref{s:mesh}, it suffices to show $\sup_x\E\{D(x)-F(x)\}^2=o(1)$.
For $j=1,2$, conditional independence given the sample gives $\E[D(x)^j]=\PP(Y_1\le x,\ldots,Y_j\le x)$ and likewise on the Gaussian sample.
By \eqref{eq:grid} we have $\E\max_{\cF_g}G_f\ge\E M-1$ eventually.
Conditioning instead on the $j$ directions and integrating \eqref{s:rectjoint} yields
\[
 \sup_x|\E[D(x)^j]-\E[D_G(x)^j]|
 \le Cr_{2n}+\PP(\mathcal W\notin\mathfrak W)=o(1).
\]
By Supplement~\ref{s:proofreference} and boundedness, $\sup_x|\E[D_G(x)^j]-F(x)^j|=o(1)$.
Expanding the square now gives the required bound.
\end{proof}

\subsection{Comparison with the Gaussian sample}\label{s:comparison}

To prove Lemma~\ref{lem:rowcomparison}, we use smooth upper and lower bounds based on finitely many columns.
We replace the observations one at a time in these functions.
We can then remove the smoothing on the Gaussian sample, where we have bounds on interval probabilities.

We retain the assumptions of Lemma~\ref{lem:rowcomparison}, including $\E\max_{\cF_g}G_f\ge\E M-1$ for multiplier maxima, and fix $\mathcal W\in\mathfrak W$.
All constants are uniform in this choice.

\emph{Choice of the smoothing parameter.}
Write $L=1+\log D+u\log n$ and $H=aL$.
We choose $b$ so that $aL/b$ is of order $r_{2n}$ and the sum $Q(b)$ of the moment bounds in the replacement argument is small.
By \eqref{m:ratetwo}, we can take
\[
 b=c_0H/r_{2n},\qquad
 Q(b)=b^6/n^2+\sum_{j=3}^5 n^{1-j/2}b^j\Delta_j
 \le c_0^6+\sum_{j=3}^5 c_0^j,
\]
where $0<c_0\le1$ will be chosen sufficiently small.
Since the local envelopes bound the $\Delta_j$, $c c_0 n^{1/6}\le b\le n^{1/3}$.
In the next three lemmas take $b\ge C_*aL$ for a large fixed $C_*$ and $n$ sufficiently large.
Only the lower bound on $n$ may depend on $c_0$.
Outside this range \eqref{s:rectjoint} is trivial for fixed $c_0$, since $aL/b=r_{2n}/c_0$ and $r_{2n}\ge n^{-1/3}$.

\emph{Choice of representatives.}
We need bounds on both the total number of representatives and the number near any one of them.
Use the countable subclass in Supplement~\ref{sec:transfer} for $M_S,M_T,M_L$ and the grid for multiplier maxima.
Put $\eta=n^{-160}$, $\delta_0=\min(\delta,1)$ and partition the index set by nearest centers in a maximal $\delta_0/4$-separated set in $e_P$, breaking ties deterministically.
The logarithm of the number of centers is $O(a^2)$ by Sudakov's minoration \citep[Theorem~7.4.1]{rvhdp}.
Within each cell form parts of $e_P$-diameter at most $\eta$, choosing one $f_j$ per nonempty part.
By \eqref{m:local} and the packing argument in Lemma~\ref{s:gpaths} for $P$, at most $D(C/\eta)^u$ parts per cell suffice, since the local envelopes have bounded second moments.
If $d$ is the total number of representatives, then
\begin{equation}\label{s:localcount}
 \log(ed)\lesssim a^2+L,\qquad
 \max_j\#\{k:e_P(f_j,f_k)<\delta_0/4\}\le e^{CL}.
\end{equation}
Indeed, the centers for these $k$ lie within $\delta_0/2$ of $f_j$, so \eqref{m:local} at radius $\delta_0/10$ bounds their number by $D(C/\delta_0)^u$.

\emph{Smooth bounds for the maximum.}
To control changes in a score when replacing one observation, clip $x_{ij}=f_j(Z_i)$ to $[-T_0,T_0]$, where $T_0=n^{1/12}$, and denote the result by $x'_{ij}$.
For each of the $d$ scores \eqref{s:mrow} of the clipped columns, adjoin one copy of $m_0=-l_0$, where $l_0=C_2\sqrt{\log(en)}$ and $C_2$ is sufficiently large.
The cutoff $m_0$ limits the effect of a change in the denominator of a negative score.
Set undefined scores to zero.
For the resulting list $y$ use $A_\lambda(y)=\lambda^{-1}\log\sum_j e^{\lambda y_j}$ as in \citet[Section~2, (8)]{cck2013}.
Since $\sum_j e^{2by_j}\le e^{b\max_j y_j}\sum_j e^{by_j}$,
\begin{equation}\label{s:twolog}
 U^-:=2A_{2b}(y)-A_b(y)\le \max_j y_j\le A_b(y)=:U^+.
\end{equation}
For two maxima use one such list per direction and interpret inequalities componentwise.
Write $U_G^\pm$ for the same bounds on the Gaussian sample without clipping.

We first relate $V$ to $U^\pm$ and $V^G$ to $U_G^\pm$, then compare $U^\pm$ with $U_G^\pm$.
We prove the next three lemmas in Supplement~\ref{s:comparisonproofs}.

\begin{lemma}[Finite approximation]\label{lem:finitebracket}\prooflink{s:finitebracketproof}
Except with probability $O(n^{-12})$, the original statistic satisfies
\begin{equation}\label{eq:finbracket}
 U^--CL/b\le V\vee m_0\le U^++CL/b .
\end{equation}
For the full class, $\inf_f V_f\ge1-o_P(1)$ if $r_{2n}\to0$.
\end{lemma}

\begin{lemma}[Smoothing on the Gaussian sample]\label{lem:gausscross}\prooflink{s:gausscrossproof}
For each component, either sign and any fixed $C>0$,
\begin{equation}\label{s:smoothcross}
 \sup_x\PP\{\one_{\{U_G^\pm\le x\}}\ne\one_{\{V^G\le x\}}\}
 + K_{U_G^\pm}(CL/b)+K_{V^G}(CL/b)\lesssim aL/b .
\end{equation}
Also $\PP(V^G\le m_0)=O(n^{-12})$ for each component.
\end{lemma}

\begin{lemma}[Replacement of rows]\label{lem:swaprows}\prooflink{s:swaprowsproof}
Fix either sign.
Compute $U_k$ using $k$ Gaussian rows followed by $n-k$ clipped original rows, so $U_0=U^\pm$ and $U_n=U_G^\pm$.
Including the marginal cdfs in the supremum, we have
\begin{equation}\label{eq:rowgoal}
 \rho:=\max_{0\le k\le n}\sup_x|\PP(U_k\le x)-\PP(U_n\le x)|
 \le C aL/b+C Q(b)(\rho+aL/b)+C n^{-2}.
\end{equation}
Consequently $\rho\lesssim aL/b$ for sufficiently small $c_0$.
\end{lemma}

\phantomsection\label{s:rowproof}
\begin{proof}[Proof of Lemma~\ref{lem:rowcomparison}]
We first prove \eqref{s:rectjoint} with $V$ replaced by $V'=V\vee m_0$.
By Lemma~\ref{lem:finitebracket}, with $d_0=CL/b$,
\[
 \PP(U^+\le x-d_0\one)-Cn^{-12}
 \le\PP(V'\le x)
 \le\PP(U^-\le x+d_0\one)+Cn^{-12}.
\]
By Lemma~\ref{lem:swaprows}, replacing $U^\pm$ by $U_G^\pm$ costs $O(aL/b)$ for either sign.
Shifting each threshold back by $d_0$ and replacing the smooth bounds by $V^G$ also costs $O(aL/b)$ by Lemma~\ref{lem:gausscross} and a union bound over the components.

To remove the cutoff, apply the marginal comparison at $m_0$.
The last assertion of Lemma~\ref{lem:gausscross} gives $\PP(V_\alpha\le m_0)=\PP(V'_\alpha\le m_0)\lesssim aL/b$ for each component.
This proves \eqref{s:rectjoint} since $aL/b=r_{2n}/c_0$.
Lemma~\ref{lem:finitebracket} applied to the full class gives the variance assertion.
\end{proof}

\subsection{Proofs of the comparison bounds}\label{s:comparisonproofs}

For the next three proofs put $J=1+\log(nd)$ and $t=l_0/\sqrt n$, so $\max_{w,i}|w_i|\le t$ by \eqref{s:directions} if $C_2\ge C_1$.
Let $E_j$ be the local envelope at the center of the cell containing $f_j$.
Since $\E e^{c E_j}\le2$ for fixed $c>0$, H\"older's inequality shows that clipping at $T_0$ costs at most $\eta$ in $L^2(P)$ and $O(n^{-200})$ in each mixed moment through order five.

\phantomsection\label{s:finitebracketproof}
\begin{proof}[Proof of Lemma~\ref{lem:finitebracket}]
Consider one component.
For the upper bound in \eqref{eq:finbracket} we must control every column in each part, whereas for the lower bound we need only the representatives.
We control both errors by weighting the columns according to their contribution to the smooth maximum.

\step{Step 1. Counting large errors within a part.}
Set $\epsilon_0=n^{-8}$.
Given $I\subseteq\{1,\ldots,n\}$ of size $k\ge1$, let $\mathcal E_{j,I}$ be the event that some $f$ in part $j$ satisfies $|f(Z_i)-x'_{ij}|>\epsilon_0$ for all $i\in I$.
We claim
\begin{equation}\label{eq:pattern}
 \PP(\mathcal E_{j,I})\le e^{CL}n^{-80k}.
\end{equation}
To use the local covering bound, we embed these $k$ rows in a sample of $N_0=\lceil n^{100}\rceil$ independent rows with empirical measure $Q$.
On $\mathcal E_{j,I}$ choose the first such $f$ in an enumeration, using only the prescribed rows.
Its error in $L^2(P)$ is at most $2\eta$.
Conditionally, the probability that all remaining errors are at most $\epsilon_0/4$ in absolute value is at least $1-64N_0\eta^2/\epsilon_0^2\ge1/2$.
Call a $k$-subset of the enlarged sample a pattern if a single function in part $j$ has errors exceeding $\epsilon_0$ in absolute value on that subset and at most $\epsilon_0/4$ elsewhere.
Functions realizing distinct patterns are separated by $\epsilon_0/(2\sqrt{N_0})$ in $e_Q$.
By exchangeability and \eqref{m:local},
\[
 \tfrac12\binom{N_0}{k}\PP(\mathcal E_{j,I})
 \le \E[\#\text{ patterns}]
 \le D\,\E\big(1+C\|E_j\|_{Q,2}\sqrt{N_0}/\epsilon_0\big)^u
 \le e^{CL}.
\]
The last bound follows by Jensen's inequality for $u\le2$ and by $\E\|E_j\|_{Q,2}^u\le PE_j^u\le(Cu)^u$ for $2<u\le L\le n^{1/3}$.
Since $\binom{N_0}{k}\ge(N_0/k)^k$ and $k\le n$, this proves \eqref{eq:pattern}.
Thus for $S=\lceil C_3(a^2+L+\log n)\rceil$ and $C_3$ large,
\[
 \PP\big(\mathcal E_{j,I}\text{ for some } j,\,|I|>S\big)
 \le d e^{CL}\sum_{k>S}n^{-79k}=O(n^{-12}).
\]
We will also need to control the size of the errors on these rows.
Put $P_{j,I}=t\sum_{i\in I}E_j(Z_i)$.
For any fixed $C'>0$, Cauchy--Schwarz and independence across rows give
\begin{equation}\label{eq:weightedpattern}
 \E[\one_{\mathcal E_{j,I}}e^{C'bP_{j,I}}]
 \le \PP(\mathcal E_{j,I})^{1/2}(\E e^{2C'btE_j})^{k/2}
 \le e^{CL} n^{-35k},
\end{equation}
since $bt=o(1)$.

\step{Step 2. Bounding a score by that of its representative.}
We first control the numerators and denominators of the clipped representatives.
By \eqref{s:localcount}, $J+S\lesssim b^2$.
Except with probability $O(n^{-12})$,
\[
 \max_{j,w}|w^\T x'_j|\lesssim\sqrt J+tT_0 J\lesssim b,\qquad
 \max_j\big|n^{-1}\|x'_j\|^2-1\big|
 \lesssim\sqrt{J/n}+T_0^2J/n=o(1).
\]
Indeed, Bernstein's inequality uses variance sums bounded by $C$ and $Cn$ and summand bounds $CtT_0$ and $CT_0^2$, respectively, before division by $n$ in the second bound.
The displayed estimates follow from the clipping bounds, a union bound and $btT_0=o(1)$.
Since each $\Pi$ removes at most two orthogonal directions, $D_{x'_j}^2=1+o(1)$ uniformly.
Let $\mathcal G$ be the intersection of this concentration event with the event that no $\mathcal E_{j,I}$ occurs for $|I|>S$.

For a column $z$ in part $j$, put $v=z-x'_j$, $I=\{i:|v_i|>\epsilon_0\}$ and $T_v=n\epsilon_0+\sum_{i\in I}|v_i|$.
On $\mathcal G$ we claim
\begin{equation}\label{eq:brupper}
 \mathcal R(z)\le m+C(nt\epsilon_0+P_{j,I}),\qquad
 m=\max(\mathcal R(x'_j),m_0).
\end{equation}
Since $|v_i|\le2E_j(Z_i)$, $|w^\T v|\le tT_v\le nt\epsilon_0+2P_{j,I}$, which suffices for the linear score.

For a ratio we first show that the perturbation cannot decrease the denominator substantially.
Write $D'=D_{x'_j}$.
Each removed projection of $v$ is bounded by $t\sqrt S\|v\|+\sqrt n\epsilon_0$ and $\|\Pi x'_j\|_\infty\le T_0+Cbt$.
Since $t^2 S+T_0^2 S/n=o(1)$,
\[
 \begin{aligned}
 D_z^2-(D')^2
 &=N^{-1}\big(\|\Pi v\|^2+2v^\T\Pi x'_j\big)\\
 &\ge c\|v\|^2/n-CT_0 T_v/n
 \ge -C(T_0\epsilon_0+T_0^2 S/n).
 \end{aligned}
\]
In the last step use $T_v\le n\epsilon_0+\sqrt S\|v\|$.
This proves the assertion on $\inf_f V_f$ with $\Pi=P_0$ on the full class, and rules out a zero projected grid column on $\mathcal G$.

To finish the proof of \eqref{eq:brupper}, use $w^\T x'_j\le m\psi(D')$ to obtain $\mathcal R(z)-m \le \{tT_v+m(\psi(D')-\psi(D_z))\}/\psi(D_z)$.
For $m\ge0$ use $m\lesssim b$, $(\psi(D')-\psi(D_z))_+\lesssim T_0T_v/n$ and $bT_0/n=o(t)$.
For $m<0$ use $|m|\le l_0$ and
\[
 \frac{(\psi(D_z)-\psi(D'))_+}{\psi(D_z)}
 \lesssim |D_z-D'|\le \|v\|/\sqrt N\le T_v/\sqrt N ,
\]
valid for either ratio since $D_z\ge1/2$ and $D'\le2$.
This proves \eqref{eq:brupper}.

\step{Step 3. Controlling the weights of the affected columns.}
For $\lambda=b,2b$ let $\pi_j(\lambda)=(e^{\lambda\mathcal R(x'_j)}+e^{\lambda m_0})e^{-\lambda A_\lambda(y)}$.
This weight includes the constant paired with the $j$th score.
To separate the weight from the errors on rows in $I$, set these rows to zero in all columns and denote the resulting weight by $\pi_j^{(-I)}(\lambda)$.
On $\mathcal G$ for $k=|I|\le S$, each numerator projection changes by at most $ktT_0=o(b)$.
The squared length divided by $N$ changes by $O(kT_0^2/n)$, and the removed squared projections divided by $N$ by $O(bktT_0/n)$.
Both bounds are $o(1)$ and multiplying by $b$ gives $O(ktT_0)$.
Each score therefore changes by $O(ktT_0)$, so $\pi_j(\lambda)\le e^{CbktT_0}\pi_j^{(-I)}(\lambda)\le e^k\pi_j^{(-I)}(\lambda)$.
For nonnegative $Z_{j,I}$ depending only on the deleted rows, independence gives
\begin{equation}\label{eq:deleteexp}
 \E\left[\one_{\mathcal G}\sum_j\pi_j(\lambda)Z_{j,I}\right]
 \le e^k\sum_j\E[\pi_j^{(-I)}(\lambda)]\,\E Z_{j,I}
 \le e^k\sup_j \E Z_{j,I}.
\end{equation}

\step{Step 4. The lower bound in \eqref{eq:finbracket}.}
We discard the scores of representatives affected by clipping.
Apply \eqref{eq:deleteexp} with $\lambda=2b$, $I=\{i\}$ and $Z_{j,I}=\one_{\{|x_{ij}|>T_0\}}$.
Summing over $i$ gives a bound $Cne^{-cT_0}$ for the expected total weight on $\mathcal G$ of pairs affected by clipping.
By Markov's inequality this weight is at most $n^{-2}$ except with probability $O(n^{-12})$.
Remove the nonconstant entries of these pairs.
Then $2A_{2b}(y)$ decreases by at most $-b^{-1}\log(1-n^{-2})$, $A_b(y)$ cannot increase and the remaining maximum is at most $\max(V,m_0)$.
Applying \eqref{s:twolog} to the reduced list gives the lower bound in \eqref{eq:finbracket}.

\step{Step 5. The upper bound in \eqref{eq:finbracket}.}
By \eqref{eq:brupper} we need only consider columns for which $bP_{j,I}$ is large.
Take $L'=C_4L$ with $C_4$ large and, with $C$ from \eqref{eq:brupper}, put $Z_{j,I}=e^{CbP_{j,I}}\one_{\mathcal E_{j,I}}\one_{\{bP_{j,I}>L'\}}$.
By \eqref{eq:deleteexp} with $\lambda=b$ and \eqref{eq:weightedpattern} with $C'=C+1$,
\[
 \E\left[\one_{\mathcal G}\sum_{1\le |I|\le S}\sum_j\pi_j(b)Z_{j,I}\right]
 \le \sum_{k\ge1}n^ke^k e^{C_7L-L'} n^{-35k}\le n^{-30}.
\]
Here $C_7$ is independent of $C_4$, so we may take $C_4>C_7$.
Thus, by Markov's inequality, outside an event of probability $O(n^{-12})$ we have $\mathcal G$ and $\pi_j(b)Z_{j,I}\le1$ for all the indicated pairs $(j,I)$.
If $bP_{j,I}>L'$ for the set $I$ of errors of a column $z$, then $e^{b(m-U^++CP_{j,I})}\le\pi_j(b)Z_{j,I}\le1$.
Otherwise use $m\le U^+$.
In both cases \eqref{eq:brupper} gives $\mathcal R(z)\le U^++C(nt\epsilon_0+L'/b)$.
A union bound over the components proves \eqref{eq:finbracket}.
\end{proof}

\phantomsection\label{s:gausscrossproof}
\begin{proof}[Proof of Lemma~\ref{lem:gausscross}]
We first compare the smooth bounds with the maximum over the representatives, then pass to the entire index set.
To replace $\log d$ in the usual smoothing bound by $L$, we count the scores near the maximum when the maximum itself lies near a given threshold.

\step{Step 1. Conditioning on the denominators.}
Work with one component.
For a ratio condition on all projected lengths of the representatives for this component.
By the chi-square tail bound and \eqref{s:localcount}, their normalized values lie within any fixed small tolerance of one except with probability $O(n^{-12})$.
The numerator vector is independent of these lengths since $\Pi w=0$ and the rows are Gaussian.
For the linear scores no conditioning is needed.

Conditionally, write $X_j=g^\T v_j$ for the nonconstant scores, where $g$ is standard Gaussian, and put $V_0=\max_j X_j$.
Before division by $\psi(D_{x_j^G})$ the Gram matrix is $(R(f_j,f_k))_{jk}$.
Since $1-R(f_j,f_k)=e_P(f_j,f_k)^2/2$, taking the tolerance small enough gives, for some $c>0$ depending only on $\delta_0$,
\[
 \mathcal N_j=\{k:\min(\|v_j\|^2,\|v_k\|^2)-v_j^\T v_k<c\}
 \subseteq\{k:e_P(f_j,f_k)<\delta_0/4\},\qquad
 \max_j|\mathcal N_j|\le e^{CL}.
\]
Also $\E_g\max_j|X_j|\lesssim a$, so $K_{V_0}(l)\lesssim al$ conditionally by \eqref{eq:offset}.

\step{Step 2. Bounding the contribution of the constant scores.}
We need a lower bound on $V_0$ relative to $m_0$.
Let $\pi f$ denote the representative of $f$.
The construction of \eqref{s:localcount} at any radius $0<z\le1$ gives a log covering number bounded by $C(a^2+\log D+u\log(C/z))$.
By Dudley's bound for increments as in Lemma~\ref{s:gpaths},
\[
 \E\sup_f|G_f-G_{\pi f}|
 \lesssim \int_0^\eta\!\sqrt{a^2+\log D+u\log(C/z)}\,dz
 \lesssim\eta(a+\sqrt L).
\]
Hence $\E\max_j G_{f_j}\ge a-2-C\eta(a+\sqrt L)$ also on the grid.
Division by the denominators changes the expected maximum by at most $Ca$ times the length tolerance.
If $a\ge l_0$ we can thus ensure $\E_g V_0\ge 3a/4$.
By Gaussian concentration, for $R_0=C_5(a+\sqrt L+l_0)$ and $C_2,C_5$ sufficiently large, the event
\[
 E=\{\max_j |X_j|\le R_0,\ 
 V_0\ge a/2\ \text{if }a\ge l_0,\ 
 V_0\ge-l_0/2\ \text{otherwise}\}
\]
has conditional probability $1-O(n^{-12})$.
For the last lower bound use one coordinate.
On $E$ we have $d e^{b(m_0-V_0)}\le1$, since $V_0-m_0\gtrsim a+l_0$, $\log d\lesssim a^2+L$ and $b\ge C_*aL$.

\step{Step 3. Counting the scores near $V_0$.}
Let $I$ be an interval and $0<y\le2R_0$.
If $X_j$ is within $y$ of $V_0$, a translation in the direction $v_j$ makes a member of $\mathcal N_j$ attain the maximum.
Indeed, on $\{V_0-X_j\le y,V_0\in I\}\cap E$ translate $g$ to $g'=g+(2y/c)v_j$.
For $k\notin\mathcal N_j$,
\[
 (g')^\T(v_j-v_k)
 =X_j-X_k+(2y/c)(\|v_j\|^2-v_j^\T v_k)\ge y.
\]
Thus any maximizing index $k$ at $g'$ must satisfy $j\in\mathcal N_k$, giving at most $e^{CL}$ preimages counted over $j$.
The new maximum lies in $I+[-Cy,Cy]$ and the ratio of the old density to the new one is $\exp\{2y X_j/c+2y^2\|v_j\|^2/c^2\}\le e^{CyR_0}$.
Changing variables and using the interval bound gives
\[
 \sum_j\PP_g(V_0-X_j\le y,V_0\in I,E)
 \le e^{CL+CyR_0}Ca(|I|+y).
\]
For $y>2R_0$ the left side is unchanged from its value at $2R_0$.
Integrate against $be^{-by}$ and add the constant scores, whose total contribution to $\exp\{b(U_G^+-V_0)\}$ is at most one on $E$.
This gives
\[
 \E_g[\one_{\{V_0\in I\}\cap E}\exp\{b(U_G^+-V_0)\}]
 \le e^{CL}Ca(|I|+1/b),
\]
since $b\ge2CR_0$ by taking $C_*$ and $n$ large.

\step{Step 4. Comparing the threshold events.}
On $E$, the smooth maximum at $2b$ is at least $V_0$, so \eqref{s:twolog} gives $|U_G^\pm-V_0|\le U_G^+-V_0$.
Partition each side of a threshold $x$ into intervals of length $h_0=C_6L/b$.
The first interval on either side has probability at most $Cah_0$.
On interval $k+1$, $k\ge1$, the indicators for $U_G^\pm$ and $V_0$ can differ on $E$ only if $U_G^+-V_0\ge kh_0$.
By the last display and Markov's inequality this has probability at most $Cah_0\exp(CL-kbh_0)$ on that interval.
Summing over $k$ with $C_6$ large gives $O(aL/b)$.

We now remove the conditioning and pass from $V_0$ to $V^G$.
The increment estimate above and Markov's inequality on each of the $n$ Gaussian rows give $\sup_f\|x^G_f-x^G_{\pi f}\|\le n^{-9}$ except with probability $O(n^{-12})$.
On the stated length and score events the numerator changes by at most $n^{-9}$ and the denominator by $O(n^{-9}/\sqrt n)$, whence $|V^G-V_0|\lesssim n^{-9}$.
Thus $\PP(V^G\le m_0)=O(n^{-12})$.
The interval bound for $V_0$ now controls the cost of replacing $V_0$ by $V^G$ at any threshold.
For the interval probabilities in \eqref{s:smoothcross}, bound each by the corresponding probability for $V_0$ plus the probabilities of different decisions at its endpoints.
This proves \eqref{s:smoothcross}.
For two maxima it is important that we conditioned on the lengths for only one direction at a time.
\end{proof}

\phantomsection\label{s:swaprowsproof}
\begin{proof}[Proof of Lemma~\ref{lem:swaprows}]
We use the Lindeberg method with a fixed order of replacement \citep[see the discussion in][Section~2.3]{cckk2022}.
Let $g$ be a smooth nonincreasing function equal to one on $(-\infty,0]$ and zero on $[1,\infty)$.
It suffices to compare the expectations of $h_x(U_k)=\prod_\alpha g(b(U_{k,\alpha}-x_\alpha))$ and $h_x(U_n)$, where $\alpha$ indexes the components.
Indeed, $h_{x-\one/b}\le\one_{\{\cdot\le x\}}\le h_x$ and Lemma~\ref{lem:gausscross} controls the interval probabilities for $U_n$.
We expand in the row to be replaced, using the fact that the derivatives of $h_x$ vanish away from the thresholds.

\step{Step 1. Inserting a single row.}
To compare $U_{i-1}$ and $U_i$, let $x^0$ be their common array with row $i$ set to zero.
Write $D_{0j}=\|\Pi x^0_j\|/\sqrt N$.
Except with probability $O(n^{-12})$, for every column and each direction,
\begin{equation}\label{s:mbase}
 D_{0j}\in[1/2,2],\qquad
 |w^\T x^0_j|\lesssim b,\qquad
 |(\Pi x^0_j)_i|\lesssim\omega_i b/\sqrt n .
\end{equation}
Indeed, on the retained original rows use the two concentration bounds in the proof of Lemma~\ref{lem:finitebracket} with the squared sums centered at the number of such rows.
For the Gaussian rows use normal and chi-square tails, with errors $O(\sqrt J)$ and $O(\sqrt{nJ}+J)$ respectively for projections and squared sums.
The last inequality follows from $x^0_{ij}=0$ by subtracting the removed projections.

Denote the event in \eqref{s:mbase} by $\mathcal A_i$ and condition on retained rows in $\mathcal A_i$.
Let $y$ be the new row, independent of the retained rows, with either the original or the Gaussian law.
For the Taylor expansion we clip both types of rows at $\pm T_0$.
Write $y^0$ for the clipped row and insert $\theta y^0$ for $0\le\theta\le1$.
With $r=b/\sqrt n$, each exponent $s_j(\theta)=\lambda\mathcal R(x^0_j+\theta y^0_j e_i)$, $\lambda=b,2b$, satisfies
\begin{equation}\label{s:mexponent}
 |s_j^{(k)}(\theta)|\lesssim_k (r\omega_i)^k |y^0_j|^k,\qquad 1\le k\le6.
\end{equation}
This is immediate for linear and constant scores.
For the ratios set
\[
 v=\frac{\theta y^0_j}{\sqrt N D_{0j}},\qquad
 E=\frac{(\Pi x^0_j)_i}{\sqrt N D_{0j}},\qquad
 p(v)=2Ev+\Pi_{ii}v^2 .
\]
The new squared length divided by $N$ is $D_{0j}^2(1+p(v))$, so the score is $(A+Bv)q(v)$, where
\[
 A=\frac{w^\T x^0_j}{\psi(D_{0j})},\qquad
 B=\frac{\sqrt N D_{0j} w_i}{\psi(D_{0j})},\qquad
 q(v)=(1+p(v))^{-1/2}
 \ \text{or}\ 
 \left(1+\frac{D_{0j}^2p(v)}{1+D_{0j}^2}\right)^{-1}.
\]
Here $|A|\lesssim b$, $|B|\lesssim\omega_i$, $|E|\lesssim\omega_i b/n$ and $\Pi_{ii}=1-O(\omega_i^2/n)$.
Thus $1+p(v)\gtrsim1+v^2$ for every real $v$.
On $|v|\le1$ the derivatives of $q$ through order six are bounded and $|q'(v)|\lesssim |E|+|v|$.
Along the clipped path $b|v|\lesssim r T_0=o(1)$ and $b|E|\lesssim b^2\omega_i/n$.
The first derivative of the score in $v$ is therefore $O(\omega_i)$, and its derivatives of orders two to six are $O(b+\omega_i)$.
Multiplying by $\lambda$ and $(dv/d\theta)^k$ gives \eqref{s:mexponent}.

\step{Step 2. Bounding the derivatives of the smooth maximum.}
For $T(\theta)=\sum_j e^{s_j(\theta)}$ including the constants, write $\pi_j=e^{s_j}/T$.
Since
\[
 (\log T)'=\sum_j\pi_js_j',\qquad
 \pi_j'=\pi_j\big(s_j'-\textstyle\sum_l\pi_l s_l'\big),
\]
each term of $(\log T)^{(k)}$ is a product of weighted averages.
Each average is taken over products of derivatives of $s_j$, and the derivative orders in a term sum to $k$.
The number of terms depends only on $k$.
At zero, $s_j^{(k)}(0)$ is proportional to $(y^0_j)^k$ and the weights are independent of $y$.
Thus $(\log T)^{(k)}(0)$ is a homogeneous polynomial of degree $k$ in $y^0$ with absolute coefficient sum $O((r\omega_i)^k)$.
Moreover, with $\|\cdot\|_{p,y}$ denoting the conditional $L^p$ norm over $y$,
\[
 \left\|\sup_{0\le\theta\le1}|(\log T)^{(k)}(\theta)|\right\|_{6/k,y}
 \lesssim_k (r\omega_i)^k.
\]
Indeed, \eqref{s:mexponent} gives $\max_j|s_j(\theta)-s_j(0)|\le Cr\omega_i T_0=o(1)$, so $\pi_j(\theta)\le2\pi_j(0)$.
An average of total order $l$ is therefore bounded by $C_l(r\omega_i)^l\sum_j\pi_j(0)|y_j^0|^l$, with zero entries for constants.
Apply the uniform sixth moment bound and H\"older's inequality to the products.

\step{Step 3. Removing the clipping of the Gaussian row.}
Let $s_j^*$ denote the exponent for the unclipped Gaussian row used in $U_i$ and put $T^*=\sum_j e^{s_j^*}$.
We have
\begin{equation}\label{s:mpistab}
 \frac{e^{s_j^*}}{T(0)}
 \le \pi_j(0)\exp\{Cr\omega_i|y_j|+Cr^2y_j^2\}.
\end{equation}
For a ratio, $|q(v)|\lesssim1$ and $|q(v)-1|\lesssim|p(v)|$ for all $v$.
Thus $|s_j^*-s_j(0)|\lesssim b\{\omega_i|v|+b|p(v)|\}$ with $v=y_j/(\sqrt N D_{0j})$, giving \eqref{s:mpistab}.
The linear case is immediate.
The exponential factor has bounded second moment since $y_j$ is standard normal and $r\max_i\omega_i=o(1)$.
Since $e^{s_j(1)}/T(0)\le2\pi_j(0)$, Cauchy--Schwarz gives
\[
 \E_y\left|\frac{T^*-T(1)}{T(0)}\right|
 \lesssim\sum_j\pi_j(0)\PP_y(|y_j|>T_0)^{1/2}\lesssim e^{-cT_0^2}.
\]
Now $T(1)/T(0)=1+o(1)$ deterministically.
By Markov's inequality $|\log T^*-\log T(1)|\le n^{-3}$ except with conditional probability $O(n^{-3})$.
This controls the endpoint error in $h_x$ by $O(n^{-3})$ in expectation, since $h_x$ is bounded and Lipschitz in the log sums.

\step{Step 4. Comparing two successive expectations.}
Write $U^0$ for the smooth bound at $x^0$.
Both $bU^+$ and $bU^-$ are fixed linear combinations of log sums, and their changes along the clipped paths are bounded by $Cr\omega_i T_0\le1$.
Thus all positive-order Taylor terms and the remainder for $h_x$ vanish outside $B_i=\{\min_\alpha|U^0_\alpha-x_\alpha|\le2/b\}$.
By Step~2 and the chain rule, the Taylor term of order $l=1,\ldots,5$ at zero is homogeneous of degree $l$ in $y^0$ with absolute coefficient sum $O((r\omega_i)^l)$.
The expected absolute sixth-order remainder is $O((r\omega_i)^6)$ by the derivative bounds and H\"older's inequality with exponents $6/k$ for derivatives of order $k$.
The unclipped rows agree in the first two moments and clipping changes all mixed moments through order five by $O(n^{-200})$.
Since $B_i\cap\mathcal A_i$ depends only on the retained rows, we can compare the mixed moments conditionally on these rows.
Using Step~3 and boundedness of $h_x$ on $\mathcal A_i^c$, we obtain
\[
 \big|\E h_x(U_{i-1})-\E h_x(U_i)\big|
 \le C\PP(B_i\cap\mathcal A_i)\!
 \left\{(r\omega_i)^6+\sum_{l=3}^5(r\omega_i)^l\Delta_l\right\}+Cn^{-3}.
\]
\step{Step 5. Summing the errors.}
On $B_i\cap\mathcal A_i$, inserting the clipped original row gives $|U_{i-1,\alpha}-x_\alpha|\le3/b$ for some $\alpha$.
Comparing the marginal cdfs with those of $U_n$ at the two endpoints costs at most $2\rho$ per component.
Thus \eqref{s:smoothcross} gives $\PP(B_i\cap\mathcal A_i)\le4\rho+CaL/b$.
Summing from $i=k+1$ to $n$ and using \eqref{s:directions} to obtain $\sum_i\omega_i^l\lesssim n$ for $l\le6$ gives
\[
 \sup_{k,x}|\E h_x(U_k)-\E h_x(U_n)|
 \le C Q(b)(\rho+aL/b)+Cn^{-2}.
\]
The indicator bounds at the start of the proof now give \eqref{eq:rowgoal}, since the additional interval probabilities are $O(aL/b)$.
Take $c_0$ so small that $C Q(b)\le1/2$ and absorb the term $C Q(b)\rho$ on the left.
This gives $\rho\lesssim aL/b$ since $b\le n^{1/3}$.
\end{proof}

\clearpage
\subsection{Studentization on the Gaussian sample}

\phantomsection\label{pf:gausslinear}
\begin{proof}[Proof of Lemma~\ref{lem:gausslinear}]
Put $N=n-1$ and $\epsilon=a/N^{1/3}$.
We may take $\epsilon$ smaller than a fixed constant.
For $V=M_T,M_L$, it suffices to compare the cdf of $V^G$ with $F$ on $|x-a|\le w$, where $w=C_1\sqrt{\log(e/\epsilon)}$ with $C_1$ sufficiently large.
We justify this restriction in Step~4.
First restrict to a finite subset and use the notation of Supplement~\ref{s:localize}, retaining $a$ and $s$ for the full class.

\step{Step 1. Linearizing the denominator.}
Rotating the Gaussian rows gives the events for $M_T^G$ and $M_L^G$ at $x$ as
\[
 \max_i\{G_i-x(\sqrt{C_{ii}}-1)\}\le x,\qquad
 \max_i\{G_i-xZ_i/\sqrt{2N}\}\le x,
\]
respectively.
To compare these maxima we need only bound the difference between the scores at the two maximizing indices.
At either such index $i$, rationalizing the square root as in Proposition~\ref{prop:gauss} bounds the difference by $C|x|Z_i^2/N$.
If $a\ge w$, both perturbations are bounded by $C(a/\sqrt N)|Z_i|$.
Lemma~\ref{s:localized} and Markov's inequality give $|Z_i|\lesssim (1+a^2/\sqrt N)/\epsilon$ at both indices except with probability $O(\epsilon)$.
Thus the error is at most
\[
 C\frac{a(1+a^4/N)}{N\epsilon^2}
 =CN^{-1/3}(a^{-1}+a^3/N)\lesssim N^{-1/3}.
\]
If $a<w$, the proof of \eqref{eq:gcols} gives $\E\max_i|\|H_i\|-\sqrt N|\lesssim a$.
This maximum is 1-Lipschitz, so Gaussian concentration gives $\max_i|Z_i|\lesssim w+w^2/\sqrt N\lesssim w$ except with probability $O(\epsilon)$.
The error is now $O(w^3/N)=O(N^{-1/3})$.

\step{Step 2. Replacing the variance fluctuations by $W$.}
As $|x|\le a+w\lesssim a+\sqrt{\log(eN)}$, Lemma~\ref{s:wishart} applies with $b=-x/\sqrt{2N}$ at $x\pm C N^{-1/3}$.
Conditionally on $W$, \eqref{eq:offset} bounds the cost of either threshold shift by $O(aN^{-1/3})=O(\epsilon)$.
By symmetry of $W$,
\[
 \PP(V^G\le x)=\PP(M_{v_x}\le x)+O(\epsilon),\qquad
 M_v=\max_i(G_i+\sqrt v W_i),\qquad v_x=x^2/(2N).
\]

\step{Step 3. Replacing $v_x$ by $s^2$.}
To obtain the required rate we interpolate between the two Gaussian covariances.
Put $\gamma=N^{-1/3}$.
For a set of size $d$, take the smooth maximum $m=A_\lambda$ with $\log(d)/\lambda\le\gamma$.
Let $g$ be a smooth decreasing step over an interval of length $\gamma$ with $\|g^{(j)}\|_\infty\lesssim\gamma^{-j}$ for $j=1,2$.
For $0<v<1$, Gaussian interpolation \citep[Lemma~7.2.7]{rvhdp} between $G$ and an independent copy of $G+W$ gives
\[
 \partial_v\E g(m(G+\sqrt v W))
 =\tfrac12\E\{g'(m)\ell_{R\circ R}
                +g''(m)p^\T(R\circ R)p\},
\]
where $p=\nabla m$ and $\ell$ is as in the proof of Lemma~\ref{s:wishart}.
By the pair formula $0\le\ell_{R\circ R}\le2\ell_R$, and integration by parts in $G$ gives $\E\ell_R=\E\sum_i p_iG_i\le a$.
Also $0\le p^\T(R\circ R)p\le1$.
Since $M_v\le m(G+\sqrt v W)\le M_v+\gamma$, the probability that $g''(m)\ne0$ is $O(a\gamma)$ by \eqref{eq:offset} conditional on $W$.
The absolute derivative is therefore bounded by $Ca/\gamma$.
Integrating between $v_x$ and $s^2$, with continuity at zero, and bracketing the indicator by steps gives
\[
 \begin{aligned}
 |\PP(M_{v_x}\le x)-\PP(M_{s^2}\le x)|
 &\lesssim a\gamma+(a/\gamma)|v_x-s^2|\\
 &\lesssim\epsilon+aN^{-2/3}(a+w)w\lesssim\epsilon .
 \end{aligned}
\]
Here one may take the steps over $[x-\gamma,x]$ and $[x+\gamma,x+2\gamma]$, incurring interval costs at $M_{s^2}$ of order $a\gamma$.
The last inequality uses $\epsilon w+w^2/N^{1/3}\lesssim1$.

\step{Step 4. Extending the comparison to $\cF$ and all thresholds.}
Exhaust the countable class by increasing finite sets.
The bounds are uniform over these sets, and $M_{s^2}$ increases to $M^\dagger$.
For $M_T^G$ the intersection of the finite events differs from the supremum event only possibly when the infimum of the denominators vanishes.
By \eqref{eq:gcols} and monotone convergence this costs $O(a/\sqrt N+a^2/N)=O(\epsilon)$.
This proves the comparison for $|x-a|\le w$.
Since $\E M\le\E M^\dagger\le\E M+C(s+as^2)$ by Jensen's inequality and \eqref{eq:gain}, Gaussian concentration gives $\PP(|M^\dagger-a|>w)=O(\epsilon)$.
For $x$ outside this interval, monotonicity of both cdfs and the comparison at the nearer endpoint give the same bound.
\end{proof}

\section{Coverage in the Normal Factor Model}\label{s:rates}

We compare the population quantiles of the three reference distributions in Section~\ref{m:representations} using the known correlations.
This comparison isolates the effect of the dependence structure imposed by each SA.
The critical values in Table~\ref{m:meantab} also depend on the data and the multiplier draws.

\begin{proposition}[Coverage with known correlations]\label{prop:known}
Consider simultaneous two-sided inference in \eqref{m:factor} with standard normal factors, $\rho=3/4$, $m=r^3$ and $d=rm$.
For fixed $p\in(0,1)$, let $c_G$, $c_M$ and $c_J$ be the $p$-quantiles of $M$, $q_{n-1}(M)$ and $J_{n-1}$, respectively.
If $(\log d)^2/n\to\tau\in(0,\infty)$ as $n,r\to\infty$, then
\[
 \begin{aligned}
 \PP(M_T\le c_G)&\longrightarrow p^{\exp(15\tau/32)},\\
 \PP(M_T\le c_M)&\longrightarrow p^{\exp(3\tau/32)},\\
 \PP(M_T\le c_J)&\longrightarrow p .
 \end{aligned}
 \qedhere
\]
\end{proposition}

Thus the marginal SA recovers only part of the coverage lost under the Gaussian approximation, even though it reproduces every marginal distribution exactly.

\begin{proof}
It suffices to find how far the three reference quantiles lie from one another on the scale of the fluctuations of $M_T$.
We first justify the Gaussian approximations and then compute the three shifts using a common centering and scaling.

Take both signs of each coordinate.
The class is finite and $a=1+\E M=O(\sqrt{\log d})$ by the Gaussian maximal inequality.
Distinct functions have correlation at most $3/4$, so each $e_P$-neighborhood of radius $1/2$ is a singleton with a uniformly bounded $\psi_1$ envelope.
Thus Condition~\ref{m:entropy} holds and we can take $D=1$ and $u=0$ in \eqref{m:local}.
By joint normality $\Delta_3=\Delta_4=\Delta_5=0$, so $r_{2n}=an^{-1/3}\to0$.
By Theorems~\ref{m:finite} and~\ref{m:saresult}, it suffices to compare $M$, $M^{\rm mar}$ and $M^\dagger$ under a common centering and scaling.

\step{Step 1. Representing the three Gaussian maxima.}
Write $c_1=\sqrt{\rho}$, $c_2=\sqrt{1-\rho}$, $u_1=\tail^{-1}(1/r)$ and $u_2=\tail^{-1}(1/m)$.
For either sign separately, the Gaussian process in each maximum has the two-level representation of \citet[eq.~(1.4)]{bk2004},
\[
 \sigma_1 U_g+\sigma_2 E_{gj},\qquad
 \sigma_1^2=\rho+\eta^2 x,\qquad
 \sigma_2^2=1-\rho+\eta^2(1-x),
\]
where the $U_g$ and $E_{gj}$ are independent standard normals.
Indeed, the variance is $1+\eta^2$ and the covariance within a group is $\rho+\eta^2x$.
Take $(\eta,x)=(0,0)$ for $M$, $(s,\rho)$ for $M^{\rm mar}$ and $(s,\rho^2)$ for $M^\dagger$, where $s=a/\sqrt{2n}$.
Denote the corresponding two-sided maximum by $M_{\eta,x}$.

\step{Step 2. The exceedance probability in one group.}
For a fixed sign, condition on the common factor and integrate over the largest idiosyncratic component.
Put $Z=u_2(\max_{j\le m}E_{1j}-u_2)$.
By Mills' ratio \citep{gordon1941}, $u_1\sim\sqrt{2\log r}$, $u_2/u_1\to\sqrt3$ and $\PP(Z\le z)\to\Lambda(z):=\exp(-e^{-z})$ for each $z\in\R$.
For $z\ge0$, a union bound and translation of the normal tail integral give $\PP(Z>z)\le m\tail(u_2+z/u_2)\le e^{-z}$.
Fix $y\in\R$ and consider the threshold $\sigma_1u_1+\sigma_2u_2+\sigma_1 y/u_1$.
Conditioning on $U_1=u_1+t/u_1$, the exceedance probability for one sign in one group, multiplied by $r$, is
\[
 \frac{r\phi(u_1)}{u_1}
 \int_{\R} e^{-t-t^2/(2u_1^2)}\PP(\gamma_n Z>y-t)\cd t
 \ \longrightarrow\ e^{-y}\Gamma(2/3),
 \qquad \gamma_n=\frac{\sigma_2 u_1}{\sigma_1u_2}\to\frac13 .
\]
Indeed $r\phi(u_1)/u_1\to1$, and the integrand is bounded by $e^{-t}\min\{1,e^{2(t-y)}\}$ for large $n$ since $\gamma_n\le1/2$.
Dominated convergence and Tonelli's theorem give the limit
\[
 \int_{\R}\int_{y-z/3}^{\infty}e^{-t}\cd t\cd\Lambda(z)
 =e^{-y}\int_0^\infty u^{-1/3}e^{-u}\cd u .
\]

\step{Step 3. Combining the two signs and the independent groups.}
To double the limit for one sign, we need to rule out simultaneous exceedances of both signs in one group to order $1/r$.
The contribution from $t<-u_1^2/2$ tends to zero by the same domination.
Thus an exceedance with its standardized common factor below $u_1/2$ has probability $o(1/r)$.
For $M$ and $M^{\rm mar}$ the common factors for the two signs are opposites.
For $M^\dagger$ the two signs share $W$, whose within-group covariance is $\rho^2$.
Their standardized common factors are $(\pm c_1 U_g+s\rho U'_g)/\sigma_1$ with $U'_g$ an independent standard normal.
The probability that both exceed $u_1/2$ is at most $\tail(\sigma_1u_1/(2s\rho))=o(1/r)$ since $s\to0$.
Thus the probability of simultaneous exceedances for both signs in one group is $o(1/r)$.
Independence across groups now gives
\begin{equation}\label{s:groupgauss}
 \PP\{M_{\eta,x}\le\sigma_1u_1+\sigma_2u_2+\sigma_1 y/u_1\}
 \longrightarrow H(y):=\exp\{-2\Gamma(2/3)e^{-y}\}.
\end{equation}

\step{Step 4. Comparing the three shifts on a common scale.}
Put $b_F=c_1u_1+c_2u_2$ and $l=c_1/u_1$.
Equation~\eqref{s:groupgauss} at $\eta=0$ gives $M=b_F+O_P(l)$.
Since $M-\E M=O_P(1)$ by Gaussian concentration, $a=b_F+O(1)$.
Thus $a\sim(\sqrt3/2)\sqrt{2\log d}$ and $s^2/l^2\to\tau/2$.
For $\eta=s$, rationalization gives
\[
 \frac{\sigma_1u_1+\sigma_2u_2-b_F}{l}
 =\frac{s^2}{l^2}
 \left\{\frac{c_1x}{\sigma_1+c_1}
 +\frac{c_1u_2(1-x)}{u_1(\sigma_2+c_2)}\right\}
 \longrightarrow D(x):=\frac{\tau}{4}\{x+3(1-x)\}.
\]
Since $\sigma_1/u_1\sim l$, \eqref{s:groupgauss} and Theorem~\ref{m:saresult} imply that the cdfs of $M$, $q_{n-1}(M)$ and $J_{n-1}$ at $b_F+ly$ converge to $H(y-D_i)$ for $i=G,M,J$, respectively, where
\[
 D_G=0,\qquad D_M=D(\rho)=12\tau/32,\qquad D_J=D(\rho^2)=15\tau/32.
\]
The limiting cdf for $M_T$ is also $H(y-D_J)$ by Theorem~\ref{m:finite}.

\step{Step 5. From quantiles to coverage.}
The critical value for method $i$ uses the shift $D_i$, whereas the statistic has shift $D_J$.
As $H$ is continuous and strictly increasing, \citet[Lemma~21.2]{vdv1998} gives $(c_i-b_F)/l\to H^{-1}(p)+D_i$ for each $i$.
Using $H(y-z)=H(y)^{\exp(z)}$, we obtain
\[
 \PP(M_T\le c_i)\longrightarrow H(H^{-1}(p)+D_i-D_J)
 =p^{\exp(D_J-D_i)},\qquad i=G,M,J.
 \qedhere
\]
\end{proof}

\clearpage
\endgroup
\fontsize{12}{15}\selectfont

\makeatletter
\apptocmd{\bibsection}{\bookmark[level=0,dest=\@currentHref]{References}}{}{}
\makeatother
\let\origbibliography\thebibliography
\renewcommand{\thebibliography}[1]{\origbibliography{#1}\setlength{\rightskip}{0pt plus .8em}}
\bibliographystyle{apalike}
\bibliography{references}
\end{document}